\documentclass[11pt,a4paper]{article}
\usepackage[T1]{fontenc}
\usepackage{lmodern}
\usepackage{amsmath,amsfonts,amsthm}
\usepackage{MnSymbol}
\usepackage{microtype}
\usepackage{enumitem,needspace}
\usepackage[a4paper,textwidth=164mm,textheight=250mm,top=24mm,
            headheight=15pt,headsep=13pt,footskip=25pt]{geometry}
\usepackage{tikz,booktabs,caption}
\usetikzlibrary{arrows.meta,calc,decorations.markings}
\usepackage[unicode,hidelinks,linktoc=section,bookmarksdepth=2]{hyperref}
\newcommand{\papertitle}{Pronilpotent completions of groups and concordance theory}
\newcommand{\paperauthors}{Vasily Ionin, Sergei O. Ivanov, Artem Kuzminskiy, Roman Mikhailov}
\author{\paperauthors}
\hypersetup{pdftitle={\papertitle},
  pdfauthor={\paperauthors},
  pdfsubject={Parafree groups, nilpotent genus, link concordance, free quotients and the homology of free pro-p groups},
  pdfdisplaydoctitle=true,bookmarksnumbered=true}

\AtBeginDocument{%
  \setlength{\abovedisplayskip}{7pt plus 2pt minus 3pt}%
  \setlength{\belowdisplayskip}{7pt plus 2pt minus 3pt}%
  \setlength{\belowdisplayshortskip}{5pt plus 2pt minus 2pt}}
\setlist[enumerate]{label=\textup{(\roman*)},leftmargin=2.4em,
  topsep=3pt,itemsep=2.5pt,parsep=0pt}
\makeatletter
\renewcommand{\tableofcontents}{%
  \par\addvspace{3\baselineskip}%
  \noindent\makebox[\linewidth][c]{%
    \begin{minipage}{30pc}%
      \normalfont\fontsize{10}{12}\selectfont
      {\centering\scshape\contentsname\par}%
      \vspace{.5\baselineskip}%
      \renewcommand{\numberline}[1]{\hb@xt@1.78em{##1.\hfil}}%
      \@starttoc{toc}%
    \end{minipage}}%
  \par\addvspace{2.25\baselineskip}}
\renewcommand*{\l@section}[2]{%
  \par\noindent\hspace*{1.2em}#1\nobreak\hfill
  \nobreak\hb@xt@2em{\hfil#2}\par}
\newcommand{\section@cntformat}{\thesection.\enspace}
\renewcommand{\@seccntformat}[1]{%
  \@ifundefined{#1@cntformat}{\csname the#1\endcsname\quad}%
    {\csname #1@cntformat\endcsname}}
\renewcommand{\section}{\@startsection{section}{1}{\z@}%
  {1.1\baselineskip plus .3ex minus .2ex}{.48\baselineskip plus .2ex}%
  {\centering\normalfont\fontsize{10}{12}\selectfont\scshape}}
\renewcommand{\subsection}{\@startsection{subsection}{2}{\z@}%
  {-2.0ex plus -.4ex minus -.1ex}{-.65em}{\normalfont\bfseries}}
\def\ps@paper{%
  \def\@oddhead{\small\itshape \papertitle\hfil
      \upshape\thepage}%
  \let\@evenhead\@oddhead
  \let\@oddfoot\@empty\let\@evenfoot\@empty}
\makeatother
\newtheoremstyle{main}{6pt plus 1pt minus 1pt}{6pt plus 1pt minus 1pt}
  {\itshape}{}{\bfseries}{.}{.5em}{\thmname{#1}\thmnumber{ #2}\thmnote{ \normalfont(#3)}}
\theoremstyle{main}
\newtheorem{mainthm}{Theorem}

\newtheorem{lemma}{Lemma}[section]
\newtheorem{prop}[lemma]{Proposition}
\newtheorem*{divlem}{Finite division lemma}
\newtheorem{introcor}{Corollary}[mainthm]

\theoremstyle{definition}
\newtheorem{remark}[lemma]{Remark}
\newcommand{\step}[1]{\par\smallskip\noindent\textit{#1.}\enspace}
\newcommand{\Thm}[1]{Theorem~\ref{th:#1}}
\newcommand{\Cor}[1]{Corollary~\ref{co:#1}}
\newcommand{\Lem}[1]{Lemma~\ref{le:#1}}
\newcommand{\Prop}[1]{Proposition~\ref{pr:#1}}
\newcommand{\Sec}[1]{\S\ref{#1}}
\newcommand{\Z}{\mathbb Z}
\newcommand{\Q}{\mathbb Q}
\newcommand{\Fp}{\mathbb F}
\newcommand{\nil}{\gamma_\omega}
\newcommand{\ac}{\mathrm{ac}}
\newcommand{\acy}{\mathrm{acy}}
\newcommand{\Tor}{\operatorname{Tor}}
\newcommand{\Hom}{\operatorname{Hom}}
\newcommand{\GL}{\operatorname{GL}}
\newcommand{\cd}{\operatorname{cd}}
\newcommand{\hd}{\operatorname{hd}}
\newcommand{\pd}{\operatorname{pd}}
\newcommand{\rank}{\operatorname{rank}}
\newcommand{\ldeg}{\deg_{-}}
\newcommand{\udeg}{\deg_{+}}
\newcommand{\Span}{\operatorname{span}}
\newcommand{\ang}[1]{\langle #1\rangle}
\newcommand{\onto}{\twoheadrightarrow}
\newcommand{\into}{\hookrightarrow}
\newcommand{\ZZ}{\Z_2}
\newcommand{\Fpro}{\mathcal F}
\newcommand{\Cset}{\mathcal C}
\newcommand{\Zp}{\Z_p}
\newcommand{\Ext}{\operatorname{Ext}}
\newcommand{\arxiv}[1]{\href{https://arxiv.org/abs/#1}{arXiv:#1}}
\definecolor{strandA}{gray}{0.03}
\definecolor{strandB}{gray}{0.44}
\definecolor{strandC}{gray}{0.65}
\definecolor{axisstrand}{gray}{0.24}
\definecolor{guide}{gray}{0.22}

\newcommand{\C}{\mathbb C}
\newcommand{\tr}{\operatorname{tr}}
\newcommand{\SL}{\mathrm{SL}}
\newcommand{\corank}{\operatorname{corank}}
\newcommand{\labelpic}[1]{{\sffamily\small\bfseries#1}}
\newcommand{\side}[2]{\begin{minipage}[c]{#1\linewidth}\centering #2\end{minipage}}
\tikzset{flow/.style={postaction={decorate},decoration={markings,mark=at position .5 with {\arrow{Stealth[length=2.1mm,width=1.75mm]}}}}}
\def\braidarc#1#2#3#4{%
 \pgfmathsetmacro{\ra}{.48+.92*(#1)+\shiftR}
 \pgfmathsetmacro{\rb}{.48+.92*(#2)+\shiftR}
 \pgfmathsetmacro{\rmid}{(\ra+\rb)/2}
 \pgfmathsetmacro{\mda}{\ra*\sweep*pi/180*.164}
 \pgfmathsetmacro{\mdb}{\rb*\sweep*pi/180*.164}
 \pgfmathsetmacro{\mdm}{\rmid*\sweep*pi/180*.164}
 \pgfmathsetmacro{\dr}{(\rb-\ra)*.25}
 \draw[draw=#3,line width=\lineWt,line cap=round,#4]
   (\ba:\ra)
    .. controls +({\ba-90}:\mda) and
      ($(\bm:{\rmid-\dr})+({\bm+90}:\mdm)$) .. (\bm:\rmid)
    .. controls ($(\bm:{\rmid+\dr})+({\bm-90}:\mdm)$)
       and +({\bb+90}:\mdb) .. (\bb:\rb);}
\newcommand{\closedbraid}[7]{
\begin{tikzpicture}[x=#1mm,y=#1mm,baseline=(current bounding box.center)]
\edef\lineWt{#7pt}\pgfmathsetmacro{\sweep}{360/(#4)}
\foreach \c [count=\j] in {#6}{\expandafter\xdef\csname slot\j\endcsname{\c}}
\foreach \letter [count=\i from 0] in {#3}{
 \pgfmathsetmacro{\ba}{#2-\i*\sweep}
 \pgfmathsetmacro{\bb}{\ba-\sweep}
 \pgfmathsetmacro{\bm}{(\ba+\bb)/2}
 \pgfmathtruncatemacro{\lo}{abs(\letter)}
 \pgfmathtruncatemacro{\hi}{\lo+1}
 \pgfmathtruncatemacro{\oth}{6-\lo-\hi}
 \pgfmathtruncatemacro{\ov}{\letter>0?\lo:\hi}
 \pgfmathtruncatemacro{\un}{\letter>0?\hi:\lo}
 \edef\ca{\csname slot\ov\endcsname}
 \edef\cb{\csname slot\un\endcsname}
 \edef\cc{\csname slot\oth\endcsname}
 \foreach \j in {1,...,#5}{
 \pgfmathsetmacro{\shiftR}{.242*(\j-(#5+1)/2)}
 \ifnum#5>1\relax\edef\cc{\ifcase\j\or strandA\or strandB\or strandC\fi}\edef\cb{\cc}\fi
 \braidarc{\oth}{\oth}{\cc}{}\braidarc{\un}{\ov}{\cb}{}}
 \foreach \j in {1,...,#5}{
 \pgfmathsetmacro{\shiftR}{.242*(\j-(#5+1)/2)}
 \ifnum#5>1\relax\edef\ca{\ifcase\j\or strandA\or strandB\or strandC\fi}\fi
 \braidarc{\ov}{\un}{\ca}{preaction={draw=white,line width={#7*2.40pt},line cap=butt}}}
 \expandafter\xdef\csname slot\ov\endcsname{\cb}
 \expandafter\xdef\csname slot\un\endcsname{\ca}}
\end{tikzpicture}}

\newcommand{\upperarc}[3]{%
 \draw[draw=#1]
 (0,.25) .. controls (-.35,.25) and (-.42,.54) .. (-.42,.91)
 .. controls (-.42,1.52) and (-.14,1.78) .. (.53,1.78)
 -- (2.31,1.78) .. controls (2.83,1.78) and (3.1,1.53) .. (3.1,.94)
 -- (3.1,-.56) .. controls (3.1,-1.3) and (4.2,-1.3) .. (4.2,-.56)
 -- (4.2,1.05) .. controls (4.2,2.27) and (3.62,2.8) .. (2.76,2.8)
 -- (2.72,2.8) \ifnum#2=1 (2.12,2.8)\else --(2.12,2.8)\fi --(.45,2.8)
 .. controls (-.99,2.8) and (-1.49,2.15) .. (-1.49,.97)
 .. controls (-1.49,.06) and (-1.1,-.25) .. (0,-.25)
 \ifnum#3=1 --cycle\fi;}
\newcommand{\basearc}[2]{%
 \draw[draw=#1] (7.28,-2.45) \ifnum#2=1 (7.88,-2.45)\else --(7.88,-2.45)\fi
 .. controls (8.59,-2.45) and (8.95,-1.76) .. (8.95,-.91)
 --(8.95,.58) .. controls (8.95,1.31) and (7.85,1.31) .. (7.85,.58)
 --(7.85,-.8) .. controls (7.85,-1.25) and (7.65,-1.48) .. (7.1,-1.48)
 --(2.9,-1.48) .. controls (2.35,-1.48) and (2.15,-1.25) .. (2.15,-.8)
 --(2.15,.58) .. controls (2.15,1.31) and (1.05,1.31) .. (1.05,.58)
 --(1.05,-.91) .. controls (1.05,-1.77) and (1.55,-2.45) .. (2.4,-2.45)
 -- (7.28,-2.45);}
\newcommand{\seed}[5]{
 \upperarc{#1}{0}{#3}
 \begin{scope}[shift={(10,0)},xscale=-1]\upperarc{#1}{#4}{#3}\end{scope}
 \basearc{#2}{#5}
 \ifnum#3=1
   \draw[guide,densely dashed,line width=.9pt,->,>=Stealth] (.12,0)--(9.88,0);
 \else
   \ifnum#3=2 \fill[strandA,opacity=.135](0,-.25)rectangle(10,.25);\fi
   \foreach \h in {-.25,.25}{
   \draw[draw=#1] (0,\h)--(.93,\h) (9.07,\h)--(10,\h);
   \draw[draw=#1,preaction={draw=white,line width=\halo,line cap=butt}] (.87,\h)--(9.13,\h);}
   \foreach \p/\c in {1.05/#2,3.10/#1,5.80/#1,8.95/#2}
   {\draw[draw=\c,preaction={draw=white,line width=\halo,line cap=butt}] (\p,-.477)--(\p,.477);}
 \fi}
\newcommand{\twolink}[1]{%
\begin{tikzpicture}[x=5.68mm,y=5.36mm,line width=1.35pt,line cap=round,line join=round]
\def\halo{3.75pt}
\seed{strandA}{strandB}{#1}{0}{0}
\ifnum#1=1
 \node[black] at (1.38,2.34){$u$};
 \node[black] at (8.62,2.34){$x$};
 \node[black] at (5,-1.94){$y$};
\else
 \foreach \pos/\lettr in {1.6/y,3.65/u,6.35/x,8.4/y^{-1}}
    {\node[black,inner sep=1pt] at (\pos,.649){\scriptsize$\lettr$};}
 \draw[flow,draw=strandA] (.12,-.25)--(.82,-.25);
 \draw[flow,draw=strandB] (4.4,-2.45)--(5.6,-2.45);
\fi
\end{tikzpicture}}
\newcommand{\threeblock}{%
\begin{tikzpicture}[x=4.36mm,y=3.54mm,line width=1.1pt,line cap=round,line join=round]
\def\halo{2.8pt}
\foreach \kk/\a/\b/\n/\m in {0/strandA/strandB/1/2,1/strandB/strandC/2/3,2/strandC/strandA/3/1}{
 \begin{scope}[shift={(0,{-6.56*\kk})}]
 \seed{\a}{\b}{0}{1}{1}
 \node[font=\sffamily\bfseries\scriptsize,text=guide,anchor=east] at (-1.62,0){$(\n,\m)$};
 \end{scope}}
\foreach \k/\c in {0/strandB,1/strandC}{
 \begin{scope}[shift={(0,{-6.56*\k})}]
 \draw[draw=\c] (7.28,-2.45) .. controls (7.58,-2.45) and (7.58,-3.76) .. (7.28,-3.76);
 \draw[draw=\c] (7.88,-2.45) .. controls (7.58,-2.45) and (7.58,-3.76) .. (7.88,-3.76);
 \end{scope}}
\draw[draw=strandA]
 (7.28,2.8) .. controls (7.85,2.8) and (6.97,4.35) .. (8.32,4.35)
 --(11.9,4.35) .. controls (13.7,4.35) and (13.78,3.46)..(13.78,2.56)
 -- (13.78,-15.27) .. controls (13.78,-16.46) and (13.35,-17.12) .. (11.98,-17.12)
 --(8.32,-17.12) .. controls (6.97,-17.12) and (7.85,-15.57) .. (7.28,-15.57);
\draw[draw=strandA] (7.88,2.8) .. controls (7.39,2.8) and (8.15,3.62) .. (8.54,3.62)
 -- (11.7,3.62) .. controls (12.65,3.62) and (13.03,3.42)..(13.03,2.35)
 --(13.03,-15.08).. controls (13.03,-16.13) and (12.75,-16.39)..(11.71,-16.39)
 --(8.54,-16.39).. controls (8.15,-16.39) and (7.39,-15.57)..(7.88,-15.57);
\end{tikzpicture}}

\def\bankrows{1/1/x,6/6/y,6/7/xy,2/5/z,1/5/xz,2/6/zy,1/6/xzy}
\newcommand{\rootlink}{%
 \seed{axisstrand}{strandC}{0}{0}{0}
 \foreach \i/\lc/\xp/\yr/\fingerMid in
 {0/axisstrand/7.7/2.8/1.85,1/axisstrand/2.21/2.8/2.75,2/strandC/3.65/-1.48/3.65,3/strandC/4.55/-1.48/4.55,4/strandC/5.45/-1.48/5.45,5/strandC/6.35/-1.48/6.35,6/axisstrand/8.85/2.8/8.85}{
  \pgfmathsetmacro{\low}{5+.75*\i}
  \pgfmathsetmacro{\leftarm}{1.3+.9*\i}
  \pgfmathsetmacro{\rightarm}{16.1-.9*\i}
  \draw[white,line width=\halo,line cap=butt] ({\xp-.28},\yr)--({\xp+.28},\yr);
  \foreach \sg in {-1,1}{
    \ifnum\sg=-1\def\endarm{\leftarm}\else\def\endarm{\rightarm}\fi
    \draw[draw=\lc,preaction={draw=white,line width=\halo,line cap=butt}]
     ({\xp+.28*\sg},\yr)
     .. controls +({-.12*\sg},0) and +(0,-.24) .. ({\xp+.15*\sg},{\yr+.36})
     \ifnum\i=0
     .. controls +(0,.49) and +(.78,0) .. (6.6,{3.97+.15*\sg})
     -- (2.76,{3.97+.15*\sg})
     .. controls +(-.55,0) and +(0,-.36) .. ({\fingerMid+.15*\sg},4.57)
     \else
     .. controls +(0,.45) and +(0,-.43) .. ({\fingerMid+.15*\sg},{\yr+1.05})
     -- ({\fingerMid+.15*\sg},{\low-.38})
     \fi
     .. controls +(0,.28) and +({-.21*\sg},0) .. ({\fingerMid+.36*\sg},\low)
     -- ({\endarm-.15*\sg},\low)
     .. controls +({.09*\sg},0) and +(0,-.13) .. (\endarm,{\low+.24})
     -- (\endarm,10.2);
  }
 }}
\newcommand{\toplink}[1]{%
 \foreach \i/\lc in {0/axisstrand,1/axisstrand,2/strandC,3/strandC,4/strandC,5/strandC,6/axisstrand}{
  \pgfmathsetmacro{\high}{#1+5.25-.71*\i}
  \pgfmathsetmacro{\leftarm}{1.3+.9*\i}
  \pgfmathsetmacro{\rightarm}{16.1-.9*\i}
  \draw[draw=\lc] (\leftarm,#1)--(\leftarm,{\high-.55})
   ..controls +(0,.4) and +(-.4,0)..({\leftarm+.65},\high)
   --({\rightarm-.65},\high)
   ..controls +(.4,0) and +(0,.4)..(\rightarm,{\high-.55})--(\rightarm,10.2);
 }}
\newcommand{\axeslink}{%
\begin{tikzpicture}[x=4.88mm,y=3.52mm,line cap=round,line join=round,line width=1.04pt]
\def\halo{2.57pt}
\rootlink
\toplink{27.3}
\foreach \i/\lc/\tag in {0/axisstrand/x,1/axisstrand/u,2/strandC/y,3/strandC/y,4/strandC/y,5/strandC/y,6/axisstrand/x}{
 \draw[draw=\lc] ({1.3+.9*\i},27.3)--({1.3+.9*\i},10.2);
 \node[font=\small,fill=white,inner sep=.65pt,text=black] at ({1.3+.9*\i},26.4){$\tag$};}
\foreach \l/\r/\tag [count=\j from 0] in \bankrows {
 \pgfmathsetmacro{\hty}{24.86-2.23*\j}
 \pgfmathsetmacro{\axl}{.4+.9*\l-.39}
 \pgfmathsetmacro{\axr}{.4+.9*\r+.39}
 \draw[black,line width=1.27pt] (\axl,\hty)
 .. controls +(0,-.61) and +(-.3,0) .. ({\axl+.39},{\hty-.61})
 -- ({\axr-.39},{\hty-.61})
 .. controls +(.30,0) and +(0,-.61) .. (\axr,\hty);
 \foreach \ix in {\l,...,\r}{
   \ifnum\ix<3\def\cl{axisstrand}\else\ifnum\ix=7\def\cl{axisstrand}\else\def\cl{strandC}\fi\fi
   \draw[draw=\cl,preaction={draw=white,line width=3pt,line cap=butt}]
    ({.4+.9*\ix},{\hty-.99})--({.4+.9*\ix},{\hty-.3});}
 \draw[black,line width=1.27pt,preaction={draw=white,line width=3.15pt,line cap=butt}]
 (\axr,\hty) .. controls +(0,.61) and +(.3,0) .. ({\axr-.39},{\hty+.61})
 -- ({\axl+.39},{\hty+.61})
 .. controls +(-.30,0) and +(0,.61) .. (\axl,\hty);
 \draw[guide!70,densely dotted,line width=.44pt] (.50,\hty)--({\axl-.06},\hty);
 \node[anchor=east,text=black,inner sep=1pt] at (.32,\hty){$\tag$};}
\draw[axisstrand,flow] (1.3,11.4)--(1.3,10.38);
\draw[axisstrand,flow] (16.1,10.38)--(16.1,11.4);
\end{tikzpicture}}

\def\getstrand#1{%
 \pgfmathtruncatemacro{\stidx}{#1}
 \ifnum\stidx<3\def\lc{axisstrand}\else\ifnum\stidx=7\def\lc{axisstrand}\else\def\lc{strandC}\fi\fi}
\def\parallelK#1#2{%
 \foreach \i in {#1,...,#2}{
 \getstrand{\i}
 \pgfmathsetmacro{\dd}{.102*(\i-(#1+#2)/2)}
 \draw[draw=\lc]
   (\dd,0) arc[start angle=0,end angle=180,radius={.5+\dd}]
   -- ({-1-\dd},-9.6) arc[start angle=180,end angle=360,radius={.5+\dd}];
 \draw[draw=\lc] ({2+\dd},0) arc[start angle=180,end angle=0,radius={.5-\dd}];
 \draw[draw=\lc] ({2+\dd},-9.6) arc[start angle=180,end angle=360,radius={.5-\dd}];}
 \foreach \s [count=\k from 0] in {-1,-1,-1,-2,1,-2}{
   \pgfmathtruncatemacro{\bOver}{\s>0?abs(\s)-1:abs(\s)}
   \pgfmathtruncatemacro{\bUnder}{\s>0?abs(\s):abs(\s)-1}
   \pgfmathtruncatemacro{\bRest}{3-\bUnder-\bOver}
   \begin{scope}[shift={(0,{-1.6*\k})}]
   \foreach \i in {#1,...,#2}{
     \getstrand{\i}
     \pgfmathsetmacro{\dd}{.102*(\i-(#1+#2)/2)}
     \draw[draw=\lc] ({\bRest+\dd},0)--({\bRest+\dd},-1.6);
     \draw[draw=\lc] ({\bUnder+\dd},0) ..controls +(0,-.64) and +(0,.64).. ({\bOver+\dd},-1.6);}
   \foreach \i in {#1,...,#2}{
     \getstrand{\i}
     \pgfmathsetmacro{\dd}{.102*(\i-(#1+#2)/2)}
     \draw[draw=\lc,preaction={draw=white,line width=\hK,line cap=butt}]
      ({\bOver+\dd},0).. controls +(0,-.64) and +(0,.64)..({\bUnder+\dd},-1.6);}
   \end{scope}}
 \foreach \k in {0,1,2,3}{
  \begin{scope}[shift={(0,{-2.4*\k})}]
   \foreach \i in {#1,...,#2}{
     \getstrand{\i}
     \pgfmathsetmacro{\dd}{.102*(\i-(#1+#2)/2)}
     \draw[draw=\lc] ({4-\dd},-1.565)
      arc[start angle=180,end angle=360,radius={.5+\dd}]
      --({5+\dd},-.835)
      arc[start angle=0,end angle=180,radius={.5+\dd}]
      ..controls +(0,-.27) and +(0,.98)..({3-\dd},-2.4);}
   \foreach \i in {#1,...,#2}{
     \getstrand{\i}
     \pgfmathsetmacro{\dd}{.102*(\i-(#1+#2)/2)}
     \draw[draw=\lc,preaction={draw=white,line width=\hK,line cap=butt}]
      ({3-\dd},0)..controls +(0,-.98) and +(0,.27)..({4-\dd},-1.565);}
  \end{scope}}}
\newcommand{\wholelink}{%
 \begin{tikzpicture}[x=3.38mm,y=2.25mm,line join=round,line cap=round,line width=.54pt]
 \def\halo{1.48pt}
 \rootlink
 \pgfmathsetmacro{\tall}{10.2+16.6*7*.68}
 \toplink{\tall}
 \foreach \l/\r/\tag [count=\j from 0] in \bankrows {
  \begin{scope}[shift={(0,{\tall-16.6*\j*.68})},yscale=.68]
  \node[anchor=east,inner sep=.8pt,text=guide] at (-.14,-8.3){\footnotesize$\tag$};
  \pgfmathtruncatemacro{\multp}{\r-\l+1}
  \ifnum\multp=1\def\penK{.55pt}\def\hK{1.32pt}\else
  \ifnum\multp=2\def\penK{.24pt}\def\hK{.48pt}\else
   \def\penK{.185pt}\def\hK{.38pt}\fi\fi
  \foreach \i in {1,...,7}{
   \getstrand{\i}
   \pgfmathsetmacro{\xp}{.4+.9*\i}
   \ifnum\i<\l\pgfmathsetmacro{\xt}{-.17+.33*\i}\def\skp{1}\else
   \ifnum\i>\r\pgfmathsetmacro{\xt}{8.55+.275*\i}\def\skp{1}\else
    \pgfmathsetmacro{\xt}{4.35+.102*(\i-(\l+\r)/2)}\def\skp{0}\fi\fi
   \ifnum\skp=1
    \draw[draw=\lc] (\xp,0)..controls +(0,-1.27) and +(0,1.27)..(\xt,-2.62)
      --(\xt,-13.98)..controls +(0,-1.27) and +(0,1.27)..(\xp,-16.6);
   \else
    \draw[draw=\lc,line width=\penK] (\xp,0)..controls +(0,-1.27) and +(0,1.27)..(\xt,-2.62)--(\xt,-3.5);
    \draw[draw=\lc,line width=\penK] (\xt,-13.1)--(\xt,-13.98)..controls +(0,-1.27) and +(0,1.27)..(\xp,-16.6);
   \fi}
  \begin{scope}[shift={(3.35,-3.5)},line width=\penK]\parallelK{\l}{\r}\end{scope}
  \end{scope}}
 \end{tikzpicture}}

\begin{document}
\thispagestyle{plain}
\begin{center}
  {\fontsize{15}{18}\selectfont\bfseries \papertitle\par}
  \vspace{.75em}
  {\large\paperauthors\par}
\end{center}
\begin{list}{}{\leftmargin=1.4em\rightmargin=1.4em\topsep=4pt}
\item\small \textbf{Abstract.}
Let $\widehat{F}$ be the pronilpotent completion of a free group of rank
$r\ge2$. We prove that, as a discrete group, $\widehat{F}$ has integral
cohomological dimension two and that $H_2(\widehat{F};\Z)$ is free abelian
of rank $r^{\aleph_0}$. Every nontrivial finitely generated subgroup
of $\widehat{F}$ is virtually free-by-cyclic. We deduce the strong
parafree conjecture.
A classical link has vanishing Milnor invariants
if and only if it is concordant to a sublink of a homology boundary
link. We construct such a sublink that is not concordant to any
homology boundary link. We also prove that links of even-dimensional
spheres are slice.
\end{list}

\tableofcontents

\section{Introduction}\label{sec:intro}
Let $F$ be free on a set $\mathcal X$ of cardinality $r$, possibly infinite.
Write $\gamma_1G=G$, $\gamma_{i+1}G=[G,\gamma_iG]$ and
$\nil G=\bigcap_{i\ge1}\gamma_iG$. By Magnus' theorem $\nil F=1$,
so $F$ embeds in its \emph{pronilpotent completion}
\[
                    \widehat{F}=\varprojlim_i F/\gamma_iF .
\]
For $r\ge2$ this group is uncountable. What can one say about it
as a discrete group?

Let $H_n(G)$ denote the integral homology of a group $G$.
By Hopf's formula $H_2(F/\gamma_iF)\cong\gamma_iF/\gamma_{i+1}F$
for $i\ge2$, with zero transition maps. Thus
$\varprojlim_i H_2(F/\gamma_iF)=0$, whereas $H_2(\widehat{F})$ is uncountable
for $r\ge2$ by Bousfield \cite{Bou}. It is not cotorsion either
\cite{BIM}. Our first theorem determines $H_2(\widehat{F})$ and answers both
questions of \cite{BIM} about $\cd_{\Z}\widehat{F}$ and $H_3(\widehat{F})$.

\begin{mainthm}\label{th:global}
If $r\ge2$, then
\[
 \cd_{\Z}\widehat{F}=\hd_{\Z}\widehat{F}=2,\qquad H_2(\widehat{F})\cong\Z^{(r^{\aleph_0})}.
\]
For every subgroup $B\le \widehat{F}$, the group $H_2(B)$ is free abelian and
$H_j(B;M)=0$ for every $\Z[B]$-module $M$ and every $j\ge3$.
\end{mainthm}

Here $M^{(\kappa)}$ denotes the direct sum of $\kappa$ copies of $M$.
For $r=0,1$ we have $\widehat{F}=F$ and both dimensions equal $r$. For $r\ge2$
the rank of $H_2(\widehat{F})$ is the cardinality of $\widehat{F}$.

Orr's space $K_\omega$, introduced in the study of transfinite Milnor
invariants \cite{Or}, is the mapping cone of $BF\to B\widehat{F}$. For finite
$r$ the free generators normally generate $\widehat{F}$ and give a basis of
$H_1(\widehat{F})$, so \Thm{global} determines its homotopy type
(\Sec{sec:homology}).

\begin{introcor}\label{co:orr}
For $2\le r<\infty$ there is a homotopy equivalence
\[
                   K_\omega\simeq\bigvee_{2^{\aleph_0}} S^2 .
\]
\end{introcor}

\Needspace{3.5\baselineskip}
\pdfbookmark[2]{Finitely generated subgroups}{introlocal}
If $G$ has the lower central quotients of $F$, then $G/\nil G$
embeds in $\widehat{F}$ (\Sec{sec:local}). This puts Baumslag's parafree
groups and groups of links with vanishing Milnor invariants within
reach of the same structure theorem.

\begin{mainthm}\label{th:local}
Let $G\le \widehat{F}$ be finitely generated.
\begin{enumerate}
\item If $G\ne1$, then for every prime $p$ there is a normal subgroup
$U$ of $p$-power index in $G$ which fits into an exact sequence
\[
                  1\longrightarrow K\longrightarrow U
                  \longrightarrow\Z\longrightarrow1
\]
with $K$ free, possibly of infinite rank.
\item The group $G$ is hyperbolic, locally quasiconvex and virtually
compact special. It is finitely presented, admits a finite classifying
space, has $\cd_{\Z}G\le2$ and is linear over $\Z$.
\end{enumerate}
\end{mainthm}

The essential assertion is (i). To apply Linton's results
\cite{Li1,Li2} on finitely generated free-by-cyclic groups, we show
that $\widehat{F}$ contains no mapping torus of an injective endomorphism of a
nontrivial finitely generated free group. In particular the kernel
$K$ in (i) is either trivial or of infinite rank.

\Needspace{3.5\baselineskip}
\pdfbookmark[2]{Parafree groups}{intropara}
\subsection*{Parafree groups.}
A group $Q$ is \emph{parafree of rank $r$} if $\nil Q=1$ and
$Q/\gamma_iQ\cong F/\gamma_iF$ for all $i$. Baumslag \cite{Ba1}
introduced these groups in the 1960s in search of a nonfree group
of cohomological dimension one. Stallings and Swan ruled out that
possibility. How close to free must a parafree group be?

If $H_1(Q)\cong\Z^{(r)}$ and $H_2(Q)=0$, lifting a basis gives
a map $F\to Q$ inducing isomorphisms on all lower central quotients
by Stallings' theorem \cite{St}. Thus $Q$ is parafree if it is
residually nilpotent. Baumslag's \emph{parafree conjecture}
\cite[Problem~1, free case]{Ba}, \cite[Problem~17.90]{KN} asks
for the converse under finite generation. Must $H_2(Q)$ vanish?
The strong form also asserts that $\cd_{\Z}Q\le2$.

Every parafree $Q$ embeds in $\widehat{F}$, so \Thm{local} gives the following
\hyperlink{baumslagproof.2}{answers} to Problems~8 and~9 of
\cite[pp.~11--12]{Ba} for finitely generated parafree groups
and to Problem~10 in full.

\begin{introcor}\label{co:geometry}
Every finitely generated parafree group is linear over $\Z$, hyperbolic
and biautomatic. In a parafree group of arbitrary rank, the intersection
of any two finitely generated subgroups is finitely generated.
\end{introcor}

Finite presentability and solvability of the conjugacy problem for
finitely generated parafree groups settle the free cases of
Problems~2 and~4. Bridson and Reid \cite{BR} gave counterexamples in
general. Baumslag \cite[Theorem~3]{Ba} settled the free case of
Problem~3 on Frattini subgroups. The double coset argument in
\Sec{sec:pairs} also recovers the answer to Problem~6 given in
\cite[Theorem~C]{BR}. Every nontrivial finitely generated normal
subgroup of a finitely generated parafree group has finite index.

Fisher and Klinge \cite[Remark~6.15]{FK} observed that the strong
conjecture would imply virtual free-by-cyclicity. We deduce the
\hyperlink{parafreeproof.2}{strong parafree conjecture} from \Thm{local}.

\begin{introcor}\label{co:parafree}
Every finitely generated parafree group $Q$ has a finite classifying
space and satisfies
\[
               \cd_{\Z}Q\le2,\qquad H_j(Q)=0,\quad j\ge2.
\]
\end{introcor}

Finite generation is essential. For $2\le r<\infty$ the group $\widehat{F}$ itself is parafree
(\Sec{sec:homology}), yet $\Hom(H_2(\widehat{F}),\Z)\ne0$ by \Thm{global}.
This disproves Conjectures~1 and~2 of \cite[\S1.2]{BIM}. Each nonzero
class in $H_2(\widehat{F})$ comes from a finitely generated subgroup, since
a cycle involves only finitely many elements. By \Cor{parafree} the
inclusion of any such subgroup cannot factor through a finitely
generated parafree group.

The vanishing of $H_2$ need not pass to subgroups.
The parafree group $\ang{a,b,t\mid a^2b^2=t^3}$ contains the
fundamental group of every closed orientable surface of genus
at least two (\Prop{surface}). Each inclusion kills the fundamental
class.

\smallskip
\noindent\textit{Remark.}\enspace
The parafree conjecture fails for Lie algebras over $\Z$.
There is a finitely generated parafree Lie ring of rank two with
nonzero second integral homology \cite[Theorem~B]{IoM}.
Moreover, if $L$ is a free Lie ring of rank at least two, then
$\cd_{\Z}\widehat L>2$ by \cite[Theorem~B]{IMZ} and retraction
onto two generators.

\Needspace{3.5\baselineskip}
\pdfbookmark[2]{Free pro-p groups}{intropro}
\subsection*{Free pro-$p$ groups.}
For $F$ of finite rank and any prime $p$, $\widehat{F}$ embeds in the
pro-$p$ completion $\Fpro$ of $F$. What happens to \Thm{global}
if we replace $\widehat{F}$ by $\Fpro$? Already in rank one the additive
group $\Zp$ of $p$-adic integers has
\[
        H_n(\Zp)=\bigwedge\nolimits_{\Z}^{n}\Zp\ne0,\qquad
        H_n(\Zp;\Fp_p)=0,\quad n\ge2.
\]
Indeed, $\Zp\otimes\Q=\Q_p$ has infinite dimension over $\Q$, whereas
$\Zp/p\Zp$ has dimension one over $\Fp_p$. For $2\le r<\infty$ the
group $H_2(\Fpro;\Fp_p)$ is uncountable \cite{IM}. In higher
degrees we show that homology vanishes with finite coefficients.
With arbitrary coefficients it comes entirely from abelian subgroups.

\begin{mainthm}\label{th:pro}
Let $\Fpro$ be a free pro-$p$ group of arbitrary rank.
\begin{enumerate}
\item For every finite right $\Z[\Fpro]$-module $M$, with no continuity
assumption on the action,
\[
                 H_n(\Fpro;M)=0,\quad n\ge3.
\]
\item For every abstract subgroup $G\le\Fpro$ and every right
$\Z[G]$-module $M$, the inclusions induce an isomorphism
\[
 \bigoplus_{[A]} H_n(A;M|_A)
      \ \xrightarrow{\ \cong\ }\ H_n(G;M),\quad n\ge3,
\]
where $A$ runs through representatives of the conjugacy classes of
noncyclic maximal abelian subgroups of $G$.
The same map is injective for $n=2$.
\end{enumerate}
\end{mainthm}

For $G=\Fpro$ each such $A$ is isomorphic to $\Zp$. Thus for
$M=\Fp_p$ the source in (ii) is zero even in degree two, and by
\cite{IM} the map in this degree need not be surjective.
For \hyperlink{prointproof.2}{integral coefficients} we obtain the following.

\begin{introcor}\label{co:proint}
The group $H_2(\Fpro;\Z)$ is torsion-free. For $n\ge3$,
\[
 H_n(\Fpro;\Z)\cong\bigoplus_{[A]}\bigwedge\nolimits_{\Z}^{n} A ,
\]
with the sum as in \Thm{pro}(ii) for $G=\Fpro$.
In these degrees $H_n(\Fpro;\Z)$ is uniquely divisible.
\end{introcor}

The finiteness of $M$ in \Thm{pro}(i) is essential even over $\Fp_p$.
Indeed, $\Zp$ contains $\Z^d$ for every $d$. Inducing the trivial
$\Fp_p$-module from $\Z^d$ to $\Fpro\ne1$ gives, by Shapiro's lemma,
a module with nonzero homology in degree $d$.

\Needspace{3.5\baselineskip}
\pdfbookmark[2]{The nilpotent genus}{introgenus}
\subsection*{The nilpotent genus.}
Let us return to the parafree conjecture. Two groups $G$ and $H$
have the same \emph{nilpotent genus} if $G/\gamma_iG\cong H/\gamma_iH$
for every $i\ge2$. The isomorphisms need not be compatible. When
$G$ is free and $H$ is finitely generated and residually nilpotent,
\Cor{parafree} gives $H_2(H)=0$. Can one replace the freeness of
$G$ by the single condition $H_2(G)=0$? Baumslag asks this in
\cite[\S12, Problem~1, pp.~10--11]{Ba}.

\begin{mainthm}[{\hyperlink{genusproof.2}{Generalized Parafree Conjecture}}]\label{th:genus}
Let $G$ and $H$ be finitely generated residually torsion-free
nilpotent groups of the same nilpotent genus. Then
\[
                       H_2(G)=0\quad\Longleftrightarrow\quad H_2(H)=0 .
\]
\end{mainthm}

If $H_1(G)$ is free abelian, the result follows from Stallings'
theorem and \Cor{parafree}. In general, choose a prime $p$ such
that $H_1(G)$ has no $p$-torsion. We show in \Sec{sec:genus} that
$H_2(G)=0$ forces the pro-$p$ completions of both groups to be free.
For a finitely generated residually $p$ group the freeness of this
one completion suffices to make $H_2$ vanish (\Prop{oneprime}).

Bridson and Reid \cite[Theorem~A(3)]{BR} showed that finite generation
of $H_2$ can vary within such a genus. Residual nilpotence alone
does not suffice for \Thm{genus}. In Remark~\ref{rem:ico} a fibre
product over the binary icosahedral group gives an inclusion
$G\into H$ of index $120$ inducing isomorphisms on all lower central
quotients, yet $H_2(G)\cong\Z^{23}$ and $H_2(H)=0$.

\Needspace{3.5\baselineskip}
\pdfbookmark[2]{Link groups and localization}{introlinks}
\subsection*{Link groups.}
For an oriented $m$-component link $L\subset S^3$ with group $G$,
all Milnor invariants \cite{Mi1,Mi2} vanish, including those with
repeated indices, precisely when the preferred longitudes lie in
$\nil G$. We write $\bar\mu_L=0$. In this case the meridians induce
isomorphisms $F_m/\gamma_iF_m\cong G/\gamma_iG$ for every finite $i$.
Thus even when $G$ fails to be residually nilpotent, the completion
map $F_m\to\widehat{F}_m$ factors through the parafree group
$G/\nil G$. We first describe what this tells us about $G$.

\begin{mainthm}\label{th:residual}
Suppose $G$ is finitely generated and $G/\gamma_iG\cong
F_m/\gamma_iF_m$ for every finite $i$. Then $G/\nil G$ has a finite
classifying space and $H_j(G/\nil G)=0$ for all $j\ge2$.
The subgroup $\nil G$ is finitely normally generated in $G$ and
\[
 \gamma_{\omega+1}G=[G,\nil G]=\nil G,\qquad
 \ker(G\to G^{\ac})=\ker(G\to G^{\acy})=\nil G .
\]
\end{mainthm}

Here $G^{\ac}$ is Levine's algebraic closure \cite{Le} and
$G^{\acy}$ the acyclic closure of \cite{Sa}. Applying \Thm{residual}
to finite stages of the Vogel localization $E(BF_m)$ of a bouquet of $m$
circles gives the next result. This localization, used by Le Dimet in
high-dimensional link concordance \cite{LD}, inverts inclusions of
finite CW pairs with contractible quotient.

\begin{introcor}\label{co:loc}
There is a homotopy equivalence $E(BF_m)\simeq K(F_m^{\ac},1)$.
Both $F_m^{\ac}$ and $F_m^{\acy}$ embed naturally in $\widehat{F}_m$
and have trivial homology in degrees greater than one.
\end{introcor}

\Needspace{3.5\baselineskip}
\pdfbookmark[2]{Concordance and slicing}{introconcordance}
\subsection*{Concordance and slicing.}
What is the geometric meaning of $\bar\mu_L=0$? It holds for every
\emph{homology boundary link}, that is, a link whose group maps onto
the free group of rank equal to the number of components. It persists
under concordance and passage to sublinks. Levine and Orr ask whether
these operations account for all such links \cite[\S4.4, (6)]{LO}.

\begin{mainthm}\label{th:links}
\mbox{}
\begin{enumerate}
\item An oriented link in $S^3$ has all Milnor invariants zero if and
only if it is concordant to a sublink of a homology boundary link.
This condition is decidable from a link diagram. When it holds,
Orr's invariant $\theta_\omega$ is zero.
\item Every smooth link of $2$-spheres in $S^4$ bounds disjoint smooth
properly embedded $3$-balls in $B^5$. If $G$ is the link group, the
balls can be chosen so that inclusion of exteriors induces
$G\onto G/\nil G$.
\item Every locally flat PL link of $2d$-spheres in $S^{2d+2}$,
$d\ge1$, is slice in the locally flat PL category.
\end{enumerate}
\end{mainthm}

To prove (i), suppose the link has group $G$ and vanishing Milnor
invariants. Then \Thm{residual} supplies both ingredients of Levine's
concordance criterion \cite{Le}. The longitudes die in $F_m^{\ac}$ and
the fundamental class of zero surgery maps through $H_3(G/\nil G)=0$.
Finite normal generation of $\nil G$ and the identity
$\nil G=[G,\nil G]$ give a finite certificate for the simultaneous
vanishing of infinitely many invariants (\Sec{top:milnor}).

Orr's invariant takes values in $\pi_3(K_\omega)$, known to be
infinitely generated for $m\ge2$ \cite{FM}. In fact this group is
free abelian of rank $2^{\aleph_0}$ by \Cor{orr} and Whitehead's exact
sequence (\Sec{sec:homology}), yet links realize only zero.

Cochran asked for a geometric characterization of $\bar\mu_L=0$
and for a description up to concordance by fusions of boundary links
\cite[Problem~1.96(A)--(B)]{Kir}. Part~(i) and \cite{CL,COR}
give the fusion description. It yields one system of surfaces for
all lengths at once, extending the finite-stage viewpoint of
\cite{IO} and \cite[\S5.6]{AMY}.

\begin{introcor}\label{co:surfaces}
An oriented link $L\subset S^3$ has vanishing Milnor invariants if and
only if its components bound disjoint connected oriented smooth surfaces
in $B^4$, one per component, such that the preferred normal push-off
of each surface induces the trivial map on fundamental groups into
the exterior of their union.
Any two such systems of the same componentwise genera are smoothly
concordant relative to $L$.
\end{introcor}

Parts (ii) and (iii) extend Kervaire's slicing result for knots
to links \cite[\S4.4, (5)]{LO}. For $2$-spheres we use
\Thm{residual} in Cochran's slicing theorem \cite{C}. In all
positive even dimensions we use \Cor{loc} and Le Dimet's theory.
\Sec{top:cyl} also applies \Thm{residual} to Song's extended
longitudes \cite[Remark~4.8(2)]{So} and to the lower central length
of $3$-manifold groups \cite[Problem~3.78(A)]{Kir}.

\Needspace{3.5\baselineskip}
\pdfbookmark[2]{Free quotients and homology cobordism}{introfree}
\subsection*{Free quotients and homology cobordism.}
Let $c(Y)$ be the cut number of a connected $3$-manifold $Y$,
the largest rank of a free quotient of $\pi_1Y$. For a homology
handlebody of genus $g$, with the homology of a bouquet of $g$
circles, Harvey and Tweedy \cite[Questions~1.4--1.5]{HT} ask whether
$c(Y)\ge2$ for $g\ge3$ and whether $c(Y)\ge\lceil g/2\rceil$.
Suppose a closed $3$-manifold $M$ admits a map $F_m\to\pi_1M$
inducing isomorphisms on all lower central quotients.
Freedman \cite[Problem~3.79]{Kir} asks whether $M$ is integrally
homology cobordant to a manifold of cut number $m$.

\begin{mainthm}\label{th:freequot}
\mbox{}
\begin{enumerate}
\item For every $g\ge2$ there is a homology handlebody of genus $g$
and cut number one. The maximal residually nilpotent quotient of its
fundamental group is a one-ended, torsion-free, hyperbolic, virtually
compact special parafree group of rank $g$ and corank one.
\item For each $m\ge2$ there is an $m$-component link $L_m$ whose
zero surgery $M$ admits a meridian map $F_m\to\pi_1M$ inducing
isomorphisms on all lower central quotients of finite class.
Every closed $3$-manifold integrally homology cobordant to $M$
has cut number one, even for topological cobordisms.
\item The link $L_2$ is a sublink of a homology boundary link and is
not locally flat concordant to any homology boundary link.
\end{enumerate}
\end{mainthm}

Examples due to Cochran and Orr and to Livingston show that homology
boundary links need not be concordant to boundary links
\cite[eq.~(1)]{DHP}. Part~(iii) shows that even up to concordance
the class of homology boundary links is not closed under passage
to sublinks, answering \cite[\S4.4, (7)]{LO}.
Thus the word \emph{sublink} in \Thm{links}(i) is essential.

We start with a ribbon disk exterior whose group has only cyclic
free images. Its boundary is homology cobordant to a connected sum
of copies of $S^1\times S^2$. To obstruct free quotients throughout
a cobordism class we infect the ribbon link. Alexander modules of
finite covers then constrain the conjugacy classes of seven words.
A trace argument turns these constraints into a forbidden noncyclic
free image of the ribbon group.

\Needspace{3.5\baselineskip}
\pdfbookmark[2]{Acknowledgements}{introack}
\subsection*{Acknowledgements.}
We are grateful to K.~Orr for his valuable comments, for stimulating
discussions, and for his contributions to the field over many years.
We also thank R.~Magdiev and A.~Semidetnov for helpful discussions
of the problems addressed in this paper.

\Needspace{5\baselineskip}
\pdfbookmark[2]{Lean verification}{introlean}
\subsection*{Lean verification.}
We have verified Theorems~\ref{th:global}, \ref{th:local}, \ref{th:pro},
\ref{th:genus} and~\ref{th:residual} in Lean~4, together with
Corollaries~\ref{co:orr}, \ref{co:geometry}, \ref{co:parafree},
\ref{co:proint} and~\ref{co:loc}. We use simplicial models for
classifying spaces and Vogel localization. For \Cor{orr} we establish
a weak equivalence between the corresponding Kan loop groups.

The verification of Theorems~\ref{th:links} and~\ref{th:freequot} is partial.
For example, we verified the algorithm in \Thm{links}(i) for deciding
whether all Milnor invariants vanish in the diagram model. We also
verified the construction in \Thm{freequot}(i) of a freely indecomposable
parafree group of rank $g$ and corank one for each integer $g\ge2$.
\Cor{surfaces} has not been formalized.

The Lean code and a \href{https://github.com/madoka-wizard/pronilpotent-completions-and-concordance/blob/abfe7b2b6fd769b8a532512a49270835a7c626f4/docs/proof-map.md}{proof map}
specifying which results have been formalized are available at
\par\nobreak\smallskip
{\centering\small\url{https://github.com/madoka-wizard/pronilpotent-completions-and-concordance}\par}

\section{Finitely generated subgroups}\label{sec:local}

Put $\widehat{F}_{\ge i}=\ker(\widehat{F}\to F/\gamma_iF)$. Then $[\widehat{F}_{\ge i},\widehat{F}_{\ge j}]\le \widehat{F}_{\ge i+j}$ and
$\widehat{F}_{\ge i}/\widehat{F}_{\ge i+1}\cong\gamma_iF/\gamma_{i+1}F$. By Magnus--Witt the graded
Lie ring is free on $\mathcal X$. Order the free abelian layers and
compare at the first difference. This gives a bi-order on $\widehat{F}$ since
conjugation preserves each initial form. Every nontrivial subgroup
maps onto $\Z$ via its first nonzero layer.

\begin{lemma}\label{le:finite}
Nonidentity elements of $\widehat{F}$ have cyclic centralizers. For every
finitely generated $G\le \widehat{F}$ there is a finite $E\subseteq\mathcal X$
such that the retraction $\pi_E:\widehat{F}\to\widehat{F(E)}$ is injective on
$G$. In particular $G$ embeds in a free pro-$p$ group of finite rank
for every prime $p$.
\end{lemma}
\begin{proof}
If $g\in \widehat{F}_{\ge i}\setminus \widehat{F}_{\ge i+1}$ and $1\ne h\in C_{\widehat{F}}(g)$, their initial
forms commute. Over $\Q$ they span a line by Shirshov--Witt, since
an abelian free Lie algebra has dimension at most one. Thus $h$ also
has degree $i$. Projection embeds $C_{\widehat{F}}(g)$ in the intersection of
this line with the free abelian layer, which is cyclic.

For finite $E$, $\widehat{F(E)}$ embeds in the free pro-$p$ group
on $E$ since the nilpotent quotients are residually $p$
\cite[proof of Proposition~2.1]{JM}. The closure $G_E$ of $\pi_E(G)$
there is free pro-$p$ of rank bounded by the number of generators of
$G$. Choose $E$ maximizing
this rank. For finite $E'\supseteq E$ the epimorphism $G_{E'}\to G_E$
is then an isomorphism by Hopficity. Thus all these projections have
the same kernel on $G$. It is trivial since each nilpotent coordinate
uses only finitely many letters.
\end{proof}

\subsection*{The universal derivation.}
Fix $k=\Fp_2$ independently of $p$. Since $\widehat{F}$ is bi-orderable, $k[\widehat{F}]$
has a Linnell division ring $D$. For $J\le \widehat{F}$ the division closure
$D_J$ of $k[J]$ in $D$ is the Linnell division ring of $k[J]$
\cite[\S3]{OS}. We use left modules and put
\[
 I_R(J)=\ker(R[J]\to R),\qquad
 V_J=D\otimes_{k[J]} I_k(J),\qquad d_J(g)=1\otimes(g-1).
\]
The vectors $d_J(g)$ have defining relations
\begin{equation}\label{eq:der}
                 d_J(gh)=d_J(g)+g\,d_J(h).
\end{equation}
Indeed the $g-1$ for $g\ne1$ form a $k$-basis of $I_k(J)$ and
\eqref{eq:der} encodes the left action. Hence $V_J$ commutes with
directed unions of groups. Multiplication $V_J\to D$ takes $d_J(g)$
to $g-1$. Inside $J$ we can compute linear dependence over $D_J$
before extending scalars to $D$.

Now fix a finitely generated $1\ne G\le \widehat{F}$ and write $d=d_G$. We will use
\begin{equation}\label{eq:sep}
    g\ne1,\qquad d(h)\in Dd(g)
       \quad\Longrightarrow\quad h\in C_G(g).
\end{equation}
Indeed $C=C_G(g)$ is cyclic and maximal abelian. Embed $G$ in a free
pro-$2$ group by \Lem{finite}. Jaikin-Zapirain and Morales
\cite[Proposition~2.10]{JM}, with both subgroups equal to $G$, show that
$I_k(G)/k[G] I_k(C)$ embeds in its extension of scalars to $D_G$.
Their division ring agrees with ours by Hughes-free uniqueness
\cite[\S3]{OS}. The extended quotient kills $d(g)$, hence also
$d(h)$. Thus $h-1\in k[G] I_k(C)$, which means $hC=C$ in $k[G/C]$.

\subsection*{Division in one variable.}
Let $U\trianglelefteq G$ have finite index and let $\psi:U\onto\Z$.
Write $U=K\rtimes\ang t$, with $K=\ker\psi$ and $\psi(t)=1$. By
\cite[Lemmas~3.1--3.2]{OS}, for representatives $s$ of the cosets $Us$,
\[
 D_G=\bigoplus_s D_U s,\qquad
 D_U=\operatorname{Frac} D_K[t^{\pm1};\sigma],\qquad
 \sigma(a)=tat^{-1}.
\]
Write $\ldeg$ and $\udeg$ for the lowest and highest degrees.
For $x=f g^{-1}\ne0$ put $\deg_{\pm}(x)=\deg_{\pm}(f)-\deg_{\pm}(g)$.
The extreme terms are the corresponding right quotients of terms.
Common right denominators show these are well defined.
Put $\ldeg(0)=+\infty$ and $\udeg(0)=-\infty$.

For $a\in\Z$ let $L_a x$ and $H_a x$ be the unique Laurent polynomials
satisfying
\begin{equation}\label{eq:cuts}
 \udeg(L_a x)<a\le\ldeg(x-L_a x),\qquad
 \udeg(x-H_a x)<a\le\ldeg(H_a x).
\end{equation}
For $L_a$ subtract the lowest term until the lowest degree is at least
$a$. For $H_a$ start at the highest term. Both divisions are finite
and linear over $D_K$ on either side. The sum $\pi=L_0+H_0$ fixes Laurent
polynomials and satisfies $\ldeg(x-\pi x)\ge0$ and $\udeg(x-\pi x)<0$.

\begin{lemma}\label{le:char}
Let $G\ne1$ be a finitely generated subgroup of a free pro-$p$ group
and suppose $D_G$ exists. For any finite $\mathcal L\subset D_G$
there are $U,\psi$ as above with $[G:U]$ a power of $p$ and
\begin{equation}\label{eq:parts}
 sx=\sum_v x_{sv}v,\qquad L_a x_{sv},\,H_a x_{sv}\in k[U],\quad x\in\mathcal L,\quad a\in\Z.
\end{equation}
For some $N\trianglelefteq G$ with $N\le K$, $G/N$ has a finite subnormal series with infinite cyclic factors.
\end{lemma}
See the \hyperref[sec:choice]{Appendix} for the proof.
For $G\le \widehat{F}$ any prime $p$ works by \Lem{finite}.

\subsection*{The tree.}
For $A\le G$ let
\[
 L=\{g\in G\mid d(g)\in\Span_D d(A)\}.
\]
The identity $d(h^{-1}g)=h^{-1}(d(g)-d(h))$ gives $A\le L\le G$.

\begin{lemma}\label{le:trees}
Let $1\ne G\le \widehat{F}$ be finitely generated and $A\le G$. For any finite
$\mathcal L\subset D_G$ we can choose $U,\psi$ in \Lem{char} so that
$K$ is free and $G/L$ embeds $K$-equivariantly in the vertex set of
a tree with trivial edge stabilizers.
\end{lemma}
\begin{proof}
Choose $D_G$-coordinates adapted to the span of $d(A)$. Enlarge
$\mathcal L$ by the coordinates of $d$ on a finite generating set
of $G$ and apply \Lem{char}. In the coset basis write $b(g)\in D_U^q$
for $d(g)$. Then $b(ug)=b(u)+ub(g)$ for $u\in U$. By \eqref{eq:der}
the entries of $b(g)$ are $k[U]$-linear combinations of the $x_{sv}$
and satisfy \eqref{eq:parts} since $t$ shifts the cut by one.

\step{The map to a free module}
Choose a common right denominator $f$ for the $x_{sv}$.
Shift its degrees into $[0,a]$. Then every $b(g)f$ is a Laurent
polynomial. Put
\begin{equation}\label{eq:cut}
    \tau z=(L_a z,H_0 z),\qquad \tau b(g)\in Y=k[U]^q\oplus k[U]^q .
\end{equation}
For $z$ in the $D_K$-span of $b(G)$, $\tau z=0$ forces
$\ldeg(zf)\ge a$ and $\udeg(zf)<a$ in each coordinate.
Since $zf$ is a polynomial, $z=0$.

\step{Stabilizers}
Since $Y$ is free over $k[K]$, the affine action $u\cdot y=\tau b(u)+uy$
is the vertex action of a tree with finite, hence trivial, edge
stabilizers \cite[Example~5.3, Theorem~5.4]{DD}. If $u,v\ne1$ fix $y$, then
\[
        (u-1)^{-1}\tau b(u)=-y=(v-1)^{-1}\tau b(v).
\]
By $D_K$-linearity and injectivity of $\tau$ on this span,
$(u-1)^{-1}d(u)=(v-1)^{-1}d(v)$. By \eqref{eq:sep} the stabilizer
is abelian, hence cyclic in $\widehat{F}$. Thus $K$ is free \cite[I, \S5]{Se}.

Now project away from the span of $d(A)$ in the chosen basis and repeat.
The same denominator proves injectivity of $\tau$ on the projected
span. Thus $g,h$ give the same vertex precisely when
$d(g)-d(h)\in\Span_D d(A)$, or equivalently $gL=hL$.
In this second tree the vertex stabilizers need not be abelian.
They are free as subgroups of $K$, which suffices for \eqref{eq:tree}.
\end{proof}

\begin{proof}[Proof of \Thm{local}]
The assertion about $U$ follows by taking $A=1$ in \Lem{trees}.
Since $K$ is free and $U/K$ is infinite cyclic, $\cd_{\Z}U\le2$.
For any $\Z[G]$-module $M$ and $j>2$, restriction and corestriction
give $[G:U]\,H^j(G;M)=0$. Taking $p=2,3$
gives coprime indices, so $\cd_{\Z}G\le2$.

To apply Linton's criterion we exclude a mapping torus $J\le \widehat{F}$
of an injective endomorphism of a nontrivial finitely generated
free group. Write its defining relations as $sx_i=w_i(x)s$ and
let $\lambda:J\onto\Z$ send $s$ to $1$ and the $x_i$ to $0$.
Differentiation gives
\[
       s\,d_J(x_i)=d_J(w_i)+(w_i-1)d_J(s).
\]
Take coordinates over $D_J$ modulo the span of $d_J(s)$. If any
$d_J(x_i)$ survives, choose a coordinate of maximal $s$-degree among
all their nonzero coordinates. Multiplication by $s$ raises this degree
by one, whereas $d_J(w_i)$ is a $k[\ker\lambda]$-linear combination
of the $d_J(x_j)$. This is impossible. Thus by \eqref{eq:sep} every
$x_i$ lies in $C_J(s)\cap\ker\lambda=1$, since $C_J(s)$ is cyclic.

Now $U=K\rtimes\Z$ is finitely generated. For $K\ne1$ Linton's
criterion \cite[Corollary~1.2]{Li1} gives hyperbolicity and local
quasiconvexity of $U$ and \cite[Corollary~1.5]{Li2} gives virtual
compact specialness. Both results allow infinite-rank free kernels.
The case $K=1$ is immediate. These conclusions pass to $G$ by finite
index. For local quasiconvexity, intersect a finitely generated subgroup
with $U$ and use the quasi-isometric inclusions of finite-index subgroups.
As $G$ is torsion-free, a Rips complex at sufficiently large scale
gives a finite classifying space \cite[III.$\Gamma$]{BH}.

By Haglund--Wise \cite{HW} a finite-index subgroup $G_0\le G$ embeds
in a right-angled Artin group, hence in $\GL_d(\Z)$. The induced
representation on $\Z[G]\otimes_{\Z[G_0]}\Z^d$ is faithful. A kernel
element fixes the summand indexed by $G_0$, so lies in $G_0$ and acts
trivially on $\Z^d$. The case $G=1$ is immediate.
\end{proof}

\Needspace{3.5\baselineskip}
\pdfbookmark[2]{Baumslag's problems}{baumslagproof}
\begin{proof}[Proof of \Cor{geometry}]
Let $Q$ be parafree of rank $r$. Lift a basis of $H_1(Q)$ to
obtain a map $F\to Q$. For each $i\ge2$, compose the induced map
$F/\gamma_i F\to Q/\gamma_i Q$ with any isomorphism back to
$F/\gamma_i F$. The composite is invertible on the abelianization,
hence on every lower central layer by Magnus--Witt. Indeed, the
associated graded Lie ring is free on the first layer, truncated in
degrees $\ge i$. Induction up the central extensions shows that the
composite is an automorphism. This works for infinite $r$ as well.
Taking inverse limits gives $Q\into\widehat Q\cong \widehat{F}$ since $\nil Q=1$.

If $Q$ is finitely generated, \Thm{local} gives integral linearity,
hyperbolicity and finite presentability. Hyperbolic groups are
biautomatic and have solvable conjugacy problem
\cite[\S\S5.2, 6.3]{HRR}. More generally, every finitely generated
subgroup of $\widehat{F}$ has trivial Frattini subgroup by Kapovich \cite{Ka}
and torsion-freeness.

For finitely generated $A,B\le Q$, apply \Thm{local} to $\ang{A,B}$.
Both subgroups are quasiconvex in this group. Along a geodesic joining
two points of $A\cap B$, every vertex is within a fixed distance of
some $a\in A$ and some $b\in B$. There are only finitely many possible
values of $a^{-1}b$. Choose one pair $(a_0,b_0)$ for each value.
Then $aa_0^{-1}=bb_0^{-1}\in A\cap B$ is uniformly close to the vertex.
Thus $A\cap B$ is quasiconvex and is generated by the bounded steps
obtained by replacing successive vertices by nearby intersection points.
\end{proof}

\Needspace{3.5\baselineskip}
\pdfbookmark[2]{Cyclic covers}{cycliccovers}
\begin{lemma}\label{le:cyclic}
Let $X$ be finitely generated with free pro-$p$ completion.
Suppose $U\trianglelefteq X$ has $p$-power index and
$U=K\rtimes\ang t$ with $K$ free and $\ang t\cong\Z$.
Then $H_2(U)=0$. If $H_3(X;\Fp_p)=0$, then $H_2(X)=0$.
\end{lemma}
\begin{proof}
Put $k=\Fp_p$ and write $b_j$ for Betti numbers over $k$.
For $n\ge0$ set $U_n=K\rtimes\ang{t^{p^n}}$. We shall show that
$b_2(U_n)=p^n b_2(U)$ and that these numbers are bounded.

The pro-$p$ completions of $U_n$ and $U$ are their closures in the
free pro-$p$ completion of $X$, with indices preserved. Indeed,
if $B\trianglelefteq A$ has $p$-power index, any normal subgroup of
$p$-power index in $B$ contains one normal in $A$ of $p$-power
index. Just intersect its finitely many $A$-conjugates, all normal
in $B$. Apply this twice to $U_n\trianglelefteq U\trianglelefteq X$.
Since $b_1$ is the generator rank of the pro-$p$ completion, the
Schreier formula gives
\[
                 b_1(U_n)-1=p^n(b_1(U)-1).
\]
Let $M=H_1(K;k)$, with $t$ acting by conjugation, and put
$f_n=t^{p^n}-1$. Since $K$ is free, the homology sequence for
$U_n$ gives
\[
      b_1(U_n)-1=\dim_k M/f_nM,\qquad
      b_2(U_n)=\dim_k\ker(f_n:M\to M).
\]
Choose a finite subset of $K$ that together with $t$ generates $U$.
Its conjugates by powers of $t$ generate $K$, so $M$ is finitely
generated over the principal ideal domain $R=k[t^{\pm1}]$. Write
$M=R^d\oplus M_0$ with $\dim_k M_0<\infty$. On $M_0$ the kernel
and cokernel of $f_n$ have equal dimension. On $R$ their dimensions
are $0$ and $p^n$. Hence
\[
 b_2(U_n)=b_1(U_n)-1-p^nd=p^n b_2(U),
 \qquad b_2(U_n)\le\dim_k M_0 .
\]
Thus $H_2(U;k)=0$. Since $H_2(U)\cong H_1(K)^{\ang t}$ is free
abelian and $H_2(U)/pH_2(U)$ embeds in $H_2(U;k)$, we get $H_2(U)=0$.

Transfer gives $[X:U]H_2(X)=0$.
If $H_3(X;k)=0$, the coefficient sequence makes multiplication by $p$
injective on $H_2(X)$, so $H_2(X)=0$.
\end{proof}

\Needspace{3.5\baselineskip}
\pdfbookmark[2]{Proof of the strong parafree conjecture}{parafreeproof}
\begin{proof}[Proof of \Cor{parafree}]
For $Q\ne1$ take $U$ as in \Thm{local}(i). The map $F_r\to Q$ above
induces an isomorphism on pro-$p$ completions since every finite
$p$-group is nilpotent. By \Thm{local}(ii), $\cd_{\Z}Q\le2$.
Thus \Lem{cyclic} gives $H_2(Q)=0$, as required.
\end{proof}

\Needspace{3.5\baselineskip}
\pdfbookmark[2]{Surface subgroups}{surfacegroups}
\begin{prop}\label{pr:surface}
Baumslag's parafree group $\ang{a,b,t\mid a^2b^2=t^3}$ of rank two
contains the fundamental group of every closed orientable surface
of genus at least two.
\end{prop}
\begin{proof}
For parafreeness see \cite[\S6, p.~5]{Ba}, replacing the third
generator by its inverse. Write $w=a^2b^2$. The group is the amalgam
$F(a,b)*_{\ang w}\ang t$ with $w=t^3$. Let $H$ be the kernel of the
map $F(a,b)\to\Z/2$ sending both $a$ and $b$ to $1$.
The Schreier basis $a^2,ba^{-1},ab$ has product $w$. Hence
$z=a^2$, $x=ab$ and $w$ also form a free basis of $H$.

Since $t$ centralizes $w$, the inclusion of $H$ extends to
\[
 \ang{H,s\mid sws^{-1}=b^{-1}wb}\longrightarrow F(a,b)*_{\ang w}\ang t,
 \qquad s\longmapsto b^{-1}t.
\]
As $b^{-1}wbw^{-1}=b^{-1}a^2ba^{-2}$, the relation in our basis is
\[
                  sws^{-1}w^{-1}=x^{-1}zxz^{-1},
\]
the genus-two surface relation.

To check injectivity, substitute $b^{-1}t$ for $s$ in a reduced HNN
word. In $shs^{-1}$ and $s^{-1}hs$ the elements between opposite
powers of $t$ are $h$ and $bhb^{-1}$, respectively. Neither lies in
$\ang w$ by reducedness. Between equal powers we find $hb^{-1}$ or $bh$,
both outside $H\supset\ang w$. Thus any word containing a stable
letter stays reduced in the amalgam. The normal form theorem gives
the required embedding in genus two. A connected cyclic cover of
degree $g-1$ of a genus-two surface has genus $g$.
\end{proof}

\section{Relative augmentation modules}\label{sec:pairs}
Let $A\le G\le \widehat{F}$, with $G$ finitely generated. For $R=\Z$ or $k$ put
\[
 T_R(G,A)=I_R(G)/R[G] I_R(A) \cong \ker\bigl(R[G/A]\to R\bigr).
\]
Here $R[G] I_R(A)\cong R[G]\otimes_{R[A]} I_R(A)$ by exactness of induction.

\begin{lemma}\label{le:descent}
Let $U,K,N$ be as in \Lem{char}. If an $R[G]$-module $M$ is projective
over $R[K]$, then $\pd_{R[G]}M\le1$. For $R=k$ we also have
$\Tor_1^{k[G]}(D_G,M)=0$.
\end{lemma}
\begin{proof}
For $U=K\rtimes\ang t$ we have the exact sequence
\begin{equation}\label{eq:shift}
 0\longrightarrow R[U]\otimes_{R[K]}M
   \xrightarrow{\rho-1} R[U]\otimes_{R[K]}M \longrightarrow M\longrightarrow0,
 \qquad \rho(u\otimes v)=ut\otimes t^{-1}v .
\end{equation}
Identify $t^j\otimes v$ with $t^jv$ in the $j$th copy of $M$.
Then $\rho$ is the shift and the last map is summation. The induced
modules are projective, so $\pd_{R[U]}M\le1$. Since $N\le K$ and $R[K]$
is free over $R[N]$, the restriction of $M$ to $N$ is projective.
Along the cyclic factors from $N$ to $G$, \eqref{eq:shift} raises the
bound by at most one per step. Thus $d=\pd_{R[G]}M$ is finite.

If $d>1$, write any $R[G]$-module $L$ as a quotient of
$R[G]\otimes_{R[U]}L$ by multiplication. Since $\Ext^{d+1}_{R[G]}(M,-)=0$,
this gives a surjection
\[
     0=\Ext^d_{R[U]}(M,L)\cong\Ext^d_{R[G]}(M,R[G]\otimes_{R[U]}L)
                       \onto\Ext^d_{R[G]}(M,L)
\]
by Shapiro's lemma, as finite-index induction equals coinduction.
This contradicts the definition of $d$.

For $R=k$, the skew Laurent ring $D_K[t^{\pm1};\sigma]$ is isomorphic
to $D_K\otimes_{k[K]}k[U]$ as a right $k[U]$-module. Thus
$\Tor_1^{k[U]}(D_K[t^{\pm1};\sigma],M)=\Tor_1^{k[K]}(D_K,M)=0$.
The Ore localization $D_U$ is flat over this ring. Hence
$\Tor_1^{k[U]}(D_U,M)=0$, which proves the claim since
$D_G\cong D_U\otimes_{k[U]}k[G]$ as right $k[G]$-modules.
\end{proof}

We use two elementary observations. First, if a nonempty $K$-set
$X$ embeds in the vertices $Y$ of a tree with trivial edge
stabilizers and free stabilizers on $Y\setminus X$, then
\begin{equation}\label{eq:tree}
                     \ker(R[X]\to R)\ \text{is projective over }R[K] .
\end{equation}
Indeed, $\ker(R[Y]\to R)$ is free on oriented edge orbits, and
the quotient by $\ker(R[X]\to R)$ is $R[Y\setminus X]$. Each
complementary orbit module has projective dimension at most one
by induction from its stabilizer. We may also adjoin free orbits to
$Y$, since this adds free summands to the augmentation kernel.

Second, for $J\le \widehat{F}$, a projective $k[J]$-module $M$ with
$\dim_D(D\otimes_{k[J]}M)<\infty$ is finitely generated. Embed $M$
as a summand of a free module. A basis of the extended summand uses
only finitely many coordinates. Since $k[J]\into D$, the original
summand lies in that finite subsum and is its image under the retraction.

\begin{lemma}\label{le:span}
The subgroup $L=\{g\in G\mid d_G(g)\in\Span_D d_G(A)\}$ is finitely
generated. The map $V_L\to V_G$ is injective with image $\Span_D d_G(A)$.
Moreover $\Tor_1^{k[G]}(D,I_k(G))=0$.
\end{lemma}
\begin{proof}
Assume $G\ne1$. Apply \Lem{trees} with $p=2$. By \eqref{eq:tree} and \Lem{descent},
\[
 \pd_{R[G]}T_R(G,L)\le1,\qquad \Tor_1^{k[G]}(D,T_k(G,L))=0 .
\]
Tensoring the defining sequence over $k[G]$ with $D$ therefore embeds
$V_L$ in $V_G$. Its image is $\Span_D d_G(A)$ by the definition of $L$
and the inclusion $A\le L$.

Choose a finite free module mapping onto $I_k(G)$ and let $M$ be the
kernel of its composite onto $T_k(G,L)$. The dimension bound makes
$M$ projective and the Tor vanishing makes $D\otimes_{k[G]} M$
finite-dimensional. Thus $M$ and its image $k[G] I_k(L)$ are finitely
generated. Some finite list $\ell_i-1$ with $\ell_i\in L$ therefore
generates $k[G] I_k(L)$. Projecting to $k[G/\ang{\ell_i}]$ shows that
every $\ell\in L$ belongs to $\ang{\ell_i}$.

Taking $A=1$ gives $L=1$ since $d_G(g)$ maps to $g-1$. This proves
the last assertion.
\end{proof}

\begin{prop}\label{pr:pair}
Suppose $A$ is finitely generated and $V_A\to V_G$ is an isomorphism.
Then $\pd_{R[G]}T_R(G,A)\le1$ for $R=k,\Z$, and
\begin{equation}\label{eq:acyclic}
          D\otimes_{k[G]}T_k(G,A)=0=\Tor_1^{k[G]}\bigl(D,T_k(G,A)\bigr).
\end{equation}
\end{prop}
\begin{proof}
Assume $A\ne G$ and write $T=T_k(G,A)$. Apply $D\otimes_{k[G]}-$ to
\[
 0\longrightarrow k[G]\otimes_{k[A]}I_k(A)\longrightarrow I_k(G)
     \longrightarrow T\longrightarrow0 .
\]
The isomorphism $V_A\to V_G$ and \Lem{span} give \eqref{eq:acyclic}.
A finite presentation of $G$ gives one of $I_k(G)$. Adding $a-1=0$
for generators $a$ of $A$ gives a finite presentation of $T$.

\step{A finite presentation over $k[K]$}
Take a free resolution $C_*\to T$ finite in degrees zero and one.
By \eqref{eq:acyclic}, over $D_G$ the complex $C_*$ is exact in these
degrees, since extension to $D$ is faithful. Choose maps $\eta_i$ over
$D_G$ with
\[
          \partial\eta_0=1,\qquad \partial\eta_1+\eta_0\partial=1.
\]
Apply \Lem{trees} for $p=2$ to the entries of $\eta_0,\eta_1$.
Only finitely many entries are nonzero even if $C_2$ has infinite
rank. The proof of the lemma enlarges this finite set before
applying \Lem{char}.
In coset bases over $k[U]$, \eqref{eq:parts} gives $k[K]$-linear maps
$s_i=\pi\eta_i:C_i\to C_{i+1}$.

Put $e=1-\partial s-s\partial$ in degrees zero and one. Then
$e_0\partial=\partial e_1$ and $e_0$ induces the identity on $T$.
Since $\pi$ fixes polynomials, on $C_i$ we have
\[
               e_i=\pi\partial(1-\pi)\eta_i .
\]
The finitely many relevant boundary entries have degrees in some
$[-b,b]$. Each coordinate $z$ of $(1-\pi)\eta_i(x)$ satisfies
$\ldeg(z)\ge0$ and $\udeg(z)<0$. Thus $\pi$ after $\partial$ retains
only degrees in $[-b,b)$, so $e_i(C_i)$ lies in a finite free
$k[K]$-summand $F_i$ of $C_i$.

Enlarge $F_0$ by finitely many basis vectors to contain $\partial F_1$.
Since $e_0$ induces the identity on $T$, the map $F_0\to T$ is onto and
\[
 \ker(F_0\to T)=(1-e_0)F_0+\partial F_1 .
\]
Indeed both terms lie in the kernel, and for $x=\partial y\in F_0$
we have $x=(1-e_0)x+\partial e_1y$. This gives a finite presentation
of $T$ over $k[K]$.

\step{Moving a finite presentation}
Only finitely many elements of $K$ occur in the presentation matrix.
They generate a subgroup $B\le K$, and for a $k[B]$-module $T_0$ we have
\[
              T|_K\cong k[K]\otimes_{k[B]}T_0 .
\]
Multiplication by $t^n$ on $T$ gives a second description, induced
from $t^nBt^{-n}$ with the transported action on $T_0$.

Only finitely many double cosets $BgB$ in $U$ satisfy
$B\cap gBg^{-1}\ne1$. Indeed, $B$ is quasiconvex in the hyperbolic
group $U$ by \Thm{local}. In a nontrivial intersection choose $b$
of arbitrarily large word length, using torsion-freeness.
In the geodesic quadrilateral $(1,b,bg,g)$ the midpoint of $[1,b]$
must be uniformly close to $[g,bg]$ once $|b|/2$ exceeds $|g|$ by
more than the thinness constant. These two sides lie uniformly
close to $B$ and $gB$. Hence $BgB$ contains a representative of
uniformly bounded length.

Since $\psi(B)=0$, for large $n$ none of these double cosets meets
$Kt^n$. Equivalently $B$ acts freely on $K/(t^nBt^{-n})$. The second
description of $T$ now makes $T|_B$ free over $k[B]$, by taking a
$k$-basis in one fiber per orbit and translating it.
In the first description the fiber over $B$ is a $k[B]$-summand
isomorphic to $T_0$. Thus $T_0$ is projective, and induction gives
projectivity of $T|_K$.

\step{Integral coefficients}
Apply \cite[Theorem~5.4]{DD} to the projective $k[K]$-module $T$ with
derivation $u\mapsto uA-A$. The resulting affine vertex set contains
$G/A$ by $gA\mapsto gA-A$. Formula~\eqref{eq:tree} gives projectivity
of $T_{\Z}(G,A)$ over $\Z[K]$. Now \Lem{descent} gives both bounds.
\end{proof}

\section{The integral resolution}\label{sec:global}

To pass from finitely generated subgroups to $\widehat{F}$ we need the
following stabilization result.

\begin{lemma}\label{le:stable}
Let $\Lambda=k[\widehat{F}]$. Suppose $(J_i)$ is a directed increasing family of
projective submodules of $\Lambda^n$, $n<\infty$, such that each
inclusion induces an isomorphism $D\otimes_\Lambda J_i\to D^n$.
Then the union equals some $J_i$.
\end{lemma}
\begin{proof}
Choose a basis $b_1,\ldots,b_n$ of $D^n$ in one member $J_0$
and restrict to the cofinal family containing $J_0$. Write $\mathcal B$ for
the matrix with these rows.

\step{A nilpotent quotient}
Apply the \hyperref[sec:choice]{finite division lemma} of the Appendix
to the entries of $\mathcal B^{-1}$ in $D$. Use finite series in $\widehat{F}$ with
infinite cyclic central factors. Such a series ending at $N$ can
always be continued to separate any finite subset of $N$. Indeed,
some projection $\widehat{F}\to F(E)/\gamma_i F(E)$ with $E$ finite separates
the subset. Pull back a central series with infinite cyclic factors
of this free nilpotent group to $N$, omitting repetitions.

For the resulting last term $N$, put $S=D_N*(\widehat{F}/N)\subseteq D$.
This iterated skew Laurent polynomial ring over $D_N$ is left
Noetherian. For the subring $R$ generated by $\Lambda$ and the
entries of $\mathcal B^{-1}$ the lemma gives
\begin{equation}\label{eq:intersection}
                           R\cap S=\Lambda.
\end{equation}

\step{Recovering the original submodule}
We claim that $J_i=SJ_i\cap\Lambda^n$ for every $i$.
By \Sec{sec:pairs}, $J_i$ is finitely generated. Choose a split
embedding $j:J_i\to\Lambda^q$. Our hypothesis extends it to
$\bar j:D^n\to D^q$. Its matrix is $\mathcal B^{-1}$ times the matrix with
rows $j(b_\ell)$, so $\bar j(\Lambda^n)\subseteq R^q$. Also
$\bar j(SJ_i)\subseteq S^q$. By \eqref{eq:intersection},
$\bar j(SJ_i\cap\Lambda^n)\subseteq\Lambda^q$. Applying the retraction
gives the claim, since its extension to $D$ is left inverse to $\bar j$.

The $SJ_i$ stabilize by Noetherianity, hence so do the $J_i$.
\end{proof}

\subsection*{Choosing the subgroups.}
Choose $X\subset \widehat{F}$ such that $d_{\widehat{F}}(X)$ is a basis of $V_{\widehat{F}}$.
For each $x\in \widehat{F}$ there is a finite $X_x\subset X$ and a finitely
generated subgroup $B_x$ containing $x$ and $X_x$ such that
\begin{equation}\label{eq:basis}
                     d_{B_x}(X_x)\text{ is a basis of } V_{B_x}.
\end{equation}
Indeed, write $d_{\widehat{F}}(x)$ as a combination of $d_{\widehat{F}}(X_x)$. By the
presentation \eqref{eq:der}, this relation already holds in $V_G$
for some finitely generated $G$ containing $x$ and $X_x$.
Apply \Lem{span} to $\ang{X_x}\le G$ and take $B_x$ to be the
subgroup it provides.
The resulting vectors span $V_{B_x}$ by the lemma, and they are
independent because their images in $V_{\widehat{F}}$ are independent.

The basis property \eqref{eq:basis} is preserved under joins.
If a subgroup is generated by any collection of $B_x$ and
any subset of $X$, the union of the corresponding $X_x$ and that
subset gives a basis of its derivative space. Spanning follows from
the product rule, independence from the map to $V_{\widehat{F}}$.

\subsection*{One step of the filtration.}
For $H\le \widehat{F}$ write $M_R(H)=R[\widehat{F}] I_R(H)\subseteq I_R(\widehat{F})$. Start at
$H=\ang{X}$, adjoin the $B_x$ in a well-order of $\widehat{F}$, and take
unions at limit ordinals. At a successor step $H\le H'=\ang{H,B_x}$
we must prove
\begin{equation}\label{eq:step}
         \pd_{\Z[\widehat{F}]}\bigl(M_{\Z}(H')/M_{\Z}(H)\bigr)\le1 .
\end{equation}
Let $C_i$ range over subgroups generated by $X_x$, finitely many
earlier $B_y$, and finitely many elements of $X$. Put
$G_i=\ang{C_i,B_x}$. These pairs form a directed family with
initial pair $(\ang{X_x},B_x)$. By the preceding paragraph,
$V_{C_i}\to V_{G_i}$ is an isomorphism. Hence the modules
\[
 Y_{i,R}=\frac{M_R(G_i)}{M_R(C_i)}
      \cong R[\widehat{F}]\otimes_{R[G_i]}T_R(G_i,C_i)
\]
have projective dimension at most one by \Prop{pair} and exact
induction. Their direct limit is $M_R(H')/M_R(H)$. All transition
maps are onto, since every $Y_{i,R}$ is generated by the images of
$b-1$ for $b\in B_x$.

Choose a finite free surjection $k[\widehat{F}]^n\onto Y_{0,k}$, using finite
generation of $B_x$, and let $J_i$ be the kernels of its composites
onto $Y_{i,k}$. These kernels are projective. By \Prop{pair} and
induction,
\[
     D\otimes_{k[\widehat{F}]}Y_{i,k}=0=\Tor_1^{k[\widehat{F}]}(D,Y_{i,k}).
\]
Thus $D\otimes_{k[\widehat{F}]}J_i\to D^n$ is an isomorphism.
By \Lem{stable} the kernels stabilize and every subsequent transition
over $k$ is an isomorphism.

Each $Y_{i,\Z}$ is free abelian by the permutation module description
and induction. Each surjection therefore splits over $\Z$, and
reduction modulo two takes its kernel to the kernel of the transition
over $k$. A free abelian group with zero reduction modulo two is
zero. Thus the integral system also stabilizes. Its limit is already
one of the $Y_{i,\Z}$, proving \eqref{eq:step}.

\subsection*{Assembling the resolution.}
Initially $M_k(\ang X)$ is free on $x-1$, $x\in X$, since a relation
would give a relation in $V_{\widehat{F}}$ and $k[\widehat{F}]\into D$. The same holds over
$\Z$ by dividing any nonzero relation by the largest common power of
two and reducing. The filtration is continuous and exhausts
$I_{\Z}(\widehat{F})$, since $x\in B_x$ for all $x\in \widehat{F}$.

By \eqref{eq:step} the horseshoe lemma extends a length-one projective
resolution at each successor step by a direct sum in each degree.
At limits take unions. Exactness is preserved and the terms remain
projective, being direct sums of the successive complements.
Splicing with the augmentation sequence gives $\cd_{\Z}\widehat{F}\le2$.

Restriction to $B\le \widehat{F}$ preserves projectives and gives the asserted
vanishing in degrees at least three. Moreover $H_2(B)$ embeds in
the coinvariants of the top projective, a direct summand of a free
abelian group. Thus $H_2(B)$ is free abelian. The same argument
shows that $H_2(B;M)$ is torsion-free if $M$ is torsion-free over $\Z$.

\section{Second homology and Orr's space}\label{sec:homology}

\begin{proof}[Completion of the proof of \Thm{global}]
Let $r\ge2$. The bar complex gives
$\rank H_2(\widehat{F})\le |\widehat{F}|\le r^{\aleph_0}$. We first find a quotient of
$H_2(\widehat{F}_2)$ that both gives the finite-rank lower bound and
detects independent classes in arbitrary rank.

\step{A quotient in rank two}
Write $F_2=F(a,b)$. Map it onto the Klein bottle group
$C=\Z\rtimes\ang b$ by sending $a$ to $1$ in the additive factor,
where $b$ acts by negation. Then $H_2(C)=0$ and
$\gamma_i C=2^{i-1}\Z$ for $i\ge2$. Hence
$\widehat C=\ZZ\rtimes\ang b$, where $\ZZ$ denotes the additive
group of $2$-adic integers.

For a free presentation of a finitely presented group with zero
second homology, the induced map on second homology of the
completions is onto \cite[Proposition~2.2]{FM}. Thus we have
\begin{equation}\label{eq:klein}
        H_2(\widehat{F}_2)\ \onto\ H_2(\widehat C)
                  \ \cong\ \bigwedge\nolimits_{\Z}^2 \ZZ .
\end{equation}
For the isomorphism use the homology sequence of the extension by
$\Z$. Negation acts trivially on the exterior square and has no
nonzero fixed vector in $\ZZ$. After tensoring with $\Q$ the right
side becomes $\bigwedge^2_{\Q}\Q_2$, of dimension $2^{\aleph_0}$ since
$\Q_2$ has that cardinality and $\Q$ is countable.
Retraction onto two generators proves the result for finite $r$.

\step{Independent classes in infinite rank}
Fix $\alpha\in H_2(\widehat{F}_2)$ with nonzero rational image $v$
in \eqref{eq:klein}. For infinite $r$ index a basis of $F$ by $b$
and letters $y_w$ for all nonempty finite words $w$ on an alphabet
of cardinality $r$. For each infinite word $s$ let $s|n$ be its
prefix of length $n$. Define $f_s:\widehat{F}_2\to \widehat{F}$ by
\[
       b\longmapsto b,\qquad
       a\longmapsto\prod_{n\ge1}[y_{s|n},{}_{n}b],
\]
where $[z,{}_{n}b]$ means $n$ successive commutators with $b$
and $[z,b]=z^{-1}b^{-1}zb$. The $n$th term lies in $\widehat{F}_{\ge n+1}$,
so the product and the map are defined on each nilpotent quotient.

In any finite collection of distinct infinite words choose one, $s$, and a
prefix $w=s|n$ shared by none of the others. Map $\widehat{F}\to\widehat C$
by keeping $b$, sending $y_w$ to $1\in\ZZ$ and killing the remaining
letters. All other composites factor through $\ang b$. The chosen
composite is the map of \eqref{eq:klein} followed on groups by
multiplication by $(-2)^n$ on $\ZZ$, fixing $b$. Indeed,
$[z,b]=-2z$ there. It sends $\alpha$ to $4^n v\ne0$ rationally.
This separates the classes $(f_s)_*\alpha$ and proves independence.

There are $r^{\aleph_0}$ such words. Freeness was proved in
\Sec{sec:global}, so this completes the computation of $H_2(\widehat{F})$.
Finally $H_2(\widehat{F})\ne0$ gives $2\le\hd_{\Z}\widehat{F}\le\cd_{\Z}\widehat{F}\le2$.
\end{proof}

\subsection*{Finite rank.}
Assume $2\le r<\infty$ for the rest of this section. We need the
equalities $\widehat{F}_{\ge i}=\gamma_i\widehat{F}$ and the fact that the free generators
$x_1,\ldots,x_r$ normally generate $\widehat{F}$. Both follow from
\begin{equation}\label{eq:width}
          \widehat{F}_{\ge i}=\left\{\prod_{j=1}^r[y_j,x_j]\ \middle|\
                       y_j\in \widehat{F}_{\ge i-1}\right\},\quad i\ge2.
\end{equation}
To obtain a given element start with $y_j=1$. Correct an error in
degree $n\ge i$ by multiplying the $y_j$ by elements of $\widehat{F}_{\ge n-1}$.
In degree $n$ the correction is $\sum_j[Y_j,x_j]$, with $Y_j$
the initial forms of the multipliers. Such brackets span degree $n$
in the free Lie ring. The corrections converge, proving
\eqref{eq:width}. Induction gives $\widehat{F}_{\ge i}=\gamma_i\widehat{F}$. Taking $i=2$
gives normal generation since $\widehat{F}/\widehat{F}_{\ge 2}=\Z^r$.

\begin{proof}[Proof of \Cor{orr}]
Normal generation makes the mapping cone $K_\omega$ simply connected.
The map $BF\to B\widehat{F}$ is an isomorphism on $H_1$, so \Thm{global} and the cofiber
sequence give
\[
 \widetilde H_j(K_\omega)=
 \begin{cases} H_2(\widehat{F})\cong\Z^{(2^{\aleph_0})} & j=2,\\ 0 & j\ne2.\end{cases}
\]
Represent a basis by spheres using Hurewicz. The resulting map
$\bigvee_{2^{\aleph_0}} S^2\to K_\omega$ is a homology equivalence between
simply connected CW complexes, hence a homotopy equivalence.
\end{proof}

Whitehead's exact sequence \cite[\S2.1]{FM} gives
\[
 \pi_3(K_\omega)\cong\Gamma\bigl(H_2(\widehat{F})\bigr)\cong
 \bigl(H_2(\widehat{F})\otimes_{\Z}H_2(\widehat{F})\bigr)^{\mathfrak S_2}.
\]
Here $\Gamma$ is Whitehead's quadratic functor. Since $H_2(\widehat{F})$
is free abelian, the map induced by $a\mapsto a\otimes a$ sends a
basis of $\Gamma(H_2(\widehat{F}))$ to the diagonal tensors and symmetric
pairs. Moreover,
\[
 \dim_{\Q}\bigl(\pi_j(K_\omega)\otimes\Q\bigr)=2^{\aleph_0},\qquad j\ge2 .
\]
For the lower bound, take disjoint blocks of $j-1$ spheres and one basic
Whitehead product on each block. These have infinite order by
Hilton--Milnor, and retractions separate them. Every homotopy class
comes from a finite subwedge, giving the upper bound. For $r\le1$
the cofiber is contractible.

For a trivial module $M$, the universal coefficient theorem gives
$H_2(\widehat{F};M)\cong H_2(\widehat{F})\otimes_{\Z}M$ and
$H^2(\widehat{F};\Z)\cong\prod_{2^{\aleph_0}}\Z$.
There is even a proper subgroup of $H_2(\widehat{F})$ whose basis reduces
to a basis of $H_2(\widehat{F})/nH_2(\widehat{F})$ for every $n\ge2$.
Take the kernel of any surjection $H_2(\widehat{F})\onto\Q^{(2^{\aleph_0})}$.
It is free abelian, and its inclusion induces an isomorphism modulo
$n$ because the quotient is uniquely divisible.

\begin{prop}\label{pr:covers}
Let $B$ be a normal subgroup of $\widehat{F}$ of $p$-power index.
For $R=\Z/p^e\Z$ with $e\ge1$, the conjugation action gives
\[
             H_2(B;R)\cong R[\widehat{F}/B]^{(2^{\aleph_0})} .
\]
Inclusion identifies the coinvariants with $H_2(\widehat{F};R)$ and transfer
identifies $H_2(\widehat{F};R)$ with the invariants.
\end{prop}
\begin{proof}
Put $\Pi=\widehat{F}/B$. The ideal $J=(p,I_R(\Pi))$ of $R[\Pi]$ is nilpotent. Modulo $p$
this follows by induction on $|\Pi|$, factoring out a central element
$z$ of order $p$ and using $(z-1)^p=0$. Thus a power of $J$ lies in
$pR[\Pi]$.

We claim that $R[\Pi]\otimes_{\Z[\widehat{F}]} I_{\Z}(\widehat{F})$ is free over
$R[\Pi]$ on the differences $x_j-1$. Maps into a left $R[\Pi]$-module
$M$ correspond to derivations
$\widehat{F}\to M$, equivalently to lifts of $\widehat{F}\to\Pi$ to $M\rtimes\Pi$.
The latter group is nilpotent since $\Pi$ is nilpotent and iterated
commutators with $M$ lie in $J^iM$ after $i$ steps. By
\eqref{eq:width}, maps to a nilpotent group are determined by the
$x_j$, and every choice of images extends from $F$. Thus the
derivation values are arbitrary and determine the map uniquely.

Tensor a length-one projective resolution of $I_{\Z}(\widehat{F})$ with
$R[\Pi]$ on the left. The resulting map has free cokernel, so its image
is projective and its kernel $H_2(\widehat{F};R[\Pi])$ is projective as well.
Both splittings persist after reduction modulo $J$. The reduced
kernel is $H_2(\widehat{F};\Fp_p)$ of dimension $2^{\aleph_0}$. Lifting
a basis gives a surjection $R[\Pi]^{(2^{\aleph_0})}\onto H_2(\widehat{F};R[\Pi])$
by nilpotence of $J$. It splits and its kernel vanishes modulo $J$,
hence vanishes.

Shapiro's lemma identifies $H_2(\widehat{F};R[\Pi])$ with $H_2(B;R)$, with
left multiplication on $R[\Pi]$ corresponding to conjugation. Inclusion and
transfer correspond to augmentation and the norm
$1\mapsto\sum_{g\in\Pi}g$, respectively. The assertions follow on
each copy of the regular module.
\end{proof}

\section{The nilpotent residual and localization}\label{sec:residual}
\begin{proof}[Proof of \Thm{residual}]
Since $\nil G\le\gamma_iG$ for every finite $i$, the residually
nilpotent group $G/\nil G$ has the same lower central quotients
as $G$. It is therefore parafree of rank $m$. By \Cor{parafree},
it has a finite classifying space and $H_j(G/\nil G)=0$ for $j\ge2$.
The five-term sequence contains
\[
 0=H_2(G/\nil G)\longrightarrow\frac{\nil G}{[G,\nil G]}
 \longrightarrow H_1(G)\xrightarrow{\ \cong\ } H_1(G/\nil G).
\]
Thus $\gamma_{\omega+1}G=[G,\nil G]=\nil G$.
Since $G/\nil G$ is finitely presented, finitely many relators on
the images of a finite generating set of $G$ normally generate
$\nil G$ in $G$.
For $m\ge2$ all finite inclusions are strict, as they are for $F_m$.
For $m=1$ and $m=0$ the series stabilizes at $\gamma_2G$ and
$\gamma_1G$, respectively.

Call a map \emph{2-connected} if it induces an isomorphism on $H_1$
and a surjection on $H_2$. The quotient map $G\onto G/\nil G$ is
2-connected, has finitely generated source and finitely presented target, and
therefore induces isomorphisms on both closures
\cite[Proposition~5]{Le}, \cite[Proposition~4.7]{Sa}.
The closure maps of $G/\nil G$ are themselves 2-connected
\cite[Proposition~4]{Le}, \cite[Proposition~4.6]{Sa}.
They are injective by Stallings' theorem \cite{St} and residual
nilpotence. Naturality gives the asserted kernels for $G$.
\end{proof}

In Levine's terminology $\nil G$ is the largest invisible subgroup.
Indeed, it is finitely normally generated and equals $[G,\nil G]$,
and any normal subgroup $L$ with $L=[G,L]$ lies in every $\gamma_iG$.

\begin{proof}[Proof of \Cor{loc}]
The same observation works for both closures. At a finite stage with
fundamental group $G_i$ and a 2-connected map $F_m\to G_i$,
Stallings' theorem gives
\begin{equation}\label{eq:stages}
  \ker(G_i\to\widehat{F}_m)=\nil G_i,\qquad G_i/\nil G_i\into\widehat{F}_m .
\end{equation}
We show in each case that the passage to the limit kills this kernel.

\step{Acyclic closure}
By \cite[Propositions~4.4--4.8]{Sa}, $F_m^{\acy}$ is a sequential
colimit of finitely presented groups $G_i$ with $F_m\to G_i$
2-connected. The structure map $G_i\to F_m^{\acy}$ factors through
$G_i^{\acy}$ by the universal property, hence kills $\nil G_i$
by \Thm{residual}. The compatible maps to $\widehat{F}_m$ therefore
identify $F_m^{\acy}$ with the directed union of the subgroups
$G_i/\nil G_i$. Homology commutes with this union, so the assertion
follows from \Thm{residual}.

\step{Vogel localization}
Let $V=BF_m$ be the bouquet of $m$ circles. Le Dimet
\cite[Ch.~0, Theorem~1.6 and Proposition~1.8]{LD} writes
$E(V)=\bigcup_i X_i$ with $V\subseteq X_i$ finite CW complexes
and $X_i/V$ contractible. Put $G_i=\pi_1X_i$.
The homology equivalence $V\to X_i$ and Hopf's exact sequence give
a 2-connected map $F_m\to G_i$. Thus \eqref{eq:stages} applies.

Choose a finite classifying space for $G_i/\nil G_i$ by \Thm{residual}.
The map $X_i\to B(G_i/\nil G_i)$ is onto on fundamental groups and
is a homology equivalence, since both spaces have the homology of $V$.
Its mapping cone is simply connected and acyclic, hence contractible.
Apply locality to its finite mapping cylinder. We obtain a
factorization up to homotopy
\[
              X_i\longrightarrow B(G_i/\nil G_i)\longrightarrow E(V)
\]
of the inclusion. In particular $\nil G_i$ dies in $\pi_1E(V)$
and each map from a sphere of dimension at least two into $X_i$
becomes nullhomotopic in $E(V)$. Every sphere in $E(V)$ lies in a
finite stage. It follows that $E(V)$ is aspherical and, by
\eqref{eq:stages}, that $\pi_1E(V)$ embeds in $\widehat{F}_m$.
Finally $\pi_1E(V)=F_m^{\ac}$ by \cite[p.~574]{Le}, and $V\to E(V)$
is a homology equivalence.
\end{proof}

\section{Baumslag's problem: generalized parafree conjecture}\label{sec:genus}

In \cite[\S12, Problem~1, pp.~10--11]{Ba}, Baumslag considers two
finitely generated residually torsion-free nilpotent groups $G$ and
$H$ of the same nilpotent genus and asks
\begin{quote}
\itshape
\textquotedblleft If the second integral homology group of $G$ is
trivial, is the same true of $H$?\textquotedblright
\end{quote}
Suppose $H_2(G)=0$. If $H_1(G)$ is free abelian, lifting a basis
and applying Stallings' theorem shows that $G$ is parafree.
Then $H$ is parafree as well, and \Cor{parafree} applies.
To deal with torsion in $H_1(G)$, we pass to the finite $p$-group
quotients for a single prime $p$.

\subsection*{A single prime.}
Write $\widehat X_p$ for the pro-$p$ completion of a group $X$.
Recall that $X$ is residually $p$ if the map $X\to\widehat X_p$
is injective.

\begin{prop}\label{pr:oneprime}
Let $X$ be finitely generated and residually $p$. If $\widehat X_p$
is free pro-$p$, then $H_j(X)=0$ for every $j\ge2$.
\end{prop}
\begin{proof}
Assume $X\ne1$ and regard $X$ as a subgroup of $\widehat X_p$.
Every abelian subgroup of $X$ is cyclic by
\cite[Theorem~4.1(i)]{Mo}. Thus the sum in \Thm{pro}(ii) is empty, giving
\[
               H_j(X;M)=0,\quad j\ge3
\]
for every right $\Z[X]$-module $M$.

For degree two, apply the construction of \Sec{sec:pro} to
$X\le\widehat X_p$. By \Lem{char} we obtain a normal subgroup
$U=K\rtimes\ang t$ of $p$-power index in $X$, with $\ang t\cong\Z$.
On the first tree in the proof of \Lem{trees} the edge stabilizers
of $K$ are trivial and the vertex stabilizers are abelian, hence
cyclic. Thus $K$ is free by Bass--Serre theory. Since
$H_3(X;\Fp_p)=0$, \Lem{cyclic} gives $H_2(X)=0$.
\end{proof}

\Needspace{3.5\baselineskip}
\pdfbookmark[2]{Proof of Theorem \getrefnumber{th:genus}}{genusproof}
\begin{proof}[Proof of \Thm{genus}]
Suppose $H_2(G)=0$. Choose a prime $p$ such that $H_1(G)$ has no
$p$-torsion. This is possible since $G$ is finitely generated.
Put $k=\Fp_p$. By universal coefficients $H_2(G;k)=0$.

We use Stallings' argument \cite{St} for the lower $p$-central series
\[
       \lambda_1X=X,\qquad
       \lambda_{n+1}X=[X,\lambda_nX](\lambda_nX)^p .
\]
For finitely generated $X$ the quotients $X/\lambda_nX$ are finite
$p$-groups. Indeed, if $\lambda_nX$ has finite index, it is finitely
generated and $\lambda_nX/\lambda_{n+1}X$ is elementary abelian.
Every finite $p$-group has a central series with factors of order
$p$, so every map to such a group factors through some $X/\lambda_nX$.

For $n\ge2$ the five-term sequence gives
\begin{equation}\label{eq:pcentral}
 H_2(X;k)\longrightarrow H_2(X/\lambda_nX;k)
   \xrightarrow{\ \delta_{X,n}\ }\lambda_nX/\lambda_{n+1}X
   \longrightarrow 0 ,
\end{equation}
since $X\to X/\lambda_nX$ induces an isomorphism on $H_1(-;k)$.
Thus $\delta_{G,n}$ is an isomorphism. So is $\delta_{H,n}$.
Indeed, since $\gamma_{n+1}X\le\lambda_{n+1}X$, any isomorphism
$G/\gamma_{n+1}G\cong H/\gamma_{n+1}H$ identifies the two quotients
modulo $\lambda_n$ and the two layers $\lambda_n/\lambda_{n+1}$.
Hence the source and target of the surjection $\delta_{H,n}$ have
the same finite dimension. No compatibility in $n$ is needed.

Put $r=\dim_k H_1(G;k)=\dim_k H_1(H;k)$. For $X=G,H$ lift a basis
of $H_1(X;k)$ to obtain a map $F_r\to X$. We claim that it induces
an isomorphism modulo every $\lambda_n$. This holds for $n=2$ by
construction. For the induction step, naturality of \eqref{eq:pcentral}
gives the commutative diagram
\[
 \begin{array}{ccc}
 H_2(F_r/\lambda_nF_r;k)&\xrightarrow{\ \delta_{F_r,n}\ }&
                    \lambda_nF_r/\lambda_{n+1}F_r\\
 \big\downarrow &&\big\downarrow\\
 H_2(X/\lambda_nX;k)&\xrightarrow{\ \delta_{X,n}\ }&
                    \lambda_nX/\lambda_{n+1}X .
 \end{array}
\]
Both horizontal maps are isomorphisms, the top one because
$H_2(F_r;k)=0$. The left arrow is an isomorphism by induction,
hence so is the right one. This proves the claim for $n+1$ and,
on taking inverse limits, shows that $\widehat X_p$ is free pro-$p$.

Finally $H$ is residually $p$, since its finitely generated
torsion-free nilpotent quotients separate points and are residually
$p$ \cite[proof of Proposition~2.1]{JM}. Now \Prop{oneprime} gives
$H_2(H)=0$. The converse follows by symmetry.
\end{proof}

\Needspace{3.5\baselineskip}
\pdfbookmark[2]{A fibre product over the binary icosahedral group}{icoexample}
\begin{remark}\label{rem:ico}
Residual nilpotence alone does not suffice, even for finitely
presented groups. Let $A$ be the binary icosahedral group of order
$120$ and put $X_q=C_q*C_q$, where $C_q=\Z/q\Z$ and $q=3,5$.
We construct epimorphisms $\alpha_q:X_q\onto A$ for which the inclusion
\[
 G=X_3\times_A X_5
   =\{(x,y)\in X_3\times X_5\mid\alpha_3(x)=\alpha_5(y)\}
   \into H=X_3\times X_5
\]
induces isomorphisms $G/\gamma_iG\cong H/\gamma_iH$ for all $i$,
yet $H_2(G)\cong\Z^{23}$ and $H_2(H)=0$.

\step{The common quotient}
Under the double covering $S^3\to\mathrm{SO}(3)$ by the unit
quaternions, $A$ is the inverse image of the rotation group
$A_5$ of the icosahedron. No proper subgroup of $A$ maps onto
$A_5$. Such a subgroup would be isomorphic to $A_5$, whereas
the only involution in $S^3$ is $-1$, which maps to the identity.
Since $A_5$ is perfect, $[A,A]$ maps onto $A_5$. Thus $H_1(A)=0$.
Moreover $A$ acts freely by left multiplication on $S^3$.
The closed orientable $3$-manifold $V=A\backslash S^3$ has
$\pi_1V=A$, so $H_2(V)\cong H^1(V)=0$ by Poincar\'e duality.
The Hopf epimorphism $H_2(V)\onto H_2(A)$ gives $H_2(A)=0$.

To find the two generating pairs in $A_5$, observe that
\[
 (1\,2\,3)(3\,4\,5)=(1\,2\,3\,4\,5),\qquad
 (1\,2\,3\,4\,5)(1\,2\,5\,4\,3)=(1\,3\,2).
\]
Indeed, each pair generates a subgroup of order divisible by $15$.
There is no subgroup of order $15$ or $30$, by Sylow's theorems
and simplicity of $A_5$. Exactly one of the two lifts $u,-u$ of
an element of odd order $q$ has order $q$, since $u^q=\pm1$.
These lifts generate $A$ and define $\alpha_q$.

\step{Residual nilpotence}
Both free factors of $X_q$ are finite $q$-groups, so $X_q$ is
residually nilpotent by Mal'tsev's theorem \cite[Theorem~3]{Ma}.
This property passes to $H=X_3\times X_5$ and to $G\le H$.
As the inverse image of the diagonal in $A\times A$,
$G$ has index $120$ in $H$. Thus both groups are finitely presented.

\step{The map on $H_1$}
Put $N_q=\ker\alpha_q$ and $N=N_3\times N_5$. Then $G/N\cong A$
and $H/N=A\times A$. By K\"unneth, both quotients have trivial
$H_1$ and $H_2$. For $E=G,H$ the five-term sequence gives
\[
  0=H_2(E/N)\longrightarrow N/[E,N]
  \xrightarrow{\ \cong\ }H_1(E)\longrightarrow H_1(E/N)=0 .
\]
By naturality, the map on $H_1$ induced by inclusion corresponds to
$N/[G,N]\to N/[H,N]$. We claim that
\[
             [G,N]=[X_3,N_3]\times[X_5,N_5]=[H,N].
\]
Both projections of $G$ are onto. Given $x\in X_3$, choose $y\in X_5$
with $(x,y)\in G$. For every $u\in N_3$ we have
$[(x,y),(u,1)]=([x,u],1)$. Thus $[G,N]$ contains
$[X_3,N_3]\times1$ and, by symmetry, $1\times[X_5,N_5]$.
The reverse inclusion is immediate. Hence
the inclusion induces an isomorphism $H_1(G)\to H_1(H)$.

\step{The map on $H_2$}
The free product formula gives $H_1(X_q)=C_q^2$ and $H_2(X_q)=0$
since $H_2(C_q)=0$. By K\"unneth,
\[
 H_2(H)\cong H_2(X_3)\oplus H_2(X_5)\oplus
             (C_3^2\otimes_{\Z} C_5^2)=0 .
\]
Indeed, the tensor product is killed by both $3$ and $5$.
Thus $H_2(G)\to H_2(H)$ is surjective.
By Stallings' theorem \cite[Theorem~3.4]{St}, the inclusion induces
isomorphisms on all lower central quotients.

\step{The second homology of $G$}
Let $T_q$ be the Bass--Serre tree of $X_q$. The action of $G$ on
$T_3\times T_5$ is free. Indeed, the vertex
stabilizers in the two trees map injectively to $A$ and their images
have coprime orders. Thus $Z=G\backslash(T_3\times T_5)$ is a finite
two-dimensional $K(G,1)$. Let $Y_q=N_q\backslash T_q$. Since
$G/N\cong A$, the product $Y_3\times Y_5$ covers $Z$
with degree $120$. The graph $Y_q$ has $120$ edges and two sets of
$120/q$ vertices, one for each factor of $X_q$. Hence
\[
       \chi(Z)=\frac{\chi(Y_3)\chi(Y_5)}{120}
              =\frac{(80-120)(48-120)}{120}=24 .
\]
Since $H_1(G)$ is finite and $H_2(Z)$ is a subgroup of the free
abelian group of cellular $2$-chains, $H_2(G)\cong\Z^{23}$.

The group $G$ itself is torsion-free, since a finite subgroup would
fix a vertex in each tree. Yet both groups have finite abelianization,
so neither has a nontrivial torsion-free nilpotent quotient. Indeed,
every such finitely generated quotient would map onto $\Z$.
\end{remark}

\section{Discrete homology of free \texorpdfstring{pro-$p$}{pro-p} groups}\label{sec:pro}

We prove \Thm{pro}(ii) first. Working with centralizers in $\Fpro$
will let us use one permutation module for all $G\le\Fpro$.
We may assume $\Fpro\ne1$.

\subsection*{Centralizers.}
Put $\Cset=\{C_{\Fpro}(x)\mid 1\ne x\in\Fpro\}$, with the conjugation
action. Each $C\in\Cset$ is isomorphic to $\Zp$. Indeed, $x$ and any
two elements centralizing it generate topologically a free pro-$p$
group with nontrivial centre, hence a procyclic group. Thus
$C_{\Fpro}(x)$ is abelian, and as a nontrivial closed subgroup it is
free pro-$p$ of rank one. Moreover $N_{\Fpro}(C)=C$. If $g$ normalizes
$C$, the closed group generated by $g$ and $C$ is procyclic-by-procyclic,
hence solvable. It is therefore procyclic, since a nonabelian free
pro-$p$ group contains an abstract free group of rank two.

If $1\ne a\in C$, then $C=C_{\Fpro}(a)$ since both are maximal
abelian. Thus distinct members of $\Cset$ intersect trivially.
For $G\le\Fpro$ the stabilizer of $C$ is $G\cap C$. The map
\begin{equation}\label{eq:ambient}
               C\longmapsto G\cap C
\end{equation}
gives a $G$-equivariant bijection from the centralizers in $\Cset$
with noncyclic intersection with $G$ to the noncyclic maximal
abelian subgroups of $G$. Indeed $G\cap C=C_G(a)$ for any
$1\ne a\in G\cap C$.

\subsection*{The tree.}
Let $1\ne G\le\Fpro$ be finitely generated. Its closure is free
pro-$p$ of finite rank. Take $k=\Fp_p$ and use the division ring
$D_G$ of \cite[\S2.7]{JM}. The proof of \eqref{eq:sep} uses only maximal
abelianness of the centralizers. Use the first tree in the proof of
\Lem{trees}, keeping all coordinates. By \Lem{char} we obtain
$U=K\rtimes\ang t$ normal of $p$-power index in $G$
and a $K$-tree with trivial edge stabilizers, abelian vertex
stabilizers and vertex action
\[
                   u\cdot y=\tau b(u)+uy,\quad u\in K
\]
on $Y$ as in \eqref{eq:cut}.

\begin{lemma}\label{le:fixed}
For every noncyclic maximal abelian subgroup $A$ of $G$, the group
$A\cap K$ is nontrivial and fixes a unique vertex $y_A$. The map $A\mapsto y_A$ is a
$K$-equivariant injection, and the other vertex stabilizers are cyclic
or trivial.
\end{lemma}
\begin{proof}
Since $A$ is torsion-free abelian and noncyclic, its finite-index
subgroup $A\cap U$ is noncyclic. Thus $\psi$ has nontrivial kernel
$A\cap K$ on this subgroup. A nontrivial subgroup fixes at most one vertex.

If $A\cap U\le K$, then $A\cap K$ is noncyclic. A hyperbolic element
would force the whole group $A\cap K$ to act by translations on
its axis, embedding it in $\Z$ since the edge stabilizers are
trivial. Hence a nonidentity element fixes a vertex, which is fixed
by all of $A\cap K$ by commutativity and uniqueness.

Otherwise choose $v\in A\cap U$ with $\psi(v)\ne0$. For every
$1\ne u\in A\cap K$, the identity $b(uv)=b(vu)$ gives
\begin{equation}\label{eq:fixed}
             z=(v-1)^{-1}b(v)=(u-1)^{-1}b(u).
\end{equation}
The first expression gives $\tau z\in Y$. Indeed, in $(v-1)z=b(v)$
the two terms of $v-1$ have distinct degrees and are units in $k[U]$.
Solving for the coefficients of $z$ from either end therefore uses
only coefficients in $k[K]$. The second expression gives
$\tau b(u)=(u-1)\tau z$ by $D_K$-linearity. Thus $-\tau z$ is fixed by $A\cap K$.

Uniqueness gives $y_{sAs^{-1}}=s\cdot y_A$ for $s\in K$.
If $y_A=y_{A'}$, the nontrivial groups $A\cap K$ and $A'\cap K$
commute in an abelian stabilizer. Nonidentity commuting elements
have the same centralizer, so $A=A'$. Finally any
noncyclic vertex stabilizer lies in a maximal abelian subgroup
$A$ of $G$, hence in $A\cap K$. Its vertex must be $y_A$.
\end{proof}

\subsection*{The relative augmentation module.}
For a nonempty $G$-set $X$ write $\Delta_X=\ker(\Z[X]\to\Z)$.
We use the $\Fpro$-set
\[
                        X=\Cset\sqcup\Fpro
\]
with left translation on the second summand. The free orbit keeps
the sets below nonempty even if $G$ has only cyclic centralizers.

\begin{prop}\label{pr:prodim}
For every finitely generated $G\le\Fpro$ we have
$\pd_{\Z[G]}\Delta_X\le1$.
\end{prop}
\begin{proof}
We may assume $G\ne1$. Let $X_0$ consist of the free orbit $\Fpro$
and those $C\in\Cset$ for which $G\cap C$ is noncyclic.
By \eqref{eq:ambient} and \Lem{fixed}, $X_0$ embeds $K$-equivariantly
in $Y\sqcup\Fpro$ with cyclic or trivial stabilizers on the complement.
Thus $\Delta_{X_0}$ is projective over $\Z[K]$ by \eqref{eq:tree},
and $\pd_{\Z[G]}\Delta_{X_0}\le1$ by \Lem{descent}.
Finally,
\[
             \Delta_X/\Delta_{X_0}\cong\Z[X\setminus X_0].
\]
All stabilizers on the right are cyclic or trivial in $G$, so the
quotient also has projective dimension at most one.
\end{proof}

\Needspace{3.5\baselineskip}
\pdfbookmark[2]{The homology decomposition}{prodecproof}
\begin{proof}[Proof of \Thm{pro}(ii)]
Let $G\le\Fpro$ be arbitrary. Since $\Delta_X$ is free abelian,
the two-sided bar complex with terms
$M\otimes_{\Z}\Z[G^q]\otimes_{\Z}\Delta_X$ computes
$\Tor_*^{\Z[G]}(M,\Delta_X)$. Each chain involves only finitely many
elements of $G$. Keeping $X$ fixed and letting $H$ run over the
finitely generated subgroups of $G$, we obtain by \Prop{prodim}
\[
 \Tor_q^{\Z[G]}(M,\Delta_X)
   \cong\varinjlim_H\Tor_q^{\Z[H]}(M,\Delta_X)
   =0,\quad q\ge2.
\]
The sequence $0\to\Delta_X\to\Z[X]\to\Z\to0$ therefore gives an
isomorphism
\[
        \Tor_n^{\Z[G]}(M,\Z[X])\longrightarrow H_n(G;M),\quad n\ge3
\]
and an injection for $n=2$. By Shapiro's lemma the summand for an
orbit with stabilizer $A$ is $H_n(A;M|_A)$, and the map is induced
by inclusion. Trivial and cyclic stabilizers contribute zero for
$n\ge2$. By \eqref{eq:ambient} the remaining orbits correspond to
the conjugacy classes of noncyclic maximal abelian subgroups of $G$.
\end{proof}

\subsection*{The homology of a centralizer.}
For a torsion-free abelian group $C$ and a trivial coefficient group
$L$ we have
\begin{equation}\label{eq:exterior}
 H_n(C;\Z)\cong\bigwedge\nolimits_{\Z}^{n}C,\qquad
 H_n(C;L)\cong\big(\bigwedge\nolimits_{\Z}^{n}C\big)\otimes_{\Z}L .
\end{equation}
Indeed $C$ is the directed union of its finitely generated free
abelian subgroups. Homology and exterior powers commute with this
union. The integral homology is torsion-free, so the second formula
follows by universal coefficients.

\Needspace{3.5\baselineskip}
\pdfbookmark[2]{Vanishing with finite coefficients}{provanproof}
\begin{proof}[Proof of \Thm{pro}(i)]
By part (ii) it suffices to prove $H_n(\Zp;M)=0$ for $n\ge2$.
For trivial coefficients of prime order, \eqref{eq:exterior}
gives
\[
 H_n(\Zp;\Fp_\ell)\cong
 \bigwedge\nolimits_{\Fp_\ell}^{n}(\Zp/\ell\Zp)=0,\quad n\ge2,
\]
since $\Zp/\ell\Zp$ has dimension one if $\ell=p$ and zero otherwise.
The same vanishing holds for all finite trivial coefficients by
a composition series.

For a finite module $M$ with a right action of $\Zp$, let $e$ be
the exponent of the image of the action. Then $e\Zp$ acts trivially,
so the action factors through the finite cyclic $p$-group $\Zp/e\Zp$.

On the $p$-primary summand every simple factor is a trivial copy
of $\Fp_p$, since a finite $p$-group acting on a nonzero finite
$\Fp_p$-space has a nonzero fixed vector. The long exact sequences
of a composition series give the claim.

On the summand of order prime to $p$, transfer to $e\Zp\cong\Zp$
followed by inclusion is multiplication by the $p$-power $[\Zp:e\Zp]$.
This is an automorphism on homology. In degrees at least two it
factors through zero by the trivial coefficient case.
\end{proof}

\Needspace{3.5\baselineskip}
\pdfbookmark[2]{Integral homology}{prointproof}
\begin{proof}[Proof of \Cor{proint}]
For every prime $\ell$, the coefficient sequence for multiplication
by $\ell$ on $\Z$ gives
\[
 0=H_3(\Fpro;\Fp_\ell)\longrightarrow H_2(\Fpro;\Z)
                \xrightarrow{\ \ell\ } H_2(\Fpro;\Z).
\]
Thus $H_2(\Fpro;\Z)$ is torsion-free. The direct sum formula follows
from \Thm{pro}(ii) and \eqref{eq:exterior}. Each summand is torsion-free
and vanishes modulo every prime by the calculation for $\Zp$, so it is
uniquely divisible.
\end{proof}

\section{Applications in topology}\label{sec:links}
\makeatletter
\renewcommand{\subsection}{\@startsection{subsection}{2}{\z@}%
  {-2.6ex plus -.4ex minus -.2ex}{1.1ex plus .2ex}%
  {\normalfont\normalsize\bfseries}}
\makeatother

Manifolds are compact and oriented, links ordered and oriented,
and embeddings and concordances smooth unless specified otherwise.
Write $I=[0,1]$ and $E_A=X\setminus\operatorname{int}\nu A$ for the
exterior of $A\subset X$. In this section $[x,y]=xyx^{-1}y^{-1}$.

\subsection{Milnor invariants and fusion}\label{top:milnor}
For an $m$-component link $L=K_1\sqcup\cdots\sqcup K_m\subset S^3$,
write $G_L=\pi_1E_L$. Choose based positive meridians $\mu_i$ and
preferred longitudes $\lambda_i$. The invariant $\bar\mu_L(j_1\cdots j_r i)$
is the coefficient of $X_{j_1}\cdots X_{j_r}$ in the Magnus expansion
$\mu_k\mapsto1+X_k$ of a meridian word for $\lambda_i$ modulo
$\gamma_{r+1}G_L$, reduced modulo the gcd of the lower coefficients
obtained by deleting indices and
cyclically permuting the remaining sequence \cite{Mi1,Mi2}.

A \emph{boundary link} bounds disjoint Seifert surfaces in $S^3$. A fusion
is an oriented band sum with a forest as incidence graph. Concordance
is by disjoint properly embedded annuli in $S^3\times I$.

\begin{proof}[Proof of \Thm{links}\textup{(i)}]
By Milnor's description \cite[Theorem~9.4 and its proof]{CO},
$\bar\mu_L=0$ precisely when all $\lambda_i\in\nil G_L$.
In this case the meridians induce isomorphisms
$F_m/\gamma_jF_m\cong G_L/\gamma_jG_L$ for all finite $j$.

\step{Concordance}
By \Thm{residual} the two maps $F_m\to G_L/\nil G_L\leftarrow G_L$
are 2-connected, their images normally generate the target, and
the target is finitely presented. Both maps induce isomorphisms
on algebraic closures \cite[Proposition~5]{Le}. Thus the composite
$G_L\onto G_L/\nil G_L\to F_m^{\ac}$ kills the longitudes, giving
Levine's $\widehat{F}$-link condition (in his notation). The fundamental
class of zero surgery maps to zero in $H_3(F_m^{\ac})$ through
$H_3(G_L/\nil G_L)=0$. Levine's criterion \cite[Theorem~1, pp.~580--583]{Le}
now gives the desired concordance.
The converse follows from vanishing for homology boundary links and
invariance of vanishing under passage to sublinks and concordance
\cite[p.~2]{DHP}.

By Cochran and Levine \cite{CL}, as formulated in \cite[\S0]{COR},
such a sublink is concordant to a fusion of a boundary link. This
answers the concordance part of \cite[Problem~1.96(B)]{Kir}.
\Sec{top:surfaces} gives the converse for fusions.

\step{Orr's invariant}
The classifying map $E_L\to B(G_L/\nil G_L)$ restricts on each
boundary torus up to based homotopy to projection onto the meridian,
since $\lambda_i$ dies. Extend across each solid torus by coning the
meridian, constantly along the longitude. The embedding
$G_L/\nil G_L\into\widehat{F}_m$ gives Orr's map $S^3\to K_\omega$
\cite[\S1]{FM}. It factors through the mapping cone of
$BF_m\to B(G_L/\nil G_L)$, which is simply connected by normal
generation and acyclic by \Thm{residual}. Hence $\theta_\omega=0$.

\step{Decision procedure}
From a diagram take a presentation on generators $x_i$ and words
for the longitudes. Run two searches in parallel.
\begin{enumerate}
\item Enumerate homomorphisms to finite nilpotent groups detecting
a longitude. If some $\lambda_i\notin\nil G_L$, such a map exists by
residual finiteness of finitely generated nilpotent groups.
\item Enumerate finite tuples of words $s_j$ together with proofs
that every longitude lies in their normal closure and that each
$s_j$ lies in the normal closure of the commutators $[x_i,s_k]$.
Such proofs are products of conjugates of the indicated words,
the relators and their inverses.
\end{enumerate}
The normal closure of the $[x_i,s_k]$ is the commutator of $G_L$
with the normal closure of the $s_j$, since killing these commutators
makes each $s_j$ central. Thus in the second search the normal closure
of the $s_j$ equals its commutator with $G_L$ and lies in $\nil G_L$.
Conversely, if $\bar\mu_L=0$, the finite normal generators of $\nil G_L$
from \Thm{residual} give such a tuple. Exactly one search succeeds.
\end{proof}

In particular, there is a two-strand string link whose full set of
Milnor invariants cannot be realized with both strands unknotted
\cite[Question~1.2]{DHP}. Otherwise the construction in
\cite[Theorem~1.3 and its proof]{DHP} would contradict \Thm{links}(i).
\subsection{Bounding surfaces and relative concordance}\label{top:surfaces}
Let $S=\coprod_i S_i\subset B^4$ be properly embedded with each $S_i$
connected, oriented and bounded by $K_i$. A section of the normal
circle bundle defines a linking class in $H^1(S_i)$ by linking
push-offs with $S_i$. Changing the section by $S_i\to S^1$ adds
the corresponding class. Thus the preferred section $s_i:S_i\to E_S$ of
linking class zero is unique up to homotopy and restricts to
$\lambda_i$. The condition of \Cor{surfaces} is
\begin{equation}\label{eq:push}
  (s_i)_*:\pi_1S_i\longrightarrow\pi_1E_S
  \quad\text{is trivial for every }i .
\end{equation}

\begin{proof}[Proof of the characterization in \Cor{surfaces}]
For $\bar\mu_L=0$ use the fusion and concordance of \Sec{top:milnor}.
Push the disjoint Seifert surfaces into a collar of a smaller sphere
in $B^4$, so inward parallels of interior loops contract in the
central ball. Attach the bands and concordance annuli in the outer
collar. Since the band graph is a forest, the old loops transported
along the bands generate each new surface group by van Kampen.
Their push-offs still contract, hence have the preferred framing.

Conversely, suppose \eqref{eq:push} holds and put $J=\pi_1E_S$.
By the Thom isomorphism $H_1(E_S)=\Z^m$ on meridians and $H_2(E_S)$
is generated by rim tori over surface loops.
Each torus maps to $BJ$ through its meridian up to homotopy by
\eqref{eq:push}. Thus $H_2(J)=0$ by Hopf's sequence.
In $F_m\to G_L\to J$ the first map is onto on all lower central
quotients by generation on abelianization, and the composite induces
isomorphisms on these quotients by Stallings' theorem. Hence the
second map does too. The longitudes die in $J$, so $\bar\mu_L=0$.
\end{proof}

For slice disks, both $F_m\to J$ and $G_L\to J$ are 2-connected.
Thus $G_L/\nil G_L\into J/\nil J$ and both lower central series
stabilize by $\omega$ (\Thm{residual}).

Compare Figures~\ref{fig:parallels} and~\ref{fig:obstructions}.
The Whitehead link shows why repeated indices matter. For its braid
$(\sigma_1\sigma_2^{-1})^2\sigma_1$ and the Borromean braid
$(\sigma_1\sigma_2^{-1})^3$, replace each under-meridian $b$ by
$a^\epsilon b a^{-\epsilon}$ at a crossing of sign $\epsilon$ over
which $a$ passes. Prepending $a^\epsilon$ to the conjugating word
and removing the self-framing gives the following lowest-degree
nonconstant terms in the Magnus expansions.
\[
 \begin{array}{ll@{\qquad}l}
 \text{Whitehead link} & \lambda_2 &
     \pm(X_1^2X_2-2X_1X_2X_1+X_2X_1^2)\\
 \text{Borromean rings} & \lambda_3 & \pm(X_1X_2-X_2X_1)
 \end{array}
\]
\begin{figure}[!htbp]
\centering
\begin{minipage}[t]{.566\linewidth}
\centering
\closedbraid{4.39}{90}{1,-2,1,-2}{4}{1}{strandA,strandA,strandA}{1.64}\hfill
\closedbraid{4.21}{90}{1,-2,1,-2}{4}{2}{strandA,strandA,strandA}{1.23}\hfill
\closedbraid{4.09}{90}{1,-2,1,-2}{4}{3}{strandA,strandA,strandA}{1.02}
\caption{The figure-eight knot $4_1$ and its two and three
zero-framed parallels. The braid has writhe zero, and parallel
genus-one Seifert surfaces are disjoint.}\label{fig:parallels}
\end{minipage}\hfill
\begin{minipage}[t]{.395\linewidth}
\centering
\closedbraid{4.39}{54}{1,-2,1,-2,1}{5}{1}{strandA,strandB,strandB}{1.52}\hfill
\closedbraid{4.39}{90}{1,-2,1,-2,1,-2}{6}{1}{strandA,strandB,strandC}{1.52}
\caption{Whitehead link, $|\bar\mu(1122)|=1$,
and Borromean rings, $|\bar\mu(123)|=1$.
Both have zero pairwise linking numbers but fail
\eqref{eq:push} \cite{Mi2,Atlas}.}\label{fig:obstructions}
\end{minipage}
\end{figure}

\begin{proof}[Proof of relative concordance in \Cor{surfaces}]
Let $S^{(0)},S^{(1)}$ satisfy \eqref{eq:push} with equal componentwise
genera. We construct disjoint products $S_i^{(0)}\times I$ in
$B^4\times I$ with these ends and with $L\times I$ fixed pointwise.

\step{Doubling}
Put $T=S^{(0)}\cup(L\times I)\cup(-S^{(1)})$ in
$\partial(B^4\times I)=S^4$. The maps of both exterior groups to
$\widehat{F}_m$ agree on $G_L$, since the same meridians generate every
lower central quotient of $G_L$. By van Kampen the resulting map
$\pi_1E_T\to\widehat{F}_m$ splits the meridian map at each finite stage.
Surjectivity of the meridian map at each stage follows from generation
on abelianization. Thus $Q=\pi_1E_T/\nil\pi_1E_T$ is finitely presented
with the homology of a bouquet of $m$ circles by \Thm{residual}.
The preferred framings agree along $L$, and the surface longitudes of $T$ die in $Q$ by
\eqref{eq:push} on the two halves.

\step{Spin structures}
On each component of $T$ the preferred framing agrees with that
from a Seifert hypersurface, since both have zero linking. Its spin
structure therefore bounds. The associated quadratic form over
$\Fp_2$ is the orthogonal sum of those on the halves \cite{Jo}.
Its Arf invariant is zero, so the two forms have equal Arf invariant
and dimension, hence are isometric. Interior Dehn twists realize an
isometry relative to the boundary, since symplectic transvections
generate and every nonzero mod-two vector lifts to a primitive class
represented by a simple closed curve \cite[Ch.~6]{FaM}. This identifies
$T=\partial H$ for $H=\coprod_i S_i^{(0)}\times I$. The quadratic
form vanishes on the diagonal kernel of $H_1(T;\Fp_2)\to H_1(H;\Fp_2)$,
so compression along a complete meridian disk system extends the
spin structure over $H$.

\step{Bordism}
Using the bounding spin structure on each normal circle, form the
closed spin manifold $X=E_T\cup_{T\times S^1}(H\times S^1)$. Extend
the map to $BQ$ over each $H_i\times S^1$ through its meridian.
The maps agree up to homotopy on the seam by asphericity. Signature
additivity gives $\sigma(X)=0$, since the rim tori generating
$H_2(E_T)$ come from the boundary and circle reflection reverses
orientation on $H\times S^1$. As $BQ$ has the homology of a bouquet
and $\Omega^{\mathrm{Spin}}_3(\mathrm{pt})=0$, the Atiyah--Hirzebruch
spectral sequence identifies $\Omega^{\mathrm{Spin}}_4(BQ)$ with
$\Omega^{\mathrm{Spin}}_4(\mathrm{pt})$, detected by signature
\cite[p.~201]{MiS}. Thus $X$ bounds a connected spin $5$-manifold
$W$ over $BQ$. The map $\pi_1W\to Q$ is onto already on $E_T$ and
has finitely normally generated kernel by finite presentability.
Spin surgery on disjoint interior circles representing normal
generators makes it an isomorphism.

\step{Filling}
Attach $H\times D^2$ along $H\times S^1$ to form $B$ with
$\partial B=S^4$. Meridians normally generate $Q$, so $\pi_1B=1$.
They freely generate $H_1(W)$, hence $H_1(H\times S^1)\to
H_1(W)\oplus H_1(H)$ is an isomorphism. After capping $B$ by a ball,
Mayer--Vietoris gives $H_2(W)\onto H_2(M)$ for the resulting closed
$M$. Thus $M$ is spin, since $H_1(M)=0$ and $w_2|_W=0$. As
$H_2(Q)=0$, Hopf's sequence represents each class of $H_2(M)$ by a
sphere in $\operatorname{int}W$, embedded and framed by general
position and spin. Surgery preserves spin and $\pi_1W$, so we may
repeat the argument.

\step{Middle surgery}
For a sphere of class $x$ with exterior $D$, meridian $b$ and
framed push-off $a$, excision gives
\[
 H_3(M)\xrightarrow{\,\cdot x\,}\Z\xrightarrow{1\mapsto b}
 H_2(D)\longrightarrow H_2(M)\longrightarrow0 .
\]
After surgery the second homology is $H_2(D)/\ang{a}$.
For a primitive free generator $x$, the intersection map is onto,
so $b=0$ and surgery removes one free summand. Once $H_2(M)$ is
finite choose $x$ of order $r>1$. Now $b$ has infinite order and
$ra=kb$. The rational linking number of the sphere with its parallel
is $\pm k/r$. It vanishes by skew symmetry, since the two copies can
be exchanged by an isotopy in the normal bundle. Hence $k=0$ and
$a$ has order $r$. The new group has rank one, and quotienting by
the infinite cyclic group generated by $b$ injects its torsion into
$H_2(M)/\ang{x}$. Killing a primitive free generator leaves strictly
less torsion than before. Iteration kills $H_2(M)$.

\step{Boundary}
Duality and simple connectivity now make $B$ contractible. The capped
manifold is a homotopy $5$-sphere, hence standard since $\Theta_5=0$
\cite{KM,Sm}. Disk isotopy gives $B\cong B^5$. An orientation-preserving
boundary discrepancy can be isotoped to be supported inside a small
disk disjoint from $T$, by matching on the complementary disk and
using isotopy extension. Implement this isotopy in a collar. The
resulting identification fixes $T$ pointwise, including the side
annuli. The core $H\times\{0\}$ of the filling is the required
concordance.
\end{proof}

\subsection{Homology cylinders and lower central length}\label{top:cyl}
Let $\Sigma$ be a connected oriented surface of genus $g$ with
$n\ge1$ boundary components. A homology cylinder is a $3$-manifold
$V$ whose markings $i_\pm$ identify $\partial V$ with
$\Sigma\cup_{\partial\Sigma}(-\Sigma)$ and induce homology
isomorphisms into $V$. Marked homology cobordism classes form a
group under stacking \cite[Definition~2.1]{So}.

Take paths $\delta$ from a basepoint on one boundary circle to the
other $n-1$ circles and the $2g$ standard based handle loops.
The extended longitudes are the elements
$[(i_+\circ\delta)(i_-\circ\delta)^{-1}]\in\pi_1V$.
Their images modulo $\gamma_q\pi_1V$, identified via $i_+$ with
elements of $\pi_1\Sigma/\gamma_q\pi_1\Sigma$, form Song's level-$q$
extended Milnor invariant \cite[\S3A]{So}. Song's integral HE-closure
is the acyclic closure used here. It is universal for maps to groups
in which every finite system $t_i=w_i$ over the group with zero
exponent sum of each variable in each word has a unique solution.

\begin{prop}\label{pr:song}
The extended Milnor invariants of a homology cylinder vanish at
every level if and only if all its extended longitudes die in
the integral HE-closure of its fundamental group.
\end{prop}
\begin{proof}
Since $H_2(V)=0$, Hopf's sequence gives $H_2(\pi_1V)=0$.
Thus $i_+$ is 2-connected on fundamental groups. By Stallings'
theorem $\pi_1V$ has the lower central quotients of $F_{2g+n-1}$.
By \Thm{residual} the kernel of $\pi_1V\to(\pi_1V)^{\acy}$ is
$\nil\pi_1V$, the intersection of all $\gamma_q\pi_1V$.
This proves the assertion for each extended longitude
\cite[Definition~4.6 and Remark~4.8(2)]{So}.
For $n=1$ see also \cite[Remark~6.4]{Sa}.
\end{proof}

\step{Lower central length}
Continue the lower central series by intersection at limits and
commutation with $G$ at successors. Its length is the first
$\alpha$ with $\gamma_\alpha G=\gamma_{\alpha+1}G$. The following
answers Cochran and Freedman's question for closed $3$-manifolds
\cite[Problem~3.78(A)]{Kir}.

\begin{prop}\label{pr:length}
If $G$ is finitely generated and $G/\gamma_jG\cong F_m/\gamma_jF_m$
for every finite $j$, its lower central series has length $\omega$
for $m\ge2$, $2$ for $m=1$ and $1$ for $m=0$.
\end{prop}
\begin{proof}
As in \Sec{sec:residual}, the series stabilizes by $\omega$, and
$G/\gamma_{j+1}G$ determines $\gamma_jG/\gamma_{j+1}G$. For $F_m$ all
these layers are nonzero if $m\ge2$ by Magnus--Witt. For $m=1$
only the first survives, and for $m=0$ none do. The latter cases
occur for $S^1\times S^2$ and $S^3$.
\end{proof}

\subsection{Sliceness of sphere links}\label{top:spheres}
The slicing question appears for $2$-spheres in both Kirby lists
\cite[Problem~1.56]{Kir}, \cite[Problem~4.40]{K3} and for every
positive even dimension in \cite[\S4.4, (5)]{LO}.

\begin{proof}[Proof of \Thm{links}\textup{(ii) and (iii)}]
For a smooth link of $m$ two-spheres in $S^4$ the exterior group
$G$ has $H_1(G)=\Z^m$ on meridians and $H_2(G)=0$ by Alexander
duality and Hopf's sequence. By Stallings and \Thm{residual},
$G/\nil G$ is finitely presented and has the integral homology
of a bouquet of $m$ circles. In particular its second and fourth
integral homology groups and its third homology with $\Z/2$
coefficients vanish. Its weight is $m$ since the meridians normally
generate it and its abelianization is $\Z^m$. Thus Cochran's slicing
theorem \cite[Theorem~3.6]{C} applies to $G\onto G/\nil G$.
To see that the exterior map is this very quotient,
the circle surgeries in \cite[Theorem~3.2]{C} make the bordism
map an isomorphism on $\pi_1$ relative to its boundary restriction.
Subsequent surgeries on $2$-spheres preserve $\pi_1$ in dimension
five. The slicing balls are handle cocores \cite[Proposition~3.1]{C},
so their exterior recovers the bordism up to a collar.

For (iii), Le Dimet's surgery argument \cite[Ch.~I, \S1]{LD}, as
recorded in \cite[\S4.2]{LO}, gives locally flat PL sliceness in
all positive even dimensions provided the Vogel localization of
the meridian bouquet is aspherical. This is \Cor{loc}.
\end{proof}

\subsection{Ribbon links and cut numbers}\label{top:ribbon}
Recall that $c(Y)=\corank\pi_1Y$, where $\corank G=\max\{r\mid
G\onto F_r\}$. Geometrically, $c(Y)$ counts the maximum number of
disjoint connected, properly embedded, two-sided surfaces with
connected joint complement in $Y$ \cite[\S1]{HT}. Write $M(L)$ for
zero surgery on $L$, filling along the preferred longitudes.

\begin{figure}[!htbp]
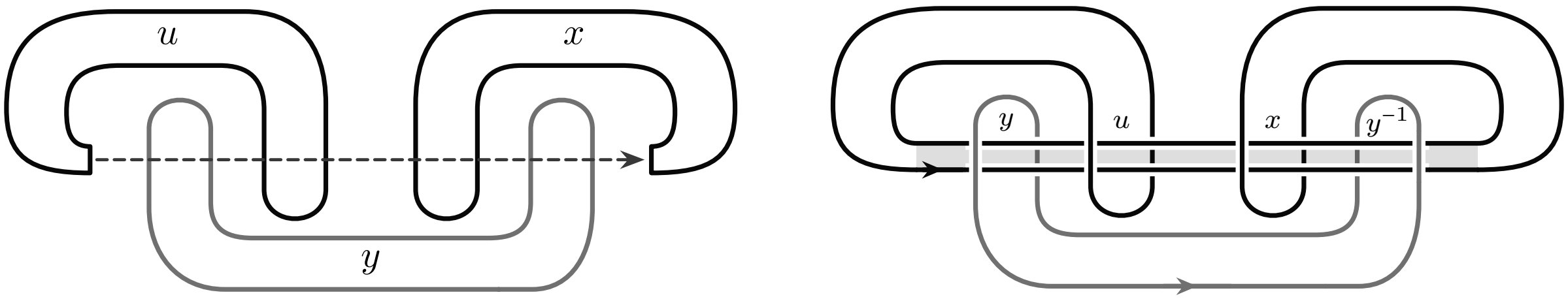

\centering
\side{.49}{\twolink{1}\par\labelpic{(a) Unlink and band core}}
\hfill\side{.49}{\twolink{2}\par\labelpic{(b) Ribbon link $R_2$}}
\caption{The dashed core on the left becomes the shaded band on the
right. Reading from $u$ to $x$ gives the word $yuxy^{-1}$.}
\label{fig:band}
\end{figure}

\step{A ribbon presentation}
A ribbon link bounds disjoint disks in $B^4$ with no radial maxima.
In Figure~\ref{fig:band} the minima give the disks of an unlink.
With basing paths in front, each back-to-front passage of the band
through a disk gives a positive letter \cite{Hi1}.

Besides a $0$-handle, the disk exterior has one $1$-handle per
minimum and one $2$-handle for the band. Van Kampen gives
\begin{equation}\label{eq:block}
       B=\langle x,y,u\mid u=w x w^{-1}\rangle,\qquad w=yuxy^{-1}.
\end{equation}

\begin{lemma}\label{le:cyclicimage}
Every homomorphism from $B$ to a free group has cyclic image.
\end{lemma}
\begin{proof}
Put $a=ux^{-1}$. By conjugation the rational Alexander module
$H_1([B,B];\Q)$ is a module over $\Lambda=\Q[X^{\pm1},Y^{\pm1}]$,
the group ring of the abelianization. In the cover of the bouquet
on $a,x,y$ with weights $(1,X,Y)$ the
boundary row is $(0,X-1,Y-1)$. Its kernel has basis $a,[x,y]$ since $X-1,Y-1$ are
coprime. The relator is $a[w,x]^{-1}$ with $w=yax^2y^{-1}$. For the lifted edge
chain $d$ one has $d[w,x]=(1-X)dw+(X^2-1)dx$. The $a$ and $y$ entries of $dw$ are
$Y$ and $1-X^2$, and the $y$ entry of $d[x,y]$ is $X-1$. Thus the only module
relation is
\[
             (1+(X-1)Y)\,a+(1-X^2)[x,y]=0 .
\]
An epimorphism to $F_2$ identifies abelianizations and surjects on commutator
subgroups. Hence the module would surject onto the Alexander module
$\Lambda$ of $F_2$. The two coefficients in the relation are coprime,
so every map to $\Lambda$ is a multiple of $(1-X^2,-1-(X-1)Y)$.
Both entries vanish at $(-1,\tfrac12)$, so no such surjection exists.
Any noncyclic free image would surject onto $F_2$.
\end{proof}

\medskip
\noindent
\begin{minipage}[c]{.50\linewidth}
\raggedright
\textit{The family of ribbon links.}\enspace
For $m\ge2$ order each unordered pair of indices once. For each
$(i,j)$ take a block \eqref{eq:block} in a separate ball, with
$x=x_i$, $y=x_j$ and its own $u_{ij}$. Join minima with equal base
labels by trees of exterior bands with trivial words. The resulting
forest gives $m$ disjoint ribbon disks with boundary $R_m$ (Figure~\ref{fig:ribbonthree}).

\smallskip
Their exterior $D$ has group $G$ presented by the block relations
with these identifications. The $2$-handle boundary matrix is the
incidence matrix of the forest. Thus $H_1(D)=\Z^m$ on the $x_i$
and $H_j(D)=0$ for $j>1$.
\end{minipage}\hfill
\begin{minipage}[c]{.465\linewidth}
\centering
\captionsetup{type=figure}
\resizebox{.98\linewidth}{!}{\threeblock}
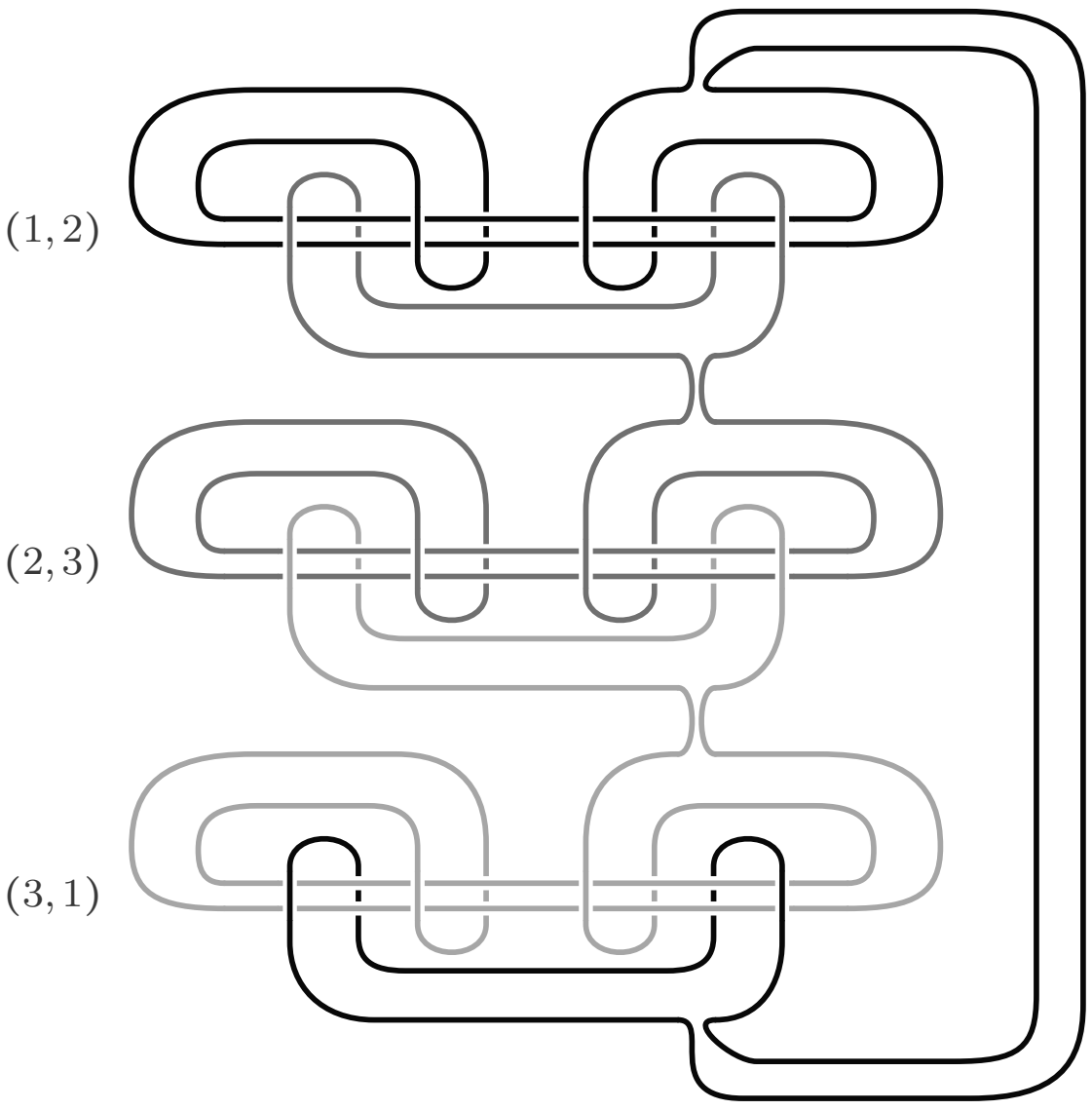
\caption{The cyclic choice for $R_3$. Each component has a distinct
shade of gray.}\label{fig:ribbonthree}
\end{minipage}
\par\medskip

By \Lem{cyclicimage} the images of the $x_i$ in the rational
abelianization of any free quotient of $G$ are pairwise dependent.
They span, so the rank is at most one. Since $G\onto\Z$,
$\corank G=1$.
\begin{proof}[Proof of \Thm{freequot}\textup{(i)}]
Remove a ball meeting $R_g$ in a trivial tangle of one arc per
component. The remaining arcs have exterior $Y_g$ in the
complementary ball, a homology handlebody of genus $g$ by duality.
Closing the arcs, filling along longitudes and including into $D$ give
\[
  \pi_1Y_g\onto\pi_1E_{R_g}\onto\pi_1M(R_g)\onto G .
\]
The first map is onto because the punctured sphere surjects on the
trivial tangle group, the last by the dual ribbon handles. The
composite identifies $H_1$ on meridians. Both endpoint groups are
finitely presented with $H_2=0$ by Hopf's sequence, so Stallings
identifies their quotients modulo $\nil$. All maps to free groups
factor through these quotients. Thus $c(Y_g)=1$, answering both
questions of \cite[Questions~1.4--1.5]{HT} negatively for $g\ge3$.

By Stallings' theorem the meridians make $\pi_1Y_g/\nil\pi_1Y_g$
parafree of rank $g$. This quotient is torsion-free by residual
torsion-free nilpotence, and hyperbolic and virtually compact special
by \Thm{local}(ii). If it had more than one end, Stallings' ends
theorem \cite{Ends} and torsion-freeness would give a nontrivial free
splitting. Each factor has a nontrivial finitely generated torsion-free
nilpotent quotient, hence maps onto $\Z$. This would give a free
quotient of rank two, contradicting $c(Y_g)=1$.
\end{proof}

\subsection{Free quotients under homology cobordism}\label{top:freed}
Freedman \cite[Problem~3.79]{Kir} asks for a free quotient inducing
an isomorphism on $H_1$. A group is \emph{almost parafree of rank $m$}
if it admits a map from $F_m$ inducing isomorphisms on all lower
central quotients. The group $\pi_1M$ in \Thm{freequot}(ii) is almost
parafree, yet no fundamental group in the integral homology cobordism
class admits such a free quotient, since $b_1=m\ge2$.

An integral homology cobordism from $M$ to $N$ is a compact oriented
topological $4$-manifold with boundary $(-M)\sqcup N$ such that both
boundary inclusions induce isomorphisms on integral homology.

\begin{figure}[!t]
\centering
\begin{minipage}[c]{.555\linewidth}
\centering
\axeslink
\caption{The ribbon link $R_2$ in two shades of gray, with its seven
axes in black. The meridians label the descending strands.}\label{fig:axes}
\end{minipage}\hfill
\begin{minipage}[c]{.415\linewidth}
\centering
\closedbraid{6.5}{60}{-1,-1,-1,-2,1,-2}{6}{1}{black,black,black}{1.76}\par
\caption{The companion $K=5_2$, the closure of
$\sigma_1^{-3}\sigma_2^{-1}\sigma_1\sigma_2^{-1}$.}\label{fig:knot}
\medskip
\raggedright\small
Orient each axis from left to right along its lower arc.
For example, the third axis reads $yx$, conjugate to $xy$,
and the fourth reads $uy^3=z$. The axes bound transverse disks
at distinct heights.

\medskip
Using the reduced Burau matrices \cite[\S3.4]{KT}
\[
  A=\begin{pmatrix}-t&1\\0&1\end{pmatrix},
  \qquad B=\begin{pmatrix}1&0\\t&-t\end{pmatrix},
\]
the braid in Figure~\ref{fig:knot} gives
\[
  \frac{\det(I-A^{-3}B^{-1}AB^{-1})}{1+t+t^2}
   =t^{-4}(2t^2-3t+2).
\]
This verifies the Alexander polynomial up to a unit.
\end{minipage}
\par\bigskip
\begin{minipage}{\linewidth}
\centering\small
\captionsetup{type=table}
\caption{Infection axes in a block, with coordinates in the basis $([x],[y])$.}\label{tab:axes}
\renewcommand{\arraystretch}{1.2}
\begin{tabular*}{.99\linewidth}{@{\extracolsep{\fill}}lccccccc@{}}
\toprule
Word in $G$ & $x$ & $y$ & $xy$ & $z$ & $xz$ & $zy$ & $xzy$\\
Strands enclosed & $1$ & $6$ & $6$--$7$ & $2$--$5$ & $1$--$5$ & $2$--$6$ & $1$--$6$\\
Coordinates in $H_1(D)$ & $(1,0)$ & $(0,1)$ & $(1,1)$ & $(1,3)$ & $(2,3)$ & $(1,4)$ & $(2,4)$\\
\bottomrule
\end{tabular*}
\par\bigskip
\normalsize\raggedright
The seven fingers in Figure~\ref{fig:axes} run in front, preserving
the based meridians. The lower arc passes behind consecutive strands
and reads their product up to conjugacy. The directions in
Table~\ref{tab:axes} are pairwise distinct over $\Q$ and nonzero
modulo $3$. Only individual meridians repeat across blocks, leaving
$m+5\binom m2$ axes, or $7$, $18$, $34$ for $m=2,3,4$ respectively.
\end{minipage}
\end{figure}

\step{The starting manifold}
For $M_0=\partial D=M(R_m)$ remove from $\operatorname{int}D$ a
regular neighborhood of an embedded bouquet of circles representing
a homology basis. The inclusion of the bouquet is a homology equivalence,
so excision and duality give a homology cobordism $W_0$ between
$Y=\#^m(S^1\times S^2)$ and $M_0$, with $\pi_1W_0=G$ by general
position. Thus $\corank G=1$ alone cannot obstruct a free quotient
up to cobordism. We modify $M_0$ by infection.

\step{The seven words}
In each block put $z=uy^3$. The triple $(x,z,y)$ generates $B$ and
has seven nonempty increasing subwords
\begin{equation}\label{eq:words}
      x,\quad y,\quad xy,\quad z,\quad xz,\quad zy,\quad xzy .
\end{equation}
Represent these words by axes in $E_{R_m}$ using $\pi_1E_{R_m}\onto G$,
keeping each meridian once. Crossing changes among and within the
axes away from $R_m$ make them an unlink without changing their free
homotopy classes. See Figure~\ref{fig:axes} and Table~\ref{tab:axes}.

\step{Infection}
The companion $K=5_2$ in Figure~\ref{fig:knot} has Alexander
polynomial $\Delta_K(t)=2t^2-3t+2$ \cite{Atlas}. Its roots
$\zeta^{\pm1}$ have modulus one and infinite order since
$\zeta+\zeta^{-1}=3/2$ is not an algebraic integer.
Replace each axis neighborhood by $E_K$, interchanging meridian
and preferred longitude. This is meridional filling of $K$ in a
separate ball for each axis, so the new link $L_m$ lies in $S^3$.
Map each $E_K$ back to the solid torus by abelianization to the
core, adjusted on a collar to the gluing map. This collapse is a
homology equivalence preserving meridians and hence zero framings
by linking numbers. It extends to a homology equivalence
$M=M(L_m)\to M_0$.

\step{Transport to finite quotients}
Suppose $W$ is an integral homology cobordism from $M$ to $N$ with $c(N)\ge2$.
Realize an epimorphism $\pi_1N\onto F_2$ by a map to $U=S^1\vee S^1$.
Consider
\begin{equation}\label{eq:zig}
 Y\longrightarrow W_0\longleftarrow M_0\longleftarrow M
   \longrightarrow W\longleftarrow N\longrightarrow U .
\end{equation}
All but the last arrow are integral homology equivalences. Thus
By Stallings' theorem $\pi_1M$ has the lower central quotients of
$F_m$, independently of $W$. The meridians give these isomorphisms
by generation on $H_1$ and Hopficity of finitely generated nilpotent groups. Transporting
the last map through the isomorphisms gives
\begin{equation}\label{eq:beta}
 G\xrightarrow{\,f\,}\widehat{F}_2\longrightarrow \widehat{F}_2^{(3)},
\end{equation}
where $\widehat{F}_2^{(3)}$ denotes the pro-$3$ completion of $F_2$.
The second arrow exists since finite $3$-groups are nilpotent.
Write $b$ for the composite.
With basepoints and connecting paths fixed, all maps to each finite
quotient of $\widehat{F}_2^{(3)}$ are compatible.

Since $G\xrightarrow f\widehat{F}_2\to\Z^2$ is onto, choose a pair
$x_i,x_j$ with independent images. All seven words in its block
then have nonzero abelianization in $\Z^2$. We use finite covers
to show that their images in $\widehat{F}_2^{(3)}$ are individually conjugate to
discrete words, i.e.\ elements of $F_2\subset \widehat{F}_2^{(3)}$. Traces will let
us use these conjugacies simultaneously.

\Needspace{10\baselineskip}
\subsection{Torsion in finite covers}\label{top:parity}
Write $H_X=H_1(X)/\mathrm{torsion}$. A marking $H_X\to A$ in a free abelian
lattice gives coefficients in $R=\C[A]$ with involution
$ct^v\mapsto\bar c t^{-v}$. Write $\delta_X^A$ for the order of the
torsion in $H_1(X;R)$ up to units, omitting the superscript for
the identity marking. At a height-one prime its multiplicity is the
localized torsion length. Since $\operatorname{coker}\partial_2$
modulo $H_1$ is torsion-free, local Smith form gives $\delta_X^A$
as the gcd of the maximal-rank minors of $\partial_2$ (empty minor
$1$). Flatness gives monomial substitution under finite-index lattice extensions. For related duality see \cite[Theorem~2.4]{CF}.

\begin{lemma}\label{lem:parity}
Let $V$ be a rational homology cobordism between closed oriented $3$-manifolds
$X,X'$ with $b_1\ge2$. Suppose $H_V$ embeds in $A$ with finite index. At every
height-one prime fixed by the involution, $\delta_X^A$ and $\delta_{X'}^A$ have
equal multiplicities modulo two.
\end{lemma}
\begin{proof}
Localize at the prime to obtain a discrete valuation ring $S$ with
involution and fraction field $E$. Use finite CW models and mapping
cylinders also for topological manifolds \cite[Theorems~3.16 and
A.15]{FNOP}. Both relative complexes are acyclic over $E$, since
boundary ranks cannot decrease from the augmentation to the generic
point. Write $t_i$ for torsion length over $S$ and, for an end $Z$,
$d_i(Z)$ for the colength of $H_i(Z;S)$ in $H_i(V;S)$ modulo torsion.
Taking cokernel lengths minus kernel lengths in the exact sequence gives
\[
  \sum_i(-1)^i\ell_S H_i(V,Z;S)
  =\sum_i(-1)^i\big(d_i(Z)+t_i(V)-t_i(Z)\big).
\]
The two left sides are negatives by relative duality and universal
coefficients, since only $\operatorname{Ext}^1$ survives, pairing
degrees $i$ and $3-i$.

The $E$-isomorphism between the ends preserves intersection pairings,
as cohomology classes extend over $V$ and the fundamental classes
agree there. The free $S$-lattices in complementary degrees are dual
by Poincar\'e duality and universal coefficients. Hence the transition
matrices are inverse adjoints in dual bases, so their determinant
valuations $d_i(X)-d_i(X')$ cancel in pairs modulo two.
On either end $H_0(Z;S)=0$ since two independent monomials minus one
are coprime. Duality gives $t_2(Z)=t_3(Z)=0$. Subtracting modulo two
leaves $t_1(X)\equiv t_1(X')$.
\end{proof}

\step{Compatible covers}
For any finite quotient $\widehat{F}_2^{(3)}\onto D_0$ of order $d$, bars denote the
corresponding regular covers in \eqref{eq:zig}. They are connected
by surjectivity on the Frattini quotient. Every arrow before $U$
lifts to a homology equivalence over $\Fp_3$ and $\Q$. Indeed, its
relative mapping cylinder complex is acyclic modulo $3$. Filtering
$\Fp_3[D_0]$ by trivial one-dimensional factors gives acyclicity
modulo $3$ on covers by exactness, hence over $\Q$ by finite
generation. Comparison with $\bar Y$ gives $b_1=1+d(m-1)$ over
both fields.

Identify these rational first homologies and let $A$ be the sum of
their integral lattices, a common finite-index extension with deck
action. The Alexander module of $\bar Y$ is torsion-free since its
group is free and the module is computed on a graph. Applying
Lemma~\ref{lem:parity} to $\bar W_0$ and $\bar W$ gives at every
invariant prime
\[
   \operatorname{ord}\delta_{\bar M_0}^A\equiv0,\qquad
   \operatorname{ord}\delta_{\bar M}^A\equiv\operatorname{ord}\delta_{\bar N}^A\pmod2 .
\]

\subsection{Recovering the lifted axes}\label{top:axes}
For an axis $s$ let $r_s$ be the order of its image in $D_0$. Its $d/r_s$ lifts
have classes $v_{s,j}\in H_{\bar M_0}\subset A$, each projecting to $r_s[s]\ne0$
downstairs.

\begin{lemma}\label{lem:descent}
All $v_{s,j}$ lie in $H_{\bar N}$. In $\C[H_{\bar N}]$ one has
\[
  \Phi=\prod_{s,j}(t^{v_{s,j}}-\zeta^{r_s})(t^{v_{s,j}}-\zeta^{-r_s})
  \ \mid\ \delta_{\bar N}.
\]
\end{lemma}
\begin{proof}
\emph{Infection.} Over $\C[A]$ we have, up to a unit,
$\delta_{\bar M}^A\doteq\delta_{\bar M_0}^A\Phi$.
Indeed, at $v=v_{s,j}$ the solid torus is replaced by the $r_s$-fold
cyclic cover of $E_K$. Deck and coefficient maps factor through
collapse, so the meridian power maps to $v$ and the lifted longitude
to zero. The infinite cyclic cover is unchanged, with deck generator
raised to the $r_s$-th power. Its distinct eigenvalues on complex
first homology become $\zeta^{\pm r_s}$, giving order
$(t^v-\zeta^{r_s})(t^v-\zeta^{-r_s})$ by extension of scalars.
The solid torus had $H_1=0$ since $v\ne0$. On the boundary torus
the lifted longitude generates twisted $H_1$ and bounds a lifted
Seifert surface with trivial coefficients. The torus maps
isomorphically on $H_0$ to either piece, so Mayer--Vietoris adds
exactly the indicated summands.

\emph{Distinct directions.} Different axes are nonparallel downstairs
by Table~\ref{tab:axes}. For one axis map a bouquet of $m$ circles
to $D$ with first loop $s$, completing $[s]$ to a basis modulo $3$.
This mod-$3$ homology equivalence lifts to a rational homology
equivalence of connected covers for $G\xrightarrow b \widehat{F}_2^{(3)}\onto D_0$
by \Sec{top:parity}. In the covered bouquet the lifts of $s$ are
edge-disjoint cycles, hence independent. Their images in $\bar D$
are those of the lifted axes up to indexing, so the latter are
independent already in $H_1(\bar M_0;\Q)$.

\emph{Descent.} Each binomial splits into distinct prime binomials
in the primitive direction of $v$, invariant as ideals since the
constants have modulus one. The two fibers are disjoint since $\zeta$
has infinite order. By Lemma~\ref{lem:parity} these factors are precisely the
invariant primes of odd multiplicity in $\delta_{\bar N}^A$.

For $\chi\in\Hom(A/H_{\bar N},S^1)$, the substitution
$t^u\mapsto\chi(u)t^u$ commutes with the involution and fixes
$\delta_{\bar N}^A$ represented in the smaller ring. It permutes
the above primes preserving directions, so multiplication by $\chi(v)$
preserves $\{\zeta^{r_s},\zeta^{-r_s}\}$. Their ratio has infinite
order, hence $\chi(v)=1$. Characters separate the finite quotient,
giving $v\in H_{\bar N}$. Faithful flatness gives the divisibility
in the smaller ring.
\end{proof}

\step{Projection to a graph}
In $\bar U$ the edges $(h,l)$ go from $h\in D_0$ to $h\bar f_l$
for the two free generators $f_l$. The lifted map gives an equivariant
$q:H_{\bar N}\to H_1(\bar U;\Z)\subset\Z^{2d}$ in the edge basis.
The cycles $q(v_{s,j})$ are integral by Lemma~\ref{lem:descent}.
Their signed edge counts by label are $r_s[b(s)]$, where $[b(s)]\in\Z^2$
denotes abelianization via $f$ in \eqref{eq:beta}.
Indeed, the rational homology identifications in \eqref{eq:zig}
commute with projection, and a lifted axis traverses $s$ exactly
$r_s$ times downstairs.

\subsection{Bounded cycles and conjugacy}\label{top:graph}
\begin{lemma}\label{lem:bound}
There is a constant $C$ independent of the finite quotient such that $\|q(v_{s,j})\|_1\le Cr_s$.
\end{lemma}
\begin{proof}
Use a finite one-vertex CW model of $N$ with edges mapped to fixed
words in $U$. For any nonzero maximal-rank minor of $\partial_2$
for $\bar N$ over $\C[H_{\bar N}]$, the Newton polytope projected
by $q$ lies up to translation in an $\ell^1$ ball of radius $C_0d$.
Indeed each boundary term records a lifted prefix of an attaching
word, closed by chosen paths from the basepoint to its endpoints.
The prefix has uniformly bounded length in $\bar U$, allowing for
inverse edges. In a determinant term the path contributions have
fixed sum, since each selected row and column occurs once. The size
of the minor is at most $d$ times the number of $2$-cells of $N$.

By Lemma~\ref{lem:descent} the minor is divisible by $\Phi$. Newton
polytopes add under multiplication, as seen by maximizing a generic
linear functional. Projecting the polytopes without specializing
coefficients puts a translate of $\sum_j[0,2q(v_{s,j})]$ in the same
ball for each $s$. Opposite corners give
\[
 \left\|\sum_j\epsilon_j q(v_{s,j})\right\|_1\le C_0d,\quad \epsilon_j=\pm1.
\]
Let $u=q(v_{s,1})$ for the lift based over the identity.
Its stabilizer $H=\ang{\overline{b(s)}}$ has order $r_s$ and fixes $u$.
The $q(v_{s,j})$ are translates indexed by $D_0/H$, so for each edge
$(h,l)$ we have
$\sum_j q(v_{s,j})(h,l)^2=r_s^{-1}\sum_{a\in D_0}u(a,l)^2$.

Average over independent random signs. For $Z=\sum_j\epsilon_j c_j$,
H\"older and $\mathbb E Z^4\le3(\mathbb E Z^2)^2$ give
$\mathbb E|Z|\ge\|c\|_2/\sqrt3$. Summing over edges and cancelling
$d$ gives
\[
 \frac{\|u\|_2}{\sqrt{r_s}}\le
 \sum_{l=1}^2\left(r_s^{-1}\sum_{a\in D_0}u(a,l)^2\right)^{1/2}
 \le\sqrt3 C_0 .
\]
Integrality now gives $\|u\|_1\le\|u\|_2^2\le3C_0^2 r_s$.
\end{proof}
\begin{lemma}\label{lem:graph}
If $[b(s)]\ne0$, then $b(s)$ is conjugate in $\widehat{F}_2^{(3)}$ to an element of $F_2$.
\end{lemma}
\begin{proof}
In the notation of Lemma~\ref{lem:bound}, assign each edge of
$H\backslash\bar U$ the common coefficient of $u$ on its lifts.
Lifting a vertex verifies the cycle condition. The norm and label
counts divide by $r_s$, giving an integral cycle of length at most $C$
with counts $[b(s)]$. Reverse negative edges and decompose into
directed circuits. Only finitely many lists of label words occur,
so one list $(w_i)$ recurs along a subsequence of a nested cofinal tower of finite quotients of $\widehat{F}_2^{(3)}$. Each circuit based at $Hh$ gives $hw_ih^{-1}\in H$. The
closed sets of possible conjugators and exponents at these levels
are nested and nonempty. Compactness in $\widehat{F}_2^{(3)}\times\Z_3$ gives
\[
  g_iw_ig_i^{-1}=b(s)^{\alpha_i},\qquad \alpha_i\in\Z_3,\qquad \sum_i[w_i]=[b(s)].
\]
A nonzero coordinate of $[b(s)]$ in $[w_i]=\alpha_i[b(s)]$ shows
$\alpha_i\in\Q$ and $\sum_i\alpha_i=1$. Write $\alpha_i=n_i/b_0$ with $3\nmid
b_0$, dropping zero terms and ordering so $3\nmid n_1$. This is possible since
$\sum_i n_i=b_0$. Then $w_i^{n_1}$ is conjugate to $w_1^{n_i}$ in $\widehat{F}_2^{(3)}$, hence in
$F_2$ by Paris \cite[Theorem~3.2]{Pa}. Choose conjugates $v_i$ in $F_2$ with
$v_i^{n_1}=w_1^{n_i}$. They commute since each lies in the cyclic centralizer of
$w_1$. Thus $(\prod_i v_i)^{n_1}=w_1^{b_0}$ is conjugate to $b(s)^{n_1}$. Taking
$n_1$-st powers is bijective in every finite $3$-group, hence also
in $\widehat{F}_2^{(3)}$. It follows that $b(s)$ is conjugate to the discrete word
$\prod_i v_i$.
\end{proof}

\subsection{A one-variable trace argument}\label{top:trace}
For $B$ in \eqref{eq:block} use the generators $(x,z,y)$ with
$z=uy^3$. Traces ignore conjugators.

\begin{lemma}\label{lem:trace}
Suppose a homomorphism $B\to\widehat{F}_2$ has rank two on abelianization.
If the image of each of the seven products in $\widehat{F}_2^{(3)}$ is conjugate to a
discrete word in $F_2$, then $B$ has a noncyclic free image.
\end{lemma}
\begin{proof}
\emph{Two rotations.} In the Hamilton quaternions over $\Q[[t]]$, with $\mathbf
i^2=\mathbf j^2=-1$ and $\mathbf i\mathbf j=-\mathbf j\mathbf i$, send the two
free generators to
\[
  c+s\mathbf i,\qquad c+s\mathbf j,\qquad
  c=\frac{1-t^2}{1+t^2},\qquad s=\frac{2t}{1+t^2}.
\]
These integral norm-one series are $1$ modulo $t$. The degree
filtration makes the group of such units nilpotent modulo $t^a$, giving a
representation of $\widehat{F}_2$ and hence of $B$. For an element with
abelianization $(a,b)\in\Z^2$ the linear term is $2t(a\mathbf i+b\mathbf j)$.
Thus taking the linear term maps the image of $B$ onto a rank-two lattice.

\step{Traces}
Trace is twice the scalar part. For discrete words it lies in $\Q[c]$,
since odd products of $\mathbf i,\mathbf j$ are pure and $s^2=1-c^2$.
Modulo $(3^b,t^a)$ the units congruent to $1$ modulo $t$ form a finite
$3$-group by the degree filtration, so reduction factors through $\widehat{F}_2^{(3)}$.
Conjugacy gives equality of traces in every reduction. These separate
integral series, so all seven traces lie in $\Q[c]$.

For norm-one quaternions the identities
$A^{-1}=\tr(A)-A$, $A^2=\tr(A)A-1$ and
\[
 BA=-AB+\tr(A)B+\tr(B)A+
                  \big(\tr(AB)-\tr(A)\tr(B)\big)1
\]
eliminate inverses and repeated neighbors and sort letters in the order
$x,z,y$. Induction on length and then inversions expresses every
trace in the seven traces and constants, hence in $\Q[c]$.

\step{A free action}
Over $\Q((t))(\sqrt{-1})$ the quaternions split as two-by-two
matrices with determinant equal to the norm. On the field generated
over $\Q(c)$ by $\sqrt{-1}$ and the entries of the three generator
matrices, extend the valuation at infinity by the Gauss valuation
on a transcendence basis, then extend over the remaining finite
extension and normalize.

Act on the lattice tree for $\SL_2$ over this discretely valued
field \cite[II, \S1]{Se}. Determinant one excludes inversions and
forces any element preserving a homothety class to preserve the
lattice itself. Its trace is integral at infinity, hence constant
as a polynomial in $c$, and equal to $2$ at $t=0$. Its scalar part
is thus one, so the squares of its pure coordinates sum to
zero in the ordered field $\Q((t))$. Thus the action is free. The image is free by Bass--Serre theory and noncyclic by the linear term.
\end{proof}

\begin{proof}[Proof of \Thm{freequot}\textup{(ii)}]
For the pair chosen in \Sec{top:freed}, $B\to G\xrightarrow f
\widehat{F}_2$ has rank two on abelianization. All seven words
have nonzero abelianization, so Lemmas~\ref{lem:graph} and
\ref{lem:trace} contradict \Lem{cyclicimage}. Thus $c(N)<2$,
and $b_1(N)=m$ gives $c(N)=1$.
\end{proof}

\clearpage
\subsection{Sublinks of homology boundary links}\label{top:sublinks}
\noindent
\begin{minipage}[c]{.427\linewidth}
\centering
\captionsetup{type=figure}
\resizebox{!}{208mm}{\wholelink}
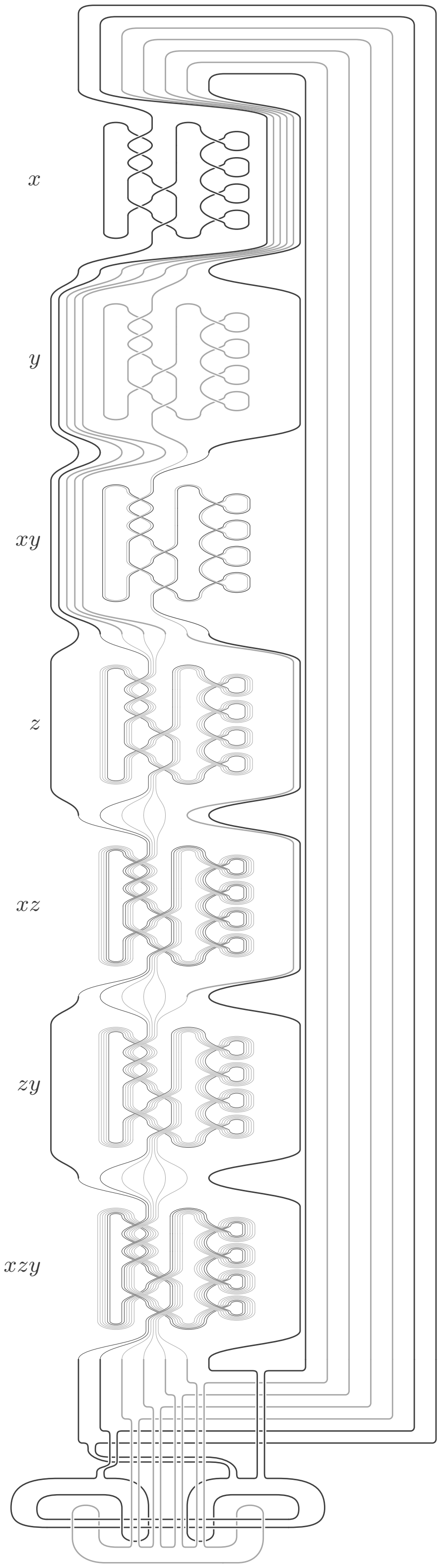
\caption{The two components of $L_2$ after infection along all
seven axes.}\label{fig:L2}
\end{minipage}\hfill
\begin{minipage}[c]{.55\linewidth}
\small
Levine and Orr \cite[\S4.4, (7)]{LO} ask whether every sublink of a
homology boundary link is concordant to a homology boundary link.
The remarks following Freedman's problem \cite[Problem~3.79]{Kir}
ask the same question for links with $\bar\mu=0$. The two-component
link drawn in Figure~\ref{fig:L2} gives a negative answer to both.

\begin{proof}[Proof of \Thm{freequot}\textup{(iii)}]
By Hillman's theorem \cite[Theorem~1]{Hi2}, $R_2$ is a sublink of
a ribbon link whose zero surgery is a connected sum of copies
of $S^1\times S^2$. In particular the full link is a homology
boundary link. Move its extra components off the axes and infect
the entire link. Collapse surjects on exterior groups, since each
knot group maps onto the old solid torus group. The old free quotient
therefore persists. This realizes $L_2$ itself as a sublink and
gives $\bar\mu_{L_2}=0$.

\smallskip
Suppose $L_2$ were locally flat concordant to a homology boundary
link $J$. By Mayer--Vietoris, filling the concordance exterior along
the zero framings gives an integral homology cobordism between $M(J)$
and $M(L_2)$ \cite[\S1B]{CP}. An epimorphism $G_J\onto F_2$ identifies
abelianizations. The linking number remains zero under concordance,
so each longitude of $J$ is zero in homology. It commutes with its
meridian, whose image has nonzero abelianization. The centralizer
of this image in $F_2$ is cyclic and injects into $\Z^2$.
Both longitudes therefore die. The epimorphism descends to
$\pi_1M(J)\onto F_2$, contradicting part~(ii).
\end{proof}

Thus even up to concordance the class of homology boundary links is
not closed under passage to sublinks. This argument is independent of
\Thm{links}(i).
\par\medskip
\noindent\textit{Reading Figure~\ref{fig:L2}.}\enspace
The two shades distinguish the components of $R_2$. Each label identifies
an axis from Table~\ref{tab:axes}. The strands through its disk follow
zero-framed parallels of the open knot in Figure~\ref{fig:knot}.
The last block is enlarged below.
\par\medskip
\centering
\captionsetup{type=figure}
\resizebox{.64\linewidth}{!}{%
\begin{tikzpicture}[x=6.45mm,y=3.92mm,line cap=round,line width=.42pt]
\def\hK{.85pt}
\parallelK{1}{6}
\foreach \i in {1,...,6}{
 \getstrand{\i}\pgfmathsetmacro{\xx}{1+.102*(\i-3.5)}
 \draw[draw=\lc] (\xx,0)--(\xx,1.05) (\xx,-9.6)--(\xx,-10.65);}
\end{tikzpicture}}
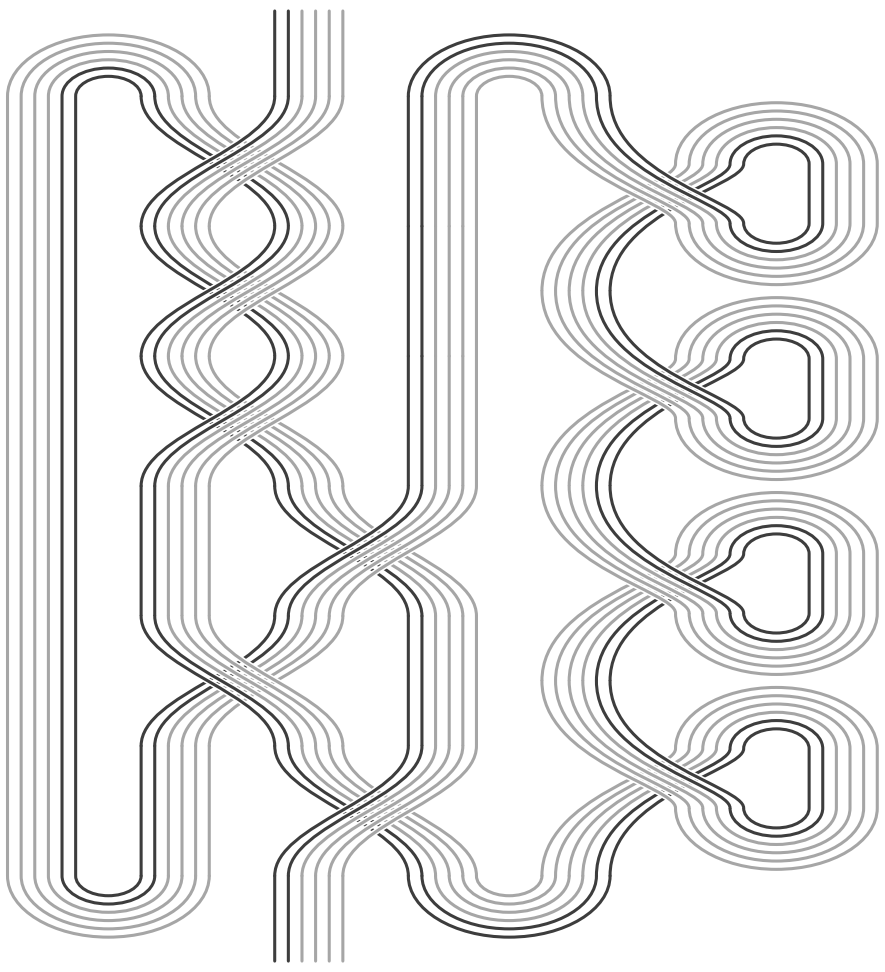
\caption{The six parallels at $xzy$. Four positive curls cancel
the writhe $-4$ of the braid to give the zero framing.}
\label{fig:detail}
\end{minipage}

\clearpage
\section*{Appendix. Finite division}\label{sec:choice}
\addcontentsline{toc}{section}{Appendix. Finite division}
We prove \Lem{char} and the intersection formula \eqref{eq:intersection}
by the same argument. For a single cyclic quotient, division at the
lowest degree requires inverting just one coefficient. Passing to a
finer series will make this coefficient a scalar times a group element.

Let $D_H$ be a Linnell division ring for $k[H]$. Consider a series
\begin{equation}\label{eq:flag}
 H=H_0\triangleright H_1\triangleright\cdots\triangleright H_s=N,
 \qquad H_i/H_{i+1}\cong\Z,\qquad N\trianglelefteq H .
\end{equation}
Choose a positive generator in each quotient and lift the first
generator to $t$. For $x\in D_H$ define the coefficient
$x_i\in D_{H_1}$ by $x_i t^i=L_{i+1}x-L_i x$, using
\eqref{eq:cuts}. Then
\[
                (xy)_n=\sum_{i+j=n}x_i\,t^i y_j t^{-i}.
\]
Indeed for $x,y\ne0$ one need only divide $x$ through degree
$n-\ldeg(y)$ and $y$ through degree $n-\ldeg(x)$. This gives the usual
finite product formula for polynomials.

Repeat the operation down to $D_N$. Each iterated coefficient
$x_{i_1,\ldots,i_s}$ is obtained by finitely many divisions.
For $x\ne0$ its \emph{initial coefficient} is obtained by taking
the lowest nonzero degree at each step. For $s=0$ the sole coefficient
is $x$ itself.

\begin{divlem}
Let a family of series \eqref{eq:flag} contain the trivial series.
Suppose each series has finitely many conjugates and admits extensions
in the family separating any prescribed finite subset of $N$ into
distinct cosets of the new last term. Let $R\subset D_H$ be generated
as a ring by $k[H]$ and finitely many elements. There is a series for
which all iterated coefficients of elements of $R$ lie in $k[N]$.
This also holds with all signs reversed. In particular,
\[
                          R\cap (D_N*(H/N))=k[H].
\]
\end{divlem}
\begin{proof}
For a fixed series impose the coefficient condition for all its
conjugates and both choices of sign. Use one lift for each generator.
Changing a lift only multiplies
the coefficients on the right by group elements, up to reindexing.
Indeed this holds at the first step, and right multiplication by a
group element translates the degrees and multiplies each coefficient
on the right by a group element. The condition persists when the
series is extended at the bottom.

\step{Ring operations}
The elements satisfying this condition form a ring containing $k[H]$.
Such an element $x\ne0$ has its inverse in the ring if each of its
initial coefficients lies in $k^\times N$. We prove both assertions
by induction on $s$, allowing any finite collection of oriented series
closed under conjugation. The case $s=0$ is clear. Fix a first
quotient and its generator. The remaining series in $H_1$ are closed
under conjugation by $H_1$ and by $t$, since conjugation preserves
the generator of $H/H_1$. By induction their coefficient condition
defines a subring of $D_{H_1}$ invariant under conjugation by $t$.
The product formula now gives closure under multiplication. For inversion
put $a=\ldeg(x)$. By induction $x_a$ is a unit in the coefficient ring.
In $xy=1$ the equation in degree $a+j$ determines $y_j$ from
\[
         x_a t^a y_j t^{-a}
         =\delta_{a+j,0}-\sum_{i>a}x_i t^i y_{a+j-i}t^{-i}.
\]
Starting at $j=-a$, this gives every coefficient in the required ring.

\step{Choosing the series}
Write the generators of $R$ over $k[H]$ as rational expressions.
Work from the innermost inversions outwards. Just before inverting
$x$, its finitely many initial coefficients lie in $k[N]$. Extend the
series to separate their supports. Now each initial coefficient is
a scalar times a group element, so the preceding argument applies.
After finitely many extensions we are done. For $x\in D_N*(H/N)$
the iterated coefficients are just its finitely many coset coefficients,
which proves the intersection formula.
\end{proof}

\newpage
\Needspace{3.5\baselineskip}
\pdfbookmark[2]{Choosing the character}{choiceproof}
\begin{proof}[Proof of \Lem{char}]
Let $\Fpro$ be the closure of $G$, a free pro-$p$ group of finite
rank. With $\Phi$ denoting the Frattini subgroup, take the following
chains as in \cite[\S6]{OS},
\[
 G_i=G\cap\Phi^i(\Fpro),\qquad N_0=G,\qquad
 N_{i+1}=\ker\bigl(G_i\to H_1(G_i;\Q)\bigr).
\]
The $G_i$ are normal of $p$-power index with trivial intersection.
The $N_i$ are descending and normal by functoriality. Since
$\Phi^i(\Fpro)$ has torsion-free continuous abelianization,
$N_{i+1}$ maps trivially to it and lies in $G_{i+1}$. Thus both
$N_i/N_{i+1}$ and $G_{i+1}/N_{i+1}$ lie in the free abelian group
$G_i/N_{i+1}$ of finite rank.

Refine the factors $N_i/N_{i+1}$ into infinite cyclic factors.
Each series ending at $N_j$ has finitely many conjugates since
$[G_j,N_i]\le N_{i+1}$ for $i<j$. As $\bigcap_j N_j=1$, the finite
division lemma applies to $\mathcal L$. Take the resulting $N=N_j$
and $U=G_j$ with $j\ge1$. Then $U/N$ is free abelian of positive
rank, since $G$ has infinite image in the continuous abelianization
of $\Fpro$.

\step{Coset coordinates}
The coefficient condition passes to the $D_U$-coordinates for the
series intersected with $U$. To see this, take $N\le U\trianglelefteq H$
of finite index in \eqref{eq:flag}. Let $V=U\cap H_1$ and lift the
positive generator $t^dH_1$ of $UH_1/H_1$ to $w\in U$. For $v$ representing
$V\backslash H_1$, the $vt^r$, $0\le r<d$, represent $U\backslash H$.
For $y_{vr}\in D_U$ we have
\[
 x=\sum_{v,r}y_{vr}v t^r
 \quad\Longrightarrow\quad x_{dj+r}=\sum_v (y_{vr})_j\, w^j v t^{-dj},
\]
where the coefficients on the right use $w$. Indeed the lowest
$t$-degree on $D_U$ is $d$ times the lowest $w$-degree, first for
polynomials and then for fractions. Thus the two finite divisions
agree after grouping degrees. For fixed $j$ the $w^j v t^{-dj}$
represent $V\backslash H_1$, since $w$ normalizes $V$. We can therefore
apply induction to the coordinates of $x_{dj+r}$ over $D_V$.
Changing representatives just permutes coordinates
and multiplies them on the right by group elements. Apply this to
$sx$ for $x\in\mathcal L$ and all coset representatives $s$.

\step{One character}
Order $U/N\cong\Z^q$ lexicographically in a basis adapted to this series.
Write each coordinate $y=f g^{-1}$ with $f,g\in D_N*(U/N)$
\cite[Lemma~3.2]{OS}. For $M$ large the weights $(M^{q-i})_{i=1}^q$
define an epimorphism $\psi:U/N\onto\Z$ strictly preserving the order
on each denominator support. Regard $\psi$ as a character of $U$
with $N\le K$.

Write $y[\alpha]$ for the iterated coefficient in degree
$\alpha\in U/N$ multiplied by the corresponding product of lifts,
so $y[\alpha]\in k[U]$. Normalize $f,g$ on the right by the inverse
of the lowest term of $g$. Then $g=1-b$, with $\beta>0$ and
$\psi(\beta)>0$ for every $\beta\in\operatorname{supp} b$.
Since $U/N$ is abelian, multiplication by a homogeneous term of degree
$\beta$ translates degrees by $\beta$. Hence $y=f+yb$ gives
\[
     y[\alpha]=f[\alpha]+
       \sum_{\beta\in\operatorname{supp} b}y[\alpha-\beta]b[\beta].
\]
The nonzero degrees of $y$ are well ordered lexicographically,
since at each step the next degree is bounded below once the preceding
degrees are fixed. By induction in this order they belong to
$\operatorname{supp} f$ plus the monoid generated by $\operatorname{supp} b$.
Only finitely many of these degrees have
$\psi(\alpha)<a$ for a fixed integer $a$.

Consequently $z=\sum_{\psi(\alpha)<a} y[\alpha]$ is a finite sum
in $k[U]$. The recurrence shows that $\ldeg(f-zg)\ge a$.
Since $\ldeg(g)=0$ we have $\ldeg(y-z)\ge a$, so $z=L_a y$.
Reversing all signs and using $-\psi$ with cutoff $1-a$ gives
$H_a y\in k[U]$.
\end{proof}

\subsection*{Note added.}
After we had obtained the main results of this paper, the preprint
of Tursunbaev and Ignatev \cite{TI} appeared. Their Theorem~1.1
asserts the strong parafree conjecture and, for nontrivial finitely
generated parafree groups, the existence of the epimorphisms with
free kernel in \Thm{local}. Our work was carried out independently
of theirs.

\section*{Tool Use}
\addcontentsline{toc}{section}{Tool Use}

We used AI assistants throughout the research and preparation
of this paper. In particular, we used them to discuss mathematical
ideas, explore possible approaches to proofs, and assist in writing
up the arguments. We also used AI assistants for drafting and
revising the manuscript, translation, grammar and style correction,
\LaTeX{} typesetting, creation of figures, and identification
of relevant references.

We used Lean~4 to formalize and verify a substantial part of
the mathematical results of this paper. The scope of this
formalization is described in the introduction under
\emph{Lean verification}.

The authors take full responsibility for the mathematical
content of the paper, including the correctness of the proofs
and the accuracy of the references.

\clearpage
\begingroup
\fontsize{9.45}{11.15}\selectfont

\endgroup

\par\addvspace{1.5\baselineskip}
\noindent\begin{minipage}{\linewidth}
\pdfbookmark[1]{Author information}{authoraffiliations}
\small\raggedright
\newcommand{\authoremail}[1]{\mbox{(\href{mailto:#1}{\texttt{#1}})}}
\textsc{Vasily Ionin} \authoremail{ionin.code@gmail.com}\\
Saint Petersburg Department of Steklov Mathematical Institute,\\
27~Fontanka, St.~Petersburg, 191023, Russia\par
\medskip
\textsc{Sergei O.~Ivanov} \authoremail{ivanov.s.o.1986@gmail.com}\par
\medskip
\textsc{Artem Kuzminskiy} \authoremail{artem.kuzminskiy@yandex.ru}
and \textsc{Roman Mikhailov}\\
Saint Petersburg State University,\\
7--9~Universitetskaya Embankment, St.~Petersburg, 199034, Russia
\end{minipage}

\begin{thebibliography}{FNOP}
\addcontentsline{toc}{section}{\refname}
\setlength{\itemsep}{1.3pt plus .4pt minus .4pt}
\setlength{\parskip}{0pt}

\bibitem[AMY]{AMY} B. Audoux, J.-B. Meilhan and A. Yasuhara,
\emph{Milnor-type invariants for surface-links and cut-diagrams},
\arxiv{2109.14578v5}.

\bibitem[BIM]{BIM} M. Basok, S.~O. Ivanov and R. Mikhailov,
\href{https://doi.org/10.1007/s11856-023-2579-4}{\emph{Homology of the
pronilpotent completion and cotorsion groups}}, Israel J. Math.
\textbf{261} (2024), 281--312.

\bibitem[Ba1]{Ba1} G. Baumslag,
\href{https://doi.org/10.1090/S0002-9947-1967-0217157-3}{\emph{Groups with
the same lower central sequence as a relatively free group. I. The groups}},
Trans. Amer. Math. Soc. \textbf{129} (1967), 308--321.

\bibitem[Ba2]{Ba} G. Baumslag,
\href{https://doi.org/10.1007/3-7643-7447-0_1}{\emph{Parafree groups}},
in \emph{Infinite Groups: Geometric, Combinatorial and Dynamical Aspects},
Progr. Math. \textbf{248}, Birkh\"auser, 2005, 1--14.

\bibitem[K3]{K3} R.~\.I. Baykur, R.~C. Kirby and D. Ruberman (eds.),
\href{https://doi.org/10.1090/surv/295}{\emph{K3: A New Problem List in
Low-Dimensional Topology}}, Math. Surveys Monogr. \textbf{295}, AMS, 2026.
\href{https://math.berkeley.edu/sites/default/files/surv-295-ruberman-watermarked-author-pdf.pdf\#page=222}{Problem~4.40}.

\bibitem[Bo]{Bou} A.~K. Bousfield,
\emph{Homological Localization Towers for Groups and $\pi$-Modules},
Mem. Amer. Math. Soc. \textbf{10} (1977), no.~186.

\bibitem[BH]{BH} M.~R. Bridson and A. Haefliger,
\emph{Metric Spaces of Non-Positive Curvature}, Grundlehren Math. Wiss.
\textbf{319}, Springer, 1999.

\bibitem[BR]{BR} M.~R. Bridson and A.~W. Reid,
\href{https://doi.org/10.1093/imrn/rnt353}{\emph{Nilpotent completions of
groups, Grothendieck pairs, and four problems of Baumslag}},
Int. Math. Res. Not. IMRN \textbf{2015} (2015), 2111--2140.

\bibitem[CF]{CF} J.~C. Cha and S. Friedl,
\emph{Twisted torsion invariants and link concordance},
\arxiv{1001.0926}.

\bibitem[CO]{CO} J.~C. Cha and K.~E. Orr,
\href{https://arxiv.org/abs/2002.03208}{\emph{Transfinite Milnor
invariants for $3$-manifolds}}, J. Eur. Math. Soc.
\textbf{26} (2024), 2971--3046.

\bibitem[CP]{CP} J.~C. Cha and M. Powell,
\href{https://doi.org/10.2140/pjm.2014.272.1}{\emph{Nonconcordant links with homology cobordant zero-framed surgery manifolds}},
Pacific J. Math. \textbf{272} (2014), 1--33.

\bibitem[C]{C} T.~D. Cochran,
\href{https://doi.org/10.2307/1999487}{\emph{Slice links in $S^4$}}, Trans. Amer. Math. Soc.
\textbf{285} (1984), 389--401.

\bibitem[CL]{CL} T.~D. Cochran and J.~P. Levine,
\href{https://doi.org/10.1016/0040-9383(91)90009-S}{\emph{Homology boundary
links and the Andrews--Curtis conjecture}}, Topology \textbf{30}
(1991), 231--239.

\bibitem[COR]{COR} T.~D. Cochran and K.~E. Orr,
\href{https://doi.org/10.1016/0040-9383(94)90020-5}{\emph{Homology boundary
links and Blanchfield forms: concordance classification and new
tangle-theoretic constructions}}, Topology \textbf{33} (1994), 397--427.

\bibitem[DHP]{DHP} C.~W. Davis, S. Harvey and J. Park,
\emph{Concordance to boundary links and the solvable filtration},
\arxiv{2305.11268}.

\bibitem[DD]{DD} W. Dicks and M.~J. Dunwoody,
\href{https://arxiv.org/abs/math/0510151}{\emph{Retracts of vertex sets
of trees and the almost stability theorem}}, J. Group Theory
\textbf{10} (2007), 703--721.

\bibitem[FM]{FM} E. Dror Farjoun and R. Mikhailov,
\href{https://doi.org/10.2140/agt.2018.18.569}{\emph{On the third
homotopy group of Orr's space}}, Algebr. Geom. Topol.
\textbf{18} (2018), 569--582.

\bibitem[FaM]{FaM} B. Farb and D. Margalit,
\href{https://press.princeton.edu/books/hardcover/9780691147949/a-primer-on-mapping-class-groups}{\emph{A Primer on Mapping Class Groups}},
Princeton Math. Ser. \textbf{49}, Princeton Univ. Press, 2012.

\bibitem[FK]{FK} S.~P. Fisher and K. Klinge,
\emph{Dimension drop in residual chains}, \arxiv{2410.08153}.

\bibitem[FNOP]{FNOP} S. Friedl, M. Nagel, P. Orson and M. Powell,
\href{https://nyjm.albany.edu/m/2025/6p.pdf}{\emph{The foundations of four-manifold theory in the topological category}},
NYJM Monographs \textbf{6} (2025).

\bibitem[HW]{HW} F. Haglund and D.~T. Wise,
\emph{Special cube complexes}, Geom. Funct. Anal.
\textbf{17} (2008), 1551--1620.

\bibitem[HT]{HT} S. Harvey and E. Tweedy,
\href{https://doi.org/10.4171/GGD/532}{\emph{Co-rank of weakly parafree $3$-manifold groups}},
Groups Geom. Dyn. \textbf{14} (2020), 25--39.

\bibitem[Hi1]{Hi1} J.~A. Hillman,
\href{https://doi.org/10.1017/S0004972700023248}{\emph{A non-homology boundary
link with zero Alexander polynomial}}, Bull. Austral. Math. Soc.
\textbf{16} (1977), 229--236.

\bibitem[Hi2]{Hi2} J.~A. Hillman,
\href{https://doi.org/10.1017/S0004972700011266}{\emph{Trivializing ribbon
links by Kirby moves}}, Bull. Austral. Math. Soc. \textbf{21} (1980), 21--28.

\bibitem[HRR]{HRR} D.~F. Holt, S. Rees and C.~E. R\"over,
\href{https://doi.org/10.1017/9781316588246}{\emph{Groups, Languages and
Automata}}, London Math. Soc. Student Texts \textbf{88}, Cambridge Univ.
Press, 2017.

\bibitem[IO]{IO} K. Igusa and K.~E. Orr,
\href{https://doi.org/10.1016/S0040-9383(00)00002-1}{\emph{Links, pictures
and the homology of nilpotent groups}}, Topology \textbf{40} (2001), 1125--1166.

\bibitem[IoM]{IoM} V. Ionin and R. Mikhailov,
\emph{The Parafree Conjecture for Lie rings and associative algebras},
preprint, \arxiv{2608.20570v2}.

\bibitem[IM]{IM} S.~O. Ivanov and R. Mikhailov,
\href{https://doi.org/10.1112/S0010437X1800739X}{\emph{On discrete
homology of a free pro-$p$-group}}, Compos. Math. \textbf{154} (2018),
2195--2204.

\bibitem[IMZ]{IMZ} S.~O. Ivanov, R. Mikhailov and A. Zaikovskii,
\href{https://doi.org/10.1016/j.jalgebra.2020.05.031}{\emph{Homological
properties of parafree Lie algebras}}, J. Algebra \textbf{560} (2020),
1092--1106.

\bibitem[JM]{JM} A. Jaikin-Zapirain and I. Morales,
\href{https://doi.org/10.1112/jlms.12937}{\emph{Parafree graphs of
groups with cyclic edge groups}}, J. Lond. Math. Soc. (2)
\textbf{109} (2024), e12937.

\bibitem[Jo]{Jo} D. Johnson,
\href{https://doi.org/10.1112/jlms/s2-22.2.365}{\emph{Spin structures and quadratic forms on surfaces}},
J. Lond. Math. Soc. (2) \textbf{22} (1980), 365--373.

\bibitem[Ka]{Ka} I. Kapovich,
\href{https://doi.org/10.1515/jgth.2003.002}{\emph{The Frattini subgroups
of subgroups of hyperbolic groups}}, J. Group Theory
\textbf{6} (2003), \mbox{115--126}.

\bibitem[KT]{KT} C. Kassel and V. Turaev,
\href{https://web.math.ucsb.edu/~bigelow/books/kasselturaev.pdf}{\emph{Braid Groups}},
Graduate Texts in Math. \textbf{247}, Springer, 2008.

\bibitem[KM]{KM} M.~A. Kervaire and J.~W. Milnor,
\href{https://www.sas.rochester.edu/mth/sites/doug-ravenel/otherpapers/kervaire-milnor.pdf}{\emph{Groups of homotopy spheres. I}},
Ann. of Math. (2) \textbf{77} (1963), 504--537.

\bibitem[KN]{KN} E.~I. Khukhro and V.~D. Mazurov (eds.),
\emph{Unsolved Problems in Group Theory. The Kourovka Notebook},
21st ed., Novosibirsk, 2026, \arxiv{1401.0300v52}.

\bibitem[K2]{Kir} R.~C. Kirby (ed.),
\href{https://drive.google.com/file/d/1G328znElRYagGlQjzgR_wVp5UCEuQWTV/view}{\emph{Problems in low-dimensional topology}},
in \emph{Geometric Topology} (Athens, GA, 1993), AMS/IP Stud. Adv. Math.
\textbf{2.2}, AMS, 1997, 35--473. Problems~1.56, 1.96, 3.78 and~3.79.

\bibitem[KA]{Atlas} \emph{The Knot Atlas},
\href{https://katlas.org/wiki/L5a1}{Whitehead link $L5a1$} and
\href{https://katlas.org/wiki/5_2}{knot $5_2$}.

\bibitem[LD]{LD} J.-Y. Le Dimet,
\href{https://doi.org/10.24033/msmf.333}{\emph{Cobordisme d'enlacements
de disques}}, M\'em. Soc. Math. France (N.S.) \textbf{32} (1988).

\bibitem[Le]{Le} J.~P. Levine,
\href{https://doi.org/10.1007/BF01393697}{\emph{Link concordance and
algebraic closure, II}}, Invent. Math. \textbf{96} (1989), 571--592.

\bibitem[LO]{LO} J. Levine and K.~E. Orr,
\href{https://www.brandeis.edu/mathematics/docs/levinepapers/surgery-applications.pdf}{\emph{A survey of applications of surgery to knot and link theory}},
in \emph{Surveys on Surgery Theory}, Vol.~1, Ann. of Math. Stud.
\textbf{145}, Princeton Univ. Press, 2000, 345--364.

\bibitem[L1]{Li1} M. Linton,
\emph{The geometry of subgroups of mapping tori of free groups},
\arxiv{2510.03145}.

\bibitem[L2]{Li2} M. Linton,
\emph{Embedding finitely generated free-by-cyclic groups in
\{finitely generated free\}-by-cyclic groups}, \arxiv{2510.10178}.

\bibitem[Ma]{Ma} A.~I. Mal'tsev,
\href{https://www.mathnet.ru/eng/sm6007}{\emph{Generalized nilpotent
algebras and their associated groups}}, Mat. Sb. (N.S.)
\textbf{25(67)} (1949), 347--366 (in Russian).

\bibitem[Mi1]{Mi1} J. Milnor,
\href{https://doi.org/10.2307/1969685}{\emph{Link groups}},
Ann. of Math. (2) \textbf{59} (1954), 177--195.

\bibitem[Mi2]{Mi2} J. Milnor,
\href{https://doi.org/10.1515/9781400879915-022}{\emph{Isotopy of links}},
in \emph{Algebraic Geometry and Topology}, Princeton Univ. Press,
1957, 280--306.

\bibitem[Mi3]{MiS} J. Milnor,
\href{https://doi.org/10.5169/seals-38784}{\emph{Spin structures on manifolds}},
Enseign. Math. (2) \textbf{9} (1963), 198--203.

\bibitem[Mo]{Mo} I. Morales,
\href{https://doi.org/10.1007/s00208-023-02785-6}{\emph{On the profinite
rigidity of free and surface groups}}, Math. Ann. \textbf{390} (2024),
1507--1540.

\bibitem[OS]{OS} B. Okun and K. Schreve,
\emph{Orders and fibering}, \arxiv{2403.16102v3}.

\bibitem[Or]{Or} K.~E. Orr,
\href{https://doi.org/10.1007/BF02564461}{\emph{New link invariants and
applications}}, Comment. Math. Helv. \textbf{62} (1987), 542--560.

\bibitem[Pa]{Pa} L. Paris, \emph{Residual $p$ properties of mapping class
groups and surface groups}, \arxiv{math/0703703}.

\bibitem[Sa]{Sa} T. Sakasai,
\href{https://doi.org/10.2140/agt.2006.6.603}{\emph{Homology cylinders and
the acyclic closure of a free group}}, Algebr. Geom. Topol.
\textbf{6} (2006), 603--631.

\bibitem[Se]{Se} J.-P. Serre, \href{https://doi.org/10.1007/978-3-642-61856-7}{\emph{Trees}}, Springer, 1980.

\bibitem[Sm]{Sm} S. Smale,
\href{https://www.maths.gla.ac.uk/~mpowell/Smale-diff-comb.pdf}{\emph{Differentiable and combinatorial structures on manifolds}},
Ann. of Math. (2) \textbf{74} (1961), 498--502.

\bibitem[So]{So} M. Song,
\href{https://doi.org/10.2140/agt.2016.16.899}{\emph{Invariants and structures of the homology cobordism group of homology cylinders}},
Algebr. Geom. Topol. \textbf{16} (2016), 899--943.

\bibitem[St]{St} J. Stallings,
\href{https://doi.org/10.1016/0021-8693(65)90017-7}{\emph{Homology and central series of groups}}, J. Algebra
\textbf{2} (1965), 170--181.

\bibitem[St2]{Ends} J.~R. Stallings,
\href{https://doi.org/10.2307/1970577}{\emph{On torsion-free groups with infinitely many ends}},
Ann. of Math. (2) \textbf{88} (1968), 312--334.

\bibitem[TI]{TI} A. Tursunbaev and E. Ignatev,
\emph{The strong parafree conjecture and the Baumslag--Mikhailov problem},
\arxiv{2612.22867}.
\end{thebibliography}
\end{document}